\documentclass[10pt,reqno]{amsart}
\usepackage{amssymb,amsmath,amsthm}
\usepackage{graphicx}
\usepackage{mathrsfs}
\usepackage{subfigure}
\usepackage{color}
\usepackage{ulem}
\usepackage{enumitem}
\usepackage{hyperref}
\usepackage{bookmark}
\newtheorem{theorem}{Theorem}[section]
\newtheorem{lemma}{Lemma}[section]
\newtheorem{proposition}{Proposition}[section]

\newtheorem{remark}{Remark}[section]

\renewcommand{\ge}{\geqslant}
\renewcommand{\le}{\leqslant}

\newcommand{\Lip}{\operatorname{Lip}}

\theoremstyle{definition}
\newtheorem{definition}{Definition}[section]

\hypersetup{
    colorlinks=true,
    linkcolor=blue,
    citecolor=red
    }

\makeatletter
\newcommand{\myitem}[1]{%
\item[#1]\protected@edef\@currentlabel{#1}%
}
\makeatother

\makeatletter
\@namedef{subjclassname@2020}{2020 Mathematics Subject Classification}
\makeatother

\numberwithin{equation}{section}


\date{\today}

\begin{document}

\title[On the uniqueness problem of center manifold dynamics]
{On the uniqueness problem of center manifold dynamics for non-autonomous systems}

\maketitle

\vskip 1pt
\centerline{\scshape Shuang Chen$^{a,b,\dag}$}
\medskip
{\footnotesize
 \centerline{$^{a}$School of Mathematics and Statistics, Central China Normal University}
 \centerline{ Wuhan, Hubei 430079, China}
 \centerline{$^{b}$Key Lab NAA--MOE, Central China Normal University}
 \centerline{ Wuhan, Hubei, 430079 China}
 \centerline{\textrm{Email}: schen@ccnu.edu.cn}
}

\medskip

\begin{abstract}
We study the smooth-conjugacy version of the uniqueness problem of center manifold dynamics for nonautonomous systems in Banach spaces:
whether the flows on different local center manifolds are conjugate by a smooth diffeomorphism.
Under an exponential trichotomy of the linear part and a $C^{1,\alpha}$ assumption on the nonlinear term,
we establish the existence of $C^{1,\alpha}$ local center manifolds and prove that the dynamics on any two of them are conjugate by a $C^{1,\beta}$ diffeomorphism,
with neighborhoods and H\"older bounds uniform in time, for every prescribed exponent $\beta<\alpha$.
Since time dependence rules out the flattening technique on which previous approaches rely,
we develop new Lyapunov-Perron equations for invariant foliations and a graph-adapted modification
of the integer-time cocycle, and then lift the resulting conjugacy to the continuous system
without loss of regularity.

\end{abstract}



\section{Introduction}

Center manifolds are invariant structures tangent to the center subspace of a stationary point,
at which the linearization possesses eigenvalues with zero real parts.
They reduce high-dimensional or infinite-dimensional systems to lower-dimensional ones.
Since the pioneering works of Pliss \cite{Pliss64}, Kelley \cite{Kelley67}, Hirsch-Pugh-Shub \cite{HPS-77} and Fenichel \cite{Fen71},
center manifold theory has since been developed for bifurcation analysis, stability theory, and the formation of permanent structures (see, e.g.,
\cite{BLZ-98,CLW94,DengSun20,Duan15,DM19,FS18,HI2010,MRuan09,NK21,NRS19,SSTC-98,ZZ16} and references therein).

While the existence and smoothness of center manifolds are now well-established,
local center manifolds are typically non-unique.
A classical example is the planar system $\dot x=x^{2}$, $\dot y=-y$,
which admits uncountably many center manifolds
\begin{eqnarray*}
C_{a}:=\{(x,ae^{1/x}):\; x<0\}\cup\{(x,0):\; x\ge 0\},
\qquad a\in \mathbb{R},
\end{eqnarray*}
all of which are tangent to the same center direction (see \cite{Carr-81,Sijbrand-85}).
This non-uniqueness affects the reduced dynamics:
the reduced system on a center manifold, the basic tool of bifurcation analysis,
depends on the arbitrary cut-off function and is therefore not intrinsic to the system.
Any two smooth center manifolds of the same system differ only by a flat term,
that is, a term vanishing at the equilibrium together with all of its derivatives
(\cite{Sijbrand-85}). Flat terms, however, can alter the dynamics qualitatively:
the scalar equations $\dot x=-xe^{-1/x^{2}}$ and $\dot x=xe^{-1/x^{2}}$
share the same (identically zero) formal Taylor series at the origin,
differ only by such a flat term, and yet exhibit opposite stability.
In particular, no finite-order computation can detect such a difference.
The non-uniqueness of center manifolds thus raises a fundamental question:
\emph{in which sense do different center manifolds carry the same dynamics?}

Sijbrand \cite{Sijbrand-85} initiated a systematic study of this non-uniqueness for autonomous systems.
He showed that the arbitrary cut-off in the usual existence proof is responsible for the selection of a single center manifold
and quantified the exponential flatness of the difference between any two smooth center manifolds.
Together with Wan's weak uniqueness theorem \cite{Wan77}, this explains why all center manifolds
share the same formal Taylor expansion at the equilibrium, even though these expansions generally diverge.
Consequently, finite-order reductions and normal form computations are unaffected by the non-uniqueness
(\cite{Carr-81,Vander92}), although flat differences can alter the dynamics qualitatively.

\enlargethispage{6pt}
Several geometric strategies address this ambiguity at different levels.
Additional hypotheses, such as analyticity, can restore local uniqueness, but apply only in special cases
(\cite{Sijbrand-85,vanStrien79}). For each fixed cut-off, the Hadamard graph transform \cite{Had01}
or the Lyapunov-Perron method \cite{Lyapunov1947,Perron1928} singles out a global center manifold
characterized by sufficiently small bounded solutions (\cite{AW96,M86,Vander92}).
This object, however, remains canonical only relative to the chosen modification.
Another approach retains the intersection of all center manifolds \cite{Sijbrand-85}.
These strategies compare the manifolds geometrically or formally, but do not by themselves identify their reduced dynamics.

A complementary topological question concerns the legitimacy of center manifold reduction.
Shoshitaishvili's reduction principle \cite{Shoshitaishvili72,Shoshitaishvili75} describes the local flow
as the product of its restriction to a center manifold and a standard saddle, up to topological equivalence.
Palis and Takens \cite{PalisTakens77} proved a corresponding extension theorem for normally hyperbolic systems:
if two systems are locally equivalent on their center manifolds, then they are locally equivalent in a full neighborhood.
In these results, equivalence on the center is an input and they do not compare two arbitrary center manifolds
of the same system.

Sijbrand explicitly formulated the latter question, asking whether the flows on two different center manifolds
of the same system are equivalent and suggesting that invariant foliation techniques might provide the answer
(see \cite[Remark 3]{Sijbrand-85}). The smooth-conjugacy version was resolved for autonomous systems by
Burchard, Deng and Lu \cite{BDL92}: for a $C^{k+1,1}$ ($k\ge 1$) semilinear autonomous system in a Banach space,
the flows on any two local center manifolds of an equilibrium are $C^{k}$ conjugate.
Deng \cite{Deng23} lowered the smoothness requirement: any two local center manifolds
of a nonhyperbolic fixed point of a $C^{k,1}$ ($k\ge 1$) diffeomorphism in $\mathbb{R}^{n}$ are $C^{k}$ conjugate.
Zhao, Shen and Lu \cite{ZSL20} extended the result of \cite{BDL92} to stochastic infinite-dimensional systems,
proving that the local flows on any two $C^{r,\alpha}$ ($r\ge 2$) local center manifolds are $C^{r-2,\alpha}$ conjugate.

Thus the dynamical issue is not whether two center manifolds coincide as
sets, but whether the choice of one of them changes the intrinsic reduced
dynamics. The problem studied here asks:
\emph{are the flows on two different center manifolds the same, up to a smooth conjugacy?}
We answer this question for the general non-autonomous system
\begin{equation}\label{eq:ODE}
\dot x = A(t)x + F(t,x), \ \ \ \ x\in \mathcal{E},
\end{equation}
in a Banach space $\mathcal{E}$, where the linear system $\dot x=A(t)x$ admits an
exponential trichotomy, $F:\mathbb{R}\times\mathcal{E}\to\mathcal{E}$ is continuous with $F(t,0)=0$ for all
$t\in\mathbb{R}$, and $F(t,\cdot)$ is $C^{1,\alpha}$ for some $\alpha\in(0,1]$.
This system arises naturally in studying local dynamics of periodic and quasiperiodic
solutions as well as problems involving external forcing or time-varying coefficients
(see, e.g., \cite{BV08,Cde20,CL97,LWK23,M86}).
No periodicity, almost periodicity, or other recurrence is assumed for \eqref{eq:ODE},
and the associated evolution family need not be invertible.

For non-autonomous systems in infinite-dimensional spaces, the existence of center
manifolds and the reduction principle are classical.
Mielke \cite{M86} constructed a finite-dimensional invariant manifold containing all small bounded solutions,
through which the original system is reduced to an ordinary differential equation. Chicone and Latushkin
\cite{CL97} gave a direct Lyapunov-Perron construction of a smooth global center manifold
for mild solutions under a spectral gap condition, without any well-posedness assumption on
the linear part. De la Llave \cite{de09} further obtained a smooth center manifold theorem
that applies to some ill-posed partial differential equations with unbounded nonlinearities.
These theories single out one distinguished center manifold and reduce the
dynamics to it, but leave open whether the reduced dynamics depends on the arbitrary
cut-off function in the construction. Nonautonomous invariant foliations and normal forms have been extensively developed (see, for instance, \cite{BV08,CHT97,DZZ20,ZZ16}), but these works do not address the exact question of smooth conjugacy between arbitrary local center manifolds. That conjugacy question has not been treated in the generality considered here.
In the periodic case, the problem was raised explicitly by Lentjes, Windmolders and Kuznetsov
\cite[Section~6, p.~27]{LWK23}: ``how much can two periodic center manifolds differ from each other?''
The present paper answers this question in the general non-autonomous
and infinite-dimensional setting.

Our main result (Theorem \ref{thm:conjgc}) reads, informally:
\emph{under an exponential trichotomy of the linear part and standard uniform boundedness assumptions,
the dynamics on any two $C^{1,\alpha}$ local center manifolds of the origin for system \eqref{eq:ODE}
are conjugate by a $C^{1,\beta}$ diffeomorphism.}
The conjugacy acts on time-uniform neighborhoods and has $C^{1,\beta}$ bounds
that are uniform in $t\in\mathbb{R}$.
The exponent $\beta$ can be prescribed arbitrarily in $(0,\alpha)$,
so the conjugacy is almost as smooth as the center manifolds themselves.
More precisely, for each fixed $\varepsilon>0$ used in the center-rate
estimate, our construction yields the regularity threshold
$\beta^{\ast}:=(\alpha\gamma-2\varepsilon)/(\gamma+\varepsilon)$,
where $\gamma>0$ is the stable-unstable separation rate.
This is a threshold for the weighted foliation scheme, not an additional spectral-gap hypothesis on the system.

The non-autonomous, infinite-dimensional setting presents the following difficulties
in comparison with \cite{BDL92} (autonomous) and \cite{Deng23} (finite-dimensional, discrete-time).
First, an autonomous flow can be reduced to its time-one map,
whereas a non-autonomous system is governed by a two-parameter evolution family
and no reduction to a single autonomous map is available.
Second, the time-dependent trichotomy decomposition admits no fixed coordinate frame,
so all constructions must be quantitative, with constants uniform in $t\in\mathbb{R}$.
In particular, the width of a local center manifold may shrink to zero as $|t|\to+\infty$,
a phenomenon with no autonomous counterpart (see \cite{BV08}).
Third, the technique on which the autonomous and discrete-time constructions rely,
i.e., first flattening the given center manifold onto the center subspace by a cut-off-based coordinate transformation
and then extending the flattened system to a globally defined one under which the whole center subspace is invariant
(see Lemmas 5.1 and 5.2 of \cite{Deng23}),
breaks down for the non-autonomous system \eqref{eq:ODE}.
The flattening transformation would have to be built from the graph map $h_{c}(t,\cdot)$ of a center manifold,
which varies with $t$. The transformed system would then contain the derivative $\partial_{t}h_{c}$,
but in the mild-solution framework the graph maps are obtained only through the invariance property, and no time regularity of $h_{c}$ is available. Consequently,
the transformed system cannot even be formed within the required regularity class.

To overcome these difficulties, our proof develops three ingredients:
a time-uniform invariant-foliation theory, a graph-adapted modification of the integer-time cocycle,
and a bridge construction through an auxiliary center manifold.
It is used in the proof of the extension lemma, which guarantees that every
local center manifold lies in a global center-stable manifold and in a global
center-unstable manifold.

The first ingredient is a non-autonomous theory of invariant foliations with
time-uniform estimates. For the global center-stable and center-unstable manifolds
of the cut-off system, we formulate new Lyapunov-Perron equations for their stable
and unstable foliations and solve them via the fiber contraction theorem in suitable
weighted spaces. This yields $C^{1,\beta}$ foliations with all bounds uniform in
$t\in\mathbb{R}$, despite the noninvertibility of the evolution family and the
time dependence of the trichotomy decomposition.

The second ingredient replaces the flattening step by a graph-adapted
modification of the integer-time cocycle. To prove the extension lemma, we modify the time-one map along the center direction of the manifold's graph
so that the truncated center-manifold graph becomes invariant under the modified cocycle. The invariance correction term, evaluated
at the image point, replaces the stable-unstable component of the image by the graph value at the new center coordinate.
The modification is a globally small perturbation of the time-one map.
The smooth invariant foliations over the resulting invariant graph are then
constructed by the discrete counterpart of the Lyapunov-Perron estimates, with
the same exponent $\beta$, and the conjugacy, first obtained at integer times,
is lifted to all real times through the two-sided reduced flow on the manifolds
without any loss of regularity.

The third ingredient is a bridge construction through an auxiliary center manifold.
When the two manifolds do not lie in a common center-stable or
center-unstable manifold, we take as the bridge center manifold the intersection of a
center-stable manifold containing the first and a center-unstable manifold containing
the second, and obtain the conjugacy as the composition of two leaf projections
induced by the invariant foliations. A quantitative implicit function theorem (Appendix \ref{app:sectIFT})
prevents the width of the local center manifolds from shrinking to zero,
yielding the $C^{1,\beta}$ conjugacy for arbitrary $C^{1,\alpha}$ local center manifolds.

This paper is organized as follows. Section \ref{sec:manrest} presents the
setup and main result. Sections \ref{sec:globIM}--\ref{sec:foliation-stab}
develop global invariant manifolds and their foliations. Section
\ref{sec:pfconj} proves smooth conjugacy through graph-adapted modifications,
a bridge construction, and real-time lifting. The appendices collect
technical tools and deferred proofs.

\section{Setup and statement of main result}
\label{sec:manrest}

Let $\mathcal{E}$ be a Banach space and $\mathcal{L}(\mathcal{E})$ the space of bounded linear operators on $\mathcal{E}$.
Throughout this paper, we adopt the following notational conventions.
The symbol \( |\cdot| \) denotes the absolute value of a real number or the modulus of a complex number.
The norm on the Banach space \(\mathcal{E}\), as well as the induced operator norm on \(\mathcal{L}(\mathcal{E})\), is denoted by \(\|\cdot\|\).
We write \(U_r\) for the open ball of radius \(r>0\) centered at the origin in $\mathcal{E}$,
$\Lip(\cdot)$ for the Lipschitz constant of a map, and $[\,\cdot\,]_{\beta}$ for the $\beta$-H\"{o}lder seminorm.

Consider the non-autonomous system \eqref{eq:ODE} in the Banach space $\mathcal{E}$
which admits a $C^{2}$ bump function $\eta: \mathcal{E} \to \mathbb{R}$ such that  $\eta(x)=1$ for $x\in U_{1}$,
$\eta(x)=0$ for $x\in \mathcal{E}\setminus U_{r_0}$ and some $r_0>1$, and
\begin{eqnarray}\label{eq:bumpf}
\sup_{x\in \mathcal{E}} \Big(|\eta(x)|+\|D\eta(x)\|
   +\|D^{2}\eta(x)\|_{\mathcal{L}(\mathcal{E},\mathcal{L}(\mathcal{E},\mathbb{R}))}\Big)<M_{\eta}
\end{eqnarray}
for some $M_{\eta}>0$, where $D^{2}$ is  the second derivative operator.
Every Hilbert space and finite-dimensional Euclidean space admits a bump function $\eta$ with these properties
(see \cite{Gallay-93,R89} for instance).
The bump function $\eta$ is only used to modify system \eqref{eq:ODE} such that the nonlinear term in the modified system
is globally Lipschitz with a small Lipschitz constant.

Throughout this paper,
we consider the linear system associated with system \eqref{eq:ODE}:
\begin{eqnarray}\label{eq:lineareq}
\dot x= A(t)x,
\end{eqnarray}
and assume that it satisfies  the following:
\begin{enumerate}
\myitem{\bf (H1)}\label{Hyp-1}
{\slshape For each $\tau\in \mathbb{R}$ and $\xi\in \mathcal{E}$,
system \eqref{eq:lineareq} with $x(\tau)=\xi$
has a unique solution, denoted by $x(t;\tau,\xi)$ for $t\ge \tau$.
We define the solution operator $T(t,\tau)$  by
\[
T(t,\tau)\xi=x(t;\tau,\xi), \ \ \ \ \ t\ge \tau.
\]
The family $\{T(t,\tau):\; t\ge \tau\}$ is strongly continuous in $t$ and $\tau$.
In addition, the evolution family has bounded growth: there exist constants $K\ge1$ and $\mu\in\mathbb R$ such that
\begin{eqnarray}\label{df:bgrowth}
\|T(t,\tau)\| \le Ke^{\mu(t-\tau)}, \qquad  t\ge \tau.
\end{eqnarray}
}

\vskip 4pt

\myitem{\bf (H2)}\label{Hyp-2}
There exist projections $\Pi_{s}(t)$, $\Pi_{c}(t)$ and $\Pi_{u}(t)$ on $\mathcal{E}$ for each $t\in \mathbb{R}$
with $\Pi_{s}(t)+\Pi_{c}(t)+\Pi_{u}(t)=Id$ and $\Pi_{i}(t)\Pi_{j}(t)=0$ for $i\neq j$ such that
the ranges $\mathcal{R}(\Pi_{i}(t))$ of $\Pi_{i}(t)$  are closed subsets of $\mathcal{E}$ for $i=s,c,u$ and $t\in \mathbb{R}$,
and the evolution family $\{T(t,\tau):t\ge \tau\}$ on $\mathcal{E}$ satisfies
\vskip 4pt
\begin{enumerate}
\item[(i)] $T(t,\tau)\Pi_{i}(\tau)=\Pi_{i}(t)T(t,\tau)$ for $t\ge \tau$ and $i=s,c,u$.

\vskip 3pt

\item[(ii)]
Set $\Pi_{cu}(t):=\Pi_{c}(t)+\Pi_{u}(t)$.
The restriction $T(t,\tau)|_{\mathcal{R}(\Pi_{cu}(\tau))}$ is an isomorphism
from the range $\mathcal{R}(\Pi_{cu}(\tau))$ of $\Pi_{cu}(\tau)$ to $\mathcal{R}(\Pi_{cu}(t))$ for each $t\ge \tau$
which defines the inverse of $T(t,\tau)|_{\mathcal{R}(\Pi_{cu}(\tau))}$, denoted by $T(\tau,t):\mathcal{R}(\Pi_{cu}(t)) \to \mathcal{R}(\Pi_{cu}(\tau))$.

\vskip 3pt

\item[(iii)] There exists $\gamma>0$ such that for each $\varepsilon\in (0,\gamma)$, there is a constant $K\ge 1$ for which
we have the following estimates:
\begin{eqnarray*}
\|T(t,\tau)\Pi_{s}(\tau)\| \!\!\! &\le  & \!\!\! Ke^{-\gamma(t-\tau)}, \ \ \  t\ge \tau,\\
\|T(t,\tau)\Pi_{c}(\tau)\| \!\!\! &\le  & \!\!\! Ke^{\varepsilon|t-\tau|}, \ \ \  t,\,\tau\in\mathbb{R},\\
\|T(t,\tau)\Pi_{u}(\tau)\| \!\!\! &\le  & \!\!\! Ke^{-\gamma(\tau-t)},  \ \ \ \tau\ge t.
\end{eqnarray*}
\end{enumerate}

\vskip 4pt

\myitem{\bf (H3)}\label{Hyp-3}
Let $L_{1}^{\rm loc}(\mathbb{R},\mathcal{E})$ be the space of maps from $\mathbb{R}$ into $\mathcal{E}$
which are Bochner integrable on every compact set of $\mathbb{R}$.
For each $h\in L_{1}^{\rm loc}(\mathbb{R},\mathcal{E})$,
the nonhomogeneous system:
\[
\dot x= A(t)x+h(t)
\]
subject to $x(\tau)=\xi\in \mathcal{E}$
has a unique solution given by the variation of constants formula:
\begin{eqnarray}\label{eq:CVF}
x(t)=T(t,\tau)\xi+\int_{\tau}^{t}T(t,\theta)h(\theta)\,d\theta, \ \ \ t \ge \tau.
\end{eqnarray}
Furthermore, the integral term in \eqref{eq:CVF} satisfies
\[
\begin{aligned}
\Pi_{i}(t)\int_{\tau}^{t}T(t,\theta)h(\theta)\,d\theta
= \int_{\tau}^{t}T(t,\theta)\Pi_{i}(\theta) h(\theta)\,d\theta,
\ \ \ i=s,c,u.
\end{aligned}
\]
\end{enumerate}

Here \ref{Hyp-1} is the well-posedness requirement,
\ref{Hyp-2} is the exponential trichotomy, which is the structural assumption
of this paper, and \ref{Hyp-3} is the validity of the variation-of-constants
formula together with its compatibility with the trichotomy projections.
By \ref{Hyp-1}, we see that $\{T(t,\tau):\; t\ge \tau\}$ is an evolution family, i.e.,
$T(t,t)=Id$ for each $t\in \mathbb{R}$,
and $T(t_{2},t_1)T(t_1,t_0)=T(t_{2},t_{0})$ for all $t_{2}\ge t_{1} \ge t_{0}$.
Set
\[
\mathbb{E}^{i}(t):=\Pi_{i}(t)\mathcal{E}, \qquad  i=s,c,u,\ \ t\in \mathbb{R}.
\]
By the projection identities in \ref{Hyp-2}, we can decompose $\mathcal{E}$ into
\[
\mathcal{E}=\mathbb{E}^{s}(t) \oplus \mathbb{E}^{c}(t) \oplus \mathbb{E}^{u}(t)
\]
for each $t\in \mathbb{R}$, where $\mathbb{E}^{s}(t)$, $\mathbb{E}^{c}(t)$ and  $\mathbb{E}^{u}(t)$
are referred to as the stable, center, and unstable subspaces, respectively.
For each $x=(u,v,w)\in \mathbb{E}^{s}(t) \oplus \mathbb{E}^{c}(t) \oplus \mathbb{E}^{u}(t)$, we set \[\|x\|:=\|u\|+\|v\|+\|w\|.\]
This defines a norm equivalent to the original one on $\mathcal{E}$,
since the projections $\Pi_{i}(t)$ are uniformly bounded by \ref{Hyp-2}.
All subsequent constants are understood with respect to this equivalent norm.
We also use the following notation:
\begin{eqnarray*}
\mathbb{E}^{cs}(t):=\mathbb{E}^{c}(t) \oplus \mathbb{E}^{s}(t), &
\ \ \
\mathbb{E}^{cu}(t):=\mathbb{E}^{c}(t) \oplus \mathbb{E}^{u}(t), &
\ \ \
\mathbb{E}^{su}(t):=\mathbb{E}^{s}(t) \oplus \mathbb{E}^{u}(t),\\
\Pi_{cs}(t):=\Pi_{c}(t) + \Pi_{s}(t), &
\ \ \
\Pi_{cu}(t):=\Pi_{c}(t) + \Pi_{u}(t), &
\ \ \
\Pi_{su}(t):=\Pi_{s}(t) + \Pi_{u}(t).
\end{eqnarray*}
We identify Cartesian products with the corresponding direct sums when convenient.

Concerning the nonlinear term $F$, we assume that it satisfies the following:

\begin{enumerate}
\myitem{\bf (H4)}\label{Hyp-4}
The continuous map $F$ is $C^{1}$ smooth in the second variable such that
\vskip 4pt
\item[(i)] $F(t,0)=0$ and $\partial_{x}F(t,0)=0$ for all $t\in \mathbb{R}$.
\vskip 3pt
\item[(ii)] There exist $\alpha\in (0,1]$, $B>0$ and $r_1>0$ such that
\[
\|\partial_{x}F(t,x)-\partial_{x}F(t,y)\|\le  B \|x-y\|^{\alpha}
\]
for all $t\in\mathbb{R}$ and any $x, y\in U_{r_1}\subset \mathcal{E}$.
\end{enumerate}
Under \ref{Hyp-1}\,--\,\ref{Hyp-4}, standard Picard iteration and Gronwall
estimates yield local existence, uniqueness, and $C^{1,\alpha}$ dependence on
the initial value for the mild equation
\[
x(t)=T(t,\tau)\xi+\int_{\tau}^{t}T(t,\theta)F(\theta,x(\theta))\,d\theta .
\]
For each bounded elapsed-time interval, these estimates are uniform in $\tau$
for sufficiently small initial data.

For each $\tau\in\mathbb{R}$ and $\xi\in\mathcal{E}$, we write
$\Psi(t,\tau)\xi$ for the solution of \eqref{eq:ODE} with initial value
$\xi$ at time $\tau$, evaluated at $t\ge\tau$, whenever this forward
solution exists. Thus, unless the center-manifold convention below applies,
$\Psi(t,\tau)$ always denotes the forward evolution in $\mathcal{E}$;
no backward evolution in the ambient space is assumed.

\begin{definition}\label{df:locCM}
We say that a subset $\mathcal{M}^{c}_{\rm loc} \subset \mathbb{R} \times \mathcal{E}$,
whose sections $\mathcal{M}^{c}_{\rm loc}(t):=\{x\in\mathcal{E}:\; (t,x)\in\mathcal{M}^{c}_{\rm loc}\}$
are $C^{1}$ submanifolds of $\mathcal{E}$, is a local center manifold of the origin
if it contains $\mathbb{R}\times \{0\}\subset \mathbb{R} \times \mathcal{E}$,
the tangent space of $\mathcal{M}^{c}_{\rm loc}(t)$ at $0$ is $\mathbb{E}^{c}(t)$ for each $t\in\mathbb{R}$,
and it is locally invariant under the flow governed by the extended system:
$\dot x = A(t)x + F(t,x),\, \dot t=1.$
More precisely, there exist a constant $\sigma>0$, independent of $t$, and a continuous map
\[
h_{c}:\; \Big\{(t,v):\; t\in \mathbb{R},\; v\in \mathcal{I}^{t}_{c}\Big\}\to \mathcal{E},
\qquad
\mathcal{I}^{t}_{c}:=U_{\sigma}\cap \mathbb{E}^{c}(t),
\]
with $h_{c}(t,v)\in \mathbb{E}^{su}(t)$, such that the following conditions hold:
\begin{enumerate}
\item[\rm (i)] $\mathcal{M}^{c}_{{\rm loc}}(t)=\Big\{\big(v,h_{c}(t,v)\big):\; v\in \mathcal{I}^{t}_{c}\Big\}$ for all $t\in\mathbb{R}$.
\vskip 2pt
\item[\rm (ii)] $h_{c}(t,0)=0$ and $D_v h_{c}(t,0)=0$ for all $t\in\mathbb{R}$.
\vskip 2pt
\item[\rm (iii)] The family $\Big\{ \mathcal{M}^{c}_{{\rm loc}}(t): t\in \mathbb{R}\Big\}$ is forward locally invariant in the following sense:
if $p\in \mathcal{M}^{c}_{\rm loc}(\tau)$ and $t\ge\tau$, and the forward solution $\Psi(s,\tau)(p)$ exists and remains in $U_{\sigma}$
for all $s\in[\tau,t]$, then $\Psi(t,\tau)(p)\in \mathcal{M}^{c}_{\rm loc}(t)$.
\end{enumerate}
\end{definition}
The constant $\sigma$ is called the width of $\mathcal{M}^{c}_{\rm loc}$.
Since the manifold is invariant under the flow in the extended space \(\mathbb{R} \times \mathcal{E}\) rather than in $\mathcal{E}$ alone,
its sections $\mathcal{M}^{c}_{\rm loc}(t)$ for $t\in\mathbb{R}$ are time-dependent.
Therefore, $\mathcal{M}^{c}_{\rm loc}$ is called an integral manifold in some references (\cite{AW96,CL99,CY94}).
For notational simplicity, we also call the sections $\mathcal{M}^{c}_{\rm loc}(t)$ local center manifolds.
We say that $\mathcal{M}^{c}_{\rm loc}$ is of class $C^{1,\alpha}$ if
$h_{c}(t,\cdot)$ is $C^{1,\alpha}$ with bounds uniform in $t\in\mathbb{R}$.
All local center manifolds below are assumed to be of class $C^{1,\alpha}$ with time-uniform bounds.

On each local center manifold $\mathcal{M}^{c}_{\rm loc}$, the symbol
$\Psi(s,\tau)$ with $s<\tau$ will denote only the local reduced backward
branch: for $z\in\mathcal{M}^{c}_{\rm loc}(\tau)$ sufficiently close to the
origin, $\Psi(s,\tau)z$ is the unique point $y$ in the prescribed local
graph piece of $\mathcal{M}^{c}_{\rm loc}(s)$ such that
$\Psi(\tau,s)y=z$ and the whole forward segment remains in the local
invariant neighborhood specified in the construction. Its existence,
local uniqueness and uniform regularity are established in Step 1 of
Lemma \ref{lm:realtime}. This convention applies separately to
$\mathcal{M}^{c}_{{\rm loc},1}$ and $\mathcal{M}^{c}_{{\rm loc},2}$ in
Theorem \ref{thm:conjgc}; it never asserts the existence of a backward
map in the ambient space $\mathcal{E}$.

\begin{proposition}\label{prop:cmfd}
Assume that system \eqref{eq:ODE} satisfies \ref{Hyp-1}\,--\,\ref{Hyp-4}.
Then system \eqref{eq:ODE} possesses a local center manifold of the origin of class $C^{1,\alpha}$,
whose width $\sigma>0$ is independent of $t$.
\end{proposition}

This proposition is proved in Subsection \ref{sec:conjg}.

\begin{theorem}\label{thm:conjgc}
Assume that system \eqref{eq:ODE} satisfies \ref{Hyp-1}\,-\,\ref{Hyp-4}.
Then for any two $C^{1,\alpha}$ local center manifolds
$\mathcal{M}^{c}_{{\rm loc},1}$ and $\mathcal{M}^{c}_{{\rm loc},2}$ of the origin
and every exponent $0<\beta<\alpha$,
there exist neighborhoods $\mathcal{V}\subset \mathcal{W}\subset \mathcal{E}$ of the origin,
both independent of $t$, and a continuous map
\[
\mathcal{Q}:\{(t,p):t\in\mathbb{R},\ p\in\mathcal{M}^{c}_{{\rm loc},1}(t)\cap\mathcal{W}\}\longrightarrow\mathcal{E}
\]
such that $\mathcal{Q}^{t}:=\mathcal{Q}(t,\cdot)$ is a $C^{1,\beta}$ diffeomorphism
from $\mathcal{M}^{c}_{{\rm loc}, 1}(t) \cap \mathcal{W}$ onto its image
in $\mathcal{M}^{c}_{{\rm loc}, 2}(t)$, the image contains $\mathcal{M}^{c}_{{\rm loc}, 2}(t) \cap \mathcal{V}$,
\[
\sup_{t\in\mathbb{R}}\Big(\|D\mathcal{Q}^{t}\|+[D\mathcal{Q}^{t}]_{\beta}\Big)<+\infty,
\]
and the conjugacy relation
\[
\Psi(\tau,t)\circ\mathcal{Q}^{t}=\mathcal{Q}^{\tau}\circ\Psi(\tau,t)
\]
holds for all $p\in \mathcal{M}^{c}_{{\rm loc}, 1}(t) \cap \mathcal{V}$
so long as $\Psi(s,t)(p)\in \mathcal{V}$ and $\Psi(s,t)\mathcal{Q}^{t}(p)\in \mathcal{V}$
for all $s$ between $t$ and $\tau$.
\end{theorem}

The detailed proof is given in Section \ref{sec:pfconj}.
Theorem \ref{thm:conjgc} implies that, although a local center manifold depends on the arbitrary cut-off function,
the reduced dynamics it carries does not:
the reduced system is determined by the original system up to a smooth,
time-uniform change of coordinates.
Center manifold reduction for the non-autonomous system \eqref{eq:ODE} is thus
an intrinsic operation,  i.e., the reduced flow is a well-defined
dynamical invariant of the original system.

Finally, we record the regularity threshold furnished by our choice of
auxiliary weights. For each $\varepsilon\in(0,\gamma)$ with
$2(1+\alpha)\varepsilon<\alpha^{2}\gamma$, the conjugacy above is obtained
for every
\begin{eqnarray}\label{df:betaast}
0<\beta<\beta^{\ast}:=\frac{\alpha\gamma-2\varepsilon}{\gamma+\varepsilon}.
\end{eqnarray}
The inequality relating $\varepsilon,\alpha$ and $\gamma$ is only an
admissibility condition for the auxiliary exponents in the proof, not an
additional spectral-gap assumption. Since \ref{Hyp-2}{\rm(iii)} allows
$\varepsilon$ to be chosen arbitrarily small (with $K$ depending on
$\varepsilon$) and $\beta^{\ast}\to\alpha$ as $\varepsilon\to0$, every
exponent $\beta<\alpha$ is covered, as stated in Theorem \ref{thm:conjgc}.

\section{Global invariant manifolds}
\label{sec:globIM}

In this section, we give some properties of global invariant manifolds for system \eqref{eq:ODE} satisfying \ref{Hyp-1}\,-\,\ref{Hyp-3}
together with the following global assumption:
\begin{enumerate}
\myitem{\bf (G)}\label{hyp-G}
The map $F$ is $C^{1}$ smooth in the second variable such that
\vskip 4pt
\begin{enumerate}
\item[(i)] $F(t,0)=0$ and $\partial_{x}F(t,0)=0$ for all $t\in \mathbb{R}$.
\vskip 3pt
\item[(ii)] There exists a constant $\delta>0$ such that $\|\partial_{x}F(t,x)\|\le  \delta$ for all $t\in\mathbb{R}$ and $x\in \mathcal{E}$.
\vskip 3pt
\item[(iii)] There exist $\alpha\in (0,1]$ and $B>0$ such that $\|\partial_{x}F(t,x)-\partial_{x}F(t,y)\|\le  B \|x-y\|^{\alpha}$
for all $t\in\mathbb{R}$ and $x,y \in \mathcal{E}$.
\end{enumerate}
\end{enumerate}
Under assumptions \ref{Hyp-1}\,-\,\ref{Hyp-3} and \ref{hyp-G},
we have that for each $\tau\in \mathbb{R}$ and $\xi\in \mathcal{E}$,
system \eqref{eq:ODE} with $x(\tau)=\xi$ has a unique global forward solution, denoted by $x(t;\tau,\xi)$ for $t\ge \tau$.
Let the solution operator $\Psi(t,\tau)$ of \eqref{eq:ODE} be defined by
\begin{eqnarray}
\Psi(t,\tau)\xi=x(t;\tau,\xi),\qquad t\ge \tau.
\end{eqnarray}
Then the family $\{\Psi(t,\tau):\; t\ge \tau\}$ is strongly continuous in $t$ and $\tau$.

Fix any $\varepsilon\in (0,\gamma)$ such that
\begin{eqnarray}\label{cond:epsdelta0}
0<2(1+\alpha)\varepsilon<\alpha^2\gamma.
\end{eqnarray}
This condition will be used to determine the exponents associated with the weighted spaces under consideration.
Accordingly, we choose $K\ge 1$ such that all estimates in \ref{Hyp-2} hold.
Fix $\varepsilon$ and $K$ throughout.
For each $\tau, \vartheta \in \mathbb{R}$,
let $\mathcal{E}^{+}_{\tau,\vartheta}$ denote the set of continuous maps
$
v:\; [\tau,+\infty)\to \mathcal{E}
$
such that
\[
\|v\|_{\mathcal{E}^{+}_{\tau,\vartheta}}
:=\sup_{t \in [\tau,+\infty)} e^{-\vartheta (t-\tau)}\|v(t)\|
  <+\infty,
\]
and $\mathcal{E}^{-}_{\tau,\vartheta}$ the set of continuous maps
$
v:\; (-\infty,\tau]\to \mathcal{E}
$
such that
\[
\|v\|_{\mathcal{E}^{-}_{\tau,\vartheta }}
:=\sup_{t \in (-\infty,\tau]} e^{-\vartheta (\tau-t)}\|v(t)\|<+\infty.
\]
Both $(\mathcal{E}^{\pm}_{\tau,\vartheta},\|\cdot\|_{\mathcal{E}^{\pm}_{\tau,\vartheta}})$ are Banach spaces.
For each $\kappa\in (\varepsilon,\gamma)$ and each $\vartheta\in (\varepsilon,\gamma)$, we set
\begin{eqnarray}\label{df:Rv-valpha}
d_{\kappa}:=\frac{K(\gamma-\varepsilon)}{(\gamma-\kappa)(\kappa-\varepsilon)},
\ \ \
\vartheta_{\alpha}:=(1+\alpha)\vartheta.
\end{eqnarray}
Using \eqref{cond:epsdelta0} and $\alpha\in(0,1]$, we have
$(1+\alpha)\varepsilon<\gamma$. For every $\vartheta\in(\varepsilon,\gamma)$
satisfying $\vartheta_{\alpha}\in(\varepsilon,\gamma)$, define
$\delta_{1}=\delta_{1}(\vartheta)$ by
\begin{eqnarray}\label{df:dlta0}
\delta_{1}:=\min\left\{ \frac{1}{d_{\vartheta_{\alpha}}},\,
\frac{\gamma-\vartheta}{4K^2+(\gamma-\vartheta)d_{\vartheta}}\right\}.
\end{eqnarray}
In the statements below we suppress the argument $\vartheta$: each result is valid
for every such admissible $\vartheta$, provided that $0<\delta<\delta_{1}(\vartheta)$.
A single numerical choice of all admissible exponents will be fixed jointly in
Subsection \ref{sec:smthstableaf}.

Global invariant manifolds are classical for autonomous Banach-space systems with
small globally Lipschitz perturbations and extend to the present setting
(see, for instance, \cite{BatesJones89,Gallay-93,Henry-81,ZSL20}). We record the
properties needed for the stable and unstable foliations.

\begin{lemma}\label{lm:solu-IM}
Assume that system \eqref{eq:ODE} satisfies \ref{Hyp-1}\,-\,\ref{Hyp-3} and \ref{hyp-G}.
Let $\vartheta \in (\varepsilon,\gamma)$ and $\delta>0$ such that $0<\delta d_{\vartheta}<1$.
Then for any $\tau\in \mathbb{R}$, $p_{cs}\in \mathbb{E}^{cs}(\tau)$ and $p_{cu}\in \mathbb{E}^{cu}(\tau)$,
we have the following statements:
\begin{enumerate}
\item[\rm (i)]
The map $v^+\in \mathcal{E}^{+}_{\tau,\vartheta}$ is a solution of system \eqref{eq:ODE} with $\Pi_{cs}(\tau)v^{+}(\tau)=p_{cs}\in \mathbb{E}^{cs}(\tau)$
if and only if $v^{+}\in \mathcal{E}^{+}_{\tau,\vartheta}$ satisfies
\begin{eqnarray}\label{eq:centerstabsolu}
v^{+}(t)=T(t,\tau)p_{cs}+\int_{\tau}^{t}T(t,\theta)\Pi_{cs}(\theta)F(\theta,v^{+}(\theta))\,d\theta
         -\int_{t}^{+\infty}T(t,\theta)\Pi_{u}(\theta)F(\theta,v^{+}(\theta))\,d\theta,
         \ \ \ t\ge \tau,
\end{eqnarray}
where $p_{cs}\in \mathbb{E}^{cs}(\tau)$.

\vskip 6pt

\item[\rm (ii)]
The map $v^{-}\in \mathcal{E}^{-}_{\tau,\vartheta}$ is a solution of system \eqref{eq:ODE} with $\Pi_{cu}(\tau)v^{-}(\tau)=p_{cu}\in \mathbb{E}^{cu}(\tau)$
if and only if $v^{-}\in \mathcal{E}^{-}_{\tau,\vartheta}$ satisfies
\begin{eqnarray}\label{eq:centerunstabsolu}
v^{-}(t)=T(t,\tau)p_{cu}-\int^{\tau}_{t}T(t,\theta)\Pi_{cu}(\theta)F(\theta,v^{-}(\theta))\,d\theta
         +\int^{t}_{-\infty}T(t,\theta)\Pi_{s}(\theta)F(\theta,v^{-}(\theta))\,d\theta,
         \ \ \ \tau \ge t,
\end{eqnarray}
where $p_{cu}\in \mathbb{E}^{cu}(\tau)$.
\end{enumerate}
\end{lemma}

The proof of this lemma is standard
(see \cite{Gallay-93} for the autonomous case and \cite{ZSL20} for the non-autonomous setting).
A detailed proof is given in  Appendix \ref{sec:lmsoluIM} for completeness.

In order to characterize the global center-stable manifold in system \eqref{eq:ODE},
we give the following lemma on the solutions of equation \eqref{eq:centerstabsolu}.

\begin{lemma}\label{lm:soluIM-prop}
Assume that system \eqref{eq:ODE} satisfies \ref{Hyp-1}\,-\,\ref{Hyp-3} and \ref{hyp-G}.
Let $\vartheta \in (\varepsilon,\gamma)$ and $\delta>0$ such that
$\vartheta_{\alpha} \in (\varepsilon,\gamma)$ and  $0<\delta<\delta_{1}$.
Then equation \eqref{eq:centerstabsolu} has a unique solution $v^+(\cdot,p_{cs})\in \mathcal{E}^{+}_{\tau,\vartheta}$
with  $\Pi_{cs}(\tau)v^{+}(\tau,p_{cs})=p_{cs}\in \mathbb{E}^{cs}(\tau)$ such that
 \[
\|v^+(t,p_{cs})\|\le  K_{\vartheta} \|p_{cs}\| e^{\vartheta (t-\tau)},
\ \ \ \forall\, t\ge \tau,
\]
where
\[
K_{\vartheta}= \frac{K(\gamma-\vartheta)(\vartheta-\varepsilon)}{(\gamma-\vartheta)(\vartheta-\varepsilon) - \delta K(\gamma-\varepsilon)}>0.
\]
Furthermore,  $v^+(t,p_{cs})$ is $C^{1,\alpha}$ in $p_{cs}\in \mathbb{E}^{cs}(\tau)$
and the derivative $\partial_{x}v^+(t,p_{cs})$ of $v^+(t,p_{cs})$ with respect to $p_{cs}$ satisfies
\begin{eqnarray*}
\|\partial_{x}v^+(t,p_{cs})\|\le  K_{\vartheta} e^{\vartheta (t-\tau)}
\end{eqnarray*}
for any $t\ge \tau$, and
\begin{eqnarray*}
\| \partial_{x}v^+(t,p_{cs})-\partial_{x}v^+(t,\tilde{p}_{cs})\|
\le  N_{\vartheta}\|p_{cs}-\tilde{p}_{cs}\|^{\alpha} e^{\vartheta_{\alpha}(t-\tau)}
\end{eqnarray*}
for any $t\ge \tau$ and  $p_{cs}, \tilde{p}_{cs}\in \mathbb{E}^{cs}(\tau)$, where
\[
N_{\vartheta}=\frac{BK_{\vartheta}^{1+\alpha}d_{\vartheta_{\alpha}}}{1-\delta d_{\vartheta_{\alpha}}}>0.
\]
\end{lemma}

Lemma \ref{lm:soluIM-prop} is proved by the standard Lyapunov-Perron fixed point argument
in weighted spaces (see \cite{Gallay-93,ZSL20} for instance).
A complete proof is given in Appendix \ref{sec:lmsoluIMprop}.

Let $h_{cs}: (\tau,p_{cs})\to \mathbb{E}^{u}(\tau)$ for $(\tau,p_{cs})\in \mathbb{R}\times \mathbb{E}^{cs}(\tau)$ be defined by
\begin{eqnarray}\label{df:hcs}
h_{cs}(\tau,p_{cs})=-\int_{\tau}^{+\infty}T(\tau,\theta)\Pi_{u}(\theta)F(\theta,v^{+}(\theta,p_{cs}))\,d\theta,
\end{eqnarray}
where $v^+\in \mathcal{E}^{+}_{\tau,\vartheta}$ is the solution of system \eqref{eq:ODE} with $\Pi_{cs}(\tau)v^{+}(\tau,p_{cs})=p_{cs}\in \mathbb{E}^{cs}(\tau)$.

\begin{proposition}[Properties of global center-stable manifold]
\label{prop:cent-stabmfd}
Assume that system \eqref{eq:ODE} satisfies \ref{Hyp-1}\,-\,\ref{Hyp-3} and \ref{hyp-G}.
Let $\vartheta \in (\varepsilon,\gamma)$ and $\delta>0$ such that
$\vartheta_{\alpha} \in (\varepsilon,\gamma)$ and  $0<\delta<\delta_{1}$.
Then the map $h_{cs}$ defined by \eqref{df:hcs} satisfies the following:
\begin{enumerate}
\item[{\rm(i)}]
$h_{cs}$ is a continuous map, $h_{cs}(t,0)=0$ and $h_{cs}(t,\cdot)$ is a $C^{1,\alpha}$ map for each $t\in \mathbb{R}$.

\vskip 3pt

\item[{\rm(ii)}]
$\partial_{x}h_{cs}(t,0)=0$ and $\|\partial_{x}h_{cs}(t,p_{cs})\|<1/4$ for $t\in \mathbb{R}$ and $p_{cs}\in \mathbb{E}^{cs}(t)$,
where $\partial_{x}h_{cs}$ is the partial derivative of $h_{cs}$ with respect to $p_{cs}$.

\vskip 3pt
\item[{\rm(iii)}]
The graph $\mathcal{G}^{t}_{cs}(\cdot)$ of $h_{cs}(t,\cdot)$ is forward invariant, i.e.,
\[
\Psi(t,\tau)\mathcal{M}^{cs}(\tau)\subset \mathcal{M}^{cs}(t)
\]
for $t\ge \tau$, where
\[
\mathcal{M}^{cs}(t)=\Big\{\mathcal{G}^{t}_{cs}(p_{cs}):\; p_{cs}\in \mathbb{E}^{cs}(t)\Big\},
\qquad
\mathcal{G}^{t}_{cs}(p_{cs})=(p_{cs},h_{cs}(t,p_{cs})).
\]
\end{enumerate}
\end{proposition}

This proposition follows from Lemmas \ref{lm:solu-IM} and \ref{lm:soluIM-prop}
by the standard argument used for autonomous systems (see \cite{Gallay-93,ZSL20} for instance).

Concerning the solutions of equation \eqref{eq:centerunstabsolu}, we have the next lemma.

\begin{lemma}\label{lm:soluunstabim}
Assume that system \eqref{eq:ODE} satisfies \ref{Hyp-1}\,-\,\ref{Hyp-3} and \ref{hyp-G}.
Let $\vartheta \in (\varepsilon,\gamma)$ and $\delta>0$ such that
$\vartheta_{\alpha} \in (\varepsilon,\gamma)$ and  $0<\delta<\delta_{1}$.
Then equation \eqref{eq:centerunstabsolu} has a unique solution $v^-(\cdot,p_{cu})\in \mathcal{E}^{-}_{\tau,\vartheta}$
with  $\Pi_{cu}(\tau)v^{-}(\tau,p_{cu})=p_{cu}\in \mathbb{E}^{cu}(\tau)$ such that
 \[
\|v^-(t,p_{cu})\|\le  K_{\vartheta} e^{\vartheta (\tau-t)}\|p_{cu}\|,
\ \ \ \forall\, \tau \ge t.
\]
Furthermore, $v^-(t,p_{cu})$ is $C^{1,\alpha}$ in $p_{cu}\in \mathbb{E}^{cu}(\tau)$
and the derivative $\partial_{x}v^-(t,p_{cu})$ of $v^-(t,p_{cu})$ with respect to $p_{cu}$ satisfies
\begin{eqnarray*}
\|\partial_{x}v^-(t,p_{cu})\|\le  K_{\vartheta} e^{\vartheta (\tau-t)}
\end{eqnarray*}
for any $\tau \ge t$, and
\begin{eqnarray*}
\| \partial_{x}v^-(t,p_{cu})-\partial_{x}v^-(t,\tilde{p}_{cu})\|
\le  N_{\vartheta}\|p_{cu}-\tilde{p}_{cu}\|^{\alpha} e^{\vartheta_{\alpha}(\tau-t)}
\end{eqnarray*}
for any $\tau \ge t$ and  $p_{cu}, \tilde{p}_{cu}\in \mathbb{E}^{cu}(\tau)$,
where $K_{\vartheta}$ and $N_{\vartheta}$ are defined as in Lemma \ref{lm:soluIM-prop}.
\end{lemma}

This lemma can be proved by a method similar to that in Lemma \ref{lm:soluIM-prop}.

Let $h_{cu}: (\tau,p_{cu})\to \mathbb{E}^{s}(\tau)$ for $(\tau,p_{cu})\in \mathbb{R}\times \mathbb{E}^{cu}(\tau)$ be defined by
\begin{eqnarray}\label{df:hcu}
h_{cu}(\tau,p_{cu})=\int^{\tau}_{-\infty}T(\tau,\theta)\Pi_{s}(\theta)F(\theta,v^{-}(\theta,p_{cu}))\,d\theta,
\end{eqnarray}
where $v^{-}\in \mathcal{E}^{-}_{\tau,\vartheta}$ is the solution of system \eqref{eq:ODE} with $\Pi_{cu}(\tau)v^{-}(\tau,p_{cu})=p_{cu}\in \mathbb{E}^{cu}(\tau)$.

\begin{proposition}[Properties of global center-unstable manifold]
\label{prop:cent-unstabmfd}
Assume that system \eqref{eq:ODE} satisfies \ref{Hyp-1}\,-\,\ref{Hyp-3} and \ref{hyp-G}.
Let $\vartheta \in (\varepsilon,\gamma)$ and $\delta>0$ such that
$\vartheta_{\alpha} \in (\varepsilon,\gamma)$ and  $0<\delta<\delta_{1}$.
Then the map $h_{cu}$ defined by \eqref{df:hcu} satisfies the following:
\begin{enumerate}
\item[{\rm(i)}]
$h_{cu}$ is a continuous map, $h_{cu}(t,0)=0$ and $h_{cu}(t,\cdot)$ is a $C^{1,\alpha}$ map for each $t\in \mathbb{R}$.

\vskip 3pt

\item[{\rm(ii)}]
$\partial_{x}h_{cu}(t,0)=0$ and $\|\partial_{x}h_{cu}(t,p_{cu})\|<1/4$ for $t\in \mathbb{R}$ and $p_{cu}\in \mathbb{E}^{cu}(t)$,
where $\partial_{x}h_{cu}$ is the partial derivative of $h_{cu}$ with respect to $p_{cu}$.

\vskip 3pt
\item[{\rm(iii)}]
The graph $\mathcal{G}^{t}_{cu}(\cdot)$ of $h_{cu}(t,\cdot)$ is backward invariant, i.e.,
\[
\mathcal{M}^{cu}(\tau)\subset \Psi(\tau,t)\mathcal{M}^{cu}(t)
\]
for $\tau \ge  t$, where
\[
\mathcal{M}^{cu}(t)=\Big\{ \mathcal{G}^{t}_{cu}(p_{cu}):\; p_{cu}\in \mathbb{E}^{cu}(t)\Big\},
\qquad
\mathcal{G}^{t}_{cu}(p_{cu})=(p_{cu},h_{cu}(t,p_{cu})).
\]
\end{enumerate}
\end{proposition}

This proposition follows from (ii) of Lemma \ref{lm:solu-IM} and Lemma \ref{lm:soluunstabim}
by the standard argument used for autonomous systems (see \cite[Theorem 4.1]{ZSL20} for instance).

\section{Foliations of invariant manifolds}
\label{sec:foliation-stab}

In this section,
we introduce a modified Lyapunov-Perron equation to construct the stable foliation of the global center-stable manifold.
We establish $C^{1}$ solutions of this equation, prove $C^{1,\beta}$ regularity
of the foliations, and derive the graph representation in Theorem \ref{thm:invfoliat}.

Throughout this section, assume that system \eqref{eq:ODE} satisfies \ref{Hyp-1}\,-\,\ref{Hyp-3} and \ref{hyp-G}.
Let $\vartheta,\omega,\rho\in(\varepsilon,\gamma)$ be any exponents satisfying
\begin{eqnarray}\label{cond:exponent}
\vartheta_{\alpha}=(1+\alpha)\vartheta \in (\varepsilon,\gamma),
\qquad
\varepsilon<\rho<\alpha\omega-\vartheta<\gamma.
\end{eqnarray}
The existence of a common choice satisfying all conditions used below is verified explicitly in
Subsection \ref{sec:smthstableaf}. For each admissible choice, set
\begin{eqnarray}\label{def:delta2}
\delta_{2}=\delta_{2}(\vartheta,\omega,\rho)
:=\min\Big\{ \delta_{1}(\vartheta),\, \frac{1}{d_{\rho}},\, \frac{1}{d_{\omega}} \Big\}.
\end{eqnarray}
We suppress the arguments of $\delta_{2}$. All estimates in this section are conditional
on this fixed but arbitrary admissible choice; after the joint numerical choice in
Subsection \ref{sec:smthstableaf}, both $\delta_{1}$ and $\delta_{2}$ are evaluated at that same choice.
All constants arising in this section (such as $K_{\omega}$, $N_{\rho}$ and $C_{R}$ below) depend only on the constants in \ref{Hyp-1}\,--\,\ref{Hyp-3} and \ref{hyp-G} and on the fixed exponents, but not on the base time $\tau$. This time-uniformity is essential for the main result of this paper.

\subsection{Lyapunov-Perron equation for stable foliations}

Let $x(t;\tau,\xi)$ denote the solution of system \eqref{eq:ODE} with the initial value $x(\tau)=\xi\in \mathcal{E}$.
By Lemmas \ref{lm:solu-IM} and \ref{lm:soluIM-prop},
\[
\mathcal{M}^{cs}(\tau)=\Big\{ \xi \in \mathcal{E}:\;\sup_{t \in [\tau,+\infty)} e^{-\vartheta (t-\tau)}\|x(t;\tau,\xi)\| <+\infty\Big\}.
\]
Let the map $h_{cs}$ be defined as in Proposition \ref{prop:cent-stabmfd}.
The stable foliation $\mathcal{F}^{s}(\tau)$ of $\mathcal{M}^{cs}(\tau)$ is defined as the disjoint decomposition of $\mathcal{M}^{cs}(\tau)$
into the subsets given by
\[
\mathcal{F}^{s}(\tau,\xi)=\Big\{\zeta\in \mathcal{M}^{cs}(\tau):\;
    \sup_{t \in [\tau,+\infty)} e^{\omega (t-\tau)}\|x(t;\tau,\zeta)-x(t;\tau,\xi)\| <+\infty\Big\},
    \ \ \ \xi=(p_{cs},h_{cs}(\tau,p_{cs}))
\]
for the exponent $\omega$ fixed in \eqref{cond:exponent}.
The sets $\mathcal{F}^{s}(\tau,\xi)$ for $\xi\in \mathcal{M}^{cs}(\tau)$ are called the stable leaves.
It will be shown in Theorem \ref{thm:invfoliat} that each stable leaf is a $C^{1,\beta}$ graph over $\mathbb{E}^{s}(\tau)$, and hence an injectively immersed connected submanifold of $\mathcal{M}^{cs}(\tau)$.
The stable leaves $\mathcal{F}^{s}(\tau,\xi)$, $\xi\in \mathcal{M}^{cs}(\tau)$,
induce an equivalence relation on $\mathcal{M}^{cs}(\tau)$, denoted by $\sim_{s}$. Precisely,
$\xi \sim_{s} \zeta$ if and only if $\xi$ and $\zeta$ lie on the same leaf.
Furthermore, the family of $\mathcal{F}^{s}(\tau,\xi)$ for $\tau\in\mathbb{R}$
and $\xi\in\mathcal{M}^{cs}(\tau)$ satisfies the forward-invariance inclusion
\[
\Psi(t,\tau)(\mathcal{F}^{s}(\tau,\xi))
\subset\mathcal{F}^{s}(t,\Psi(t,\tau)\xi),
\qquad \xi=(p_{cs},h_{cs}(\tau,p_{cs})),\quad t\ge\tau.
\]

Fix a time $\tau \in \mathbb{R}$.
Let $\mathcal{C}^{+}_{\tau,\omega}$ denote the set of continuous maps $\phi:[\tau,+\infty)\to \mathcal{E}$
such that
\[
\|\phi\|_{\mathcal{C}^{+}_{\tau,\omega}}
:=\sup_{t\in [\tau,+\infty)} e^{\omega (t-\tau)}\|\phi(t)\|<+\infty.
\]
The space $(\mathcal{C}^{+}_{\tau,\omega},\|\cdot\|_{\mathcal{C}^{+}_{\tau,\omega}})$ is a Banach space.

\begin{lemma}\label{lm:LPEstab}
Assume that  $(p,q_{s})\in \mathcal{M}^{cs}(\tau) \times \mathbb{E}^{s}(\tau)$
and $\phi\in \mathcal{C}^{+}_{\tau,\omega}$ with $\Pi_{s}(\tau)\phi(\tau)=\Pi_{s}(\tau)(q_{s}-p)$. Then
$\phi$ satisfies
\begin{eqnarray}
\phi(t)=x(t;\tau,p+\phi(\tau))-x(t;\tau,p), \qquad t\ge \tau,
\end{eqnarray}
and $p+\phi(\tau)\in \mathcal{M}^{cs}(\tau)$
if and only if $\phi$ satisfies the Lyapunov-Perron equation:
\begin{eqnarray}\label{eq:LPEstab}
\begin{aligned}
\phi(t)
   =  & \ T(t,\tau)\Pi_{s}(\tau)(q_{s}-p) +\int_{\tau}^{t}T(t,\theta)\Pi_{s}(\theta)\Big\{F(\theta,x(\theta;\tau,p)+\phi(\theta))-F(\theta,x(\theta;\tau,p)) \Big\}\,d\theta  \\
      & \  -\int_{t}^{+\infty}T(t,\theta)\Pi_{cu}(\theta)\Big\{F(\theta,x(\theta;\tau,p)+\phi(\theta))-F(\theta,x(\theta;\tau,p)) \Big\}\,d\theta,
\qquad t\ge \tau.
\end{aligned}
\end{eqnarray}
\end{lemma}
\begin{proof}
Assume that $\phi(t)=x(t;\tau,p+\phi(\tau))-x(t;\tau,p)$ for all $t\ge \tau$ and $p+\phi(\tau)\in \mathcal{M}^{cs}(\tau)$.
Since  $p$ and $p+\phi(\tau)$ are in $\mathcal{M}^{cs}(\tau)$,
using (i) of Lemma \ref{lm:solu-IM} yields
\begin{eqnarray}\label{eq:phis}
\begin{aligned}
\phi(t)
   =  & \ T(t,\tau)\Pi_{cs}(\tau)\phi(\tau)
        +\int_{\tau}^{t}T(t,\theta)\Pi_{cs}(\theta)\Big\{F(\theta,x(\theta;\tau,p)+\phi(\theta))-F(\theta,x(\theta;\tau,p)) \Big\}\,d\theta  \\
      & \  -\int_{t}^{+\infty}T(t,\theta)\Pi_{u}(\theta)\Big\{F(\theta,x(\theta;\tau,p)+\phi(\theta))-F(\theta,x(\theta;\tau,p)) \Big\}\,d\theta.
\end{aligned}
\end{eqnarray}
By \ref{Hyp-2} and \ref{Hyp-3},
\begin{eqnarray}\label{eq:center-direct}
\Pi_{c}(t)\phi(t)
   = T(t,\tau)\Pi_{c}(\tau)\phi(\tau)  +\int_{\tau}^{t}T(t,\theta)\Pi_{c}(\theta)\Big\{F(\theta,x(\theta;\tau,p)+\phi(\theta))-F(\theta,x(\theta;\tau,p)) \Big\}\,d\theta.
\end{eqnarray}
Accordingly, we get that
\begin{eqnarray}\label{eq:cdirect-IV}
\begin{aligned}
\Pi_{c}(\tau)\phi(\tau)
   =  T(\tau,t)\Pi_{c}(t)\phi(t) -\int_{\tau}^{t}T(\tau,\theta)\Pi_{c}(\theta)\Big\{F(\theta,x(\theta;\tau,p)+\phi(\theta))-F(\theta,x(\theta;\tau,p)) \Big\}\,d\theta.
\end{aligned}
\end{eqnarray}
By \ref{Hyp-2} and \ref{hyp-G}, the two terms on the right-hand side satisfy the following estimates:
\begin{eqnarray*}
\|T(\tau,t)\Pi_{c}(t)\phi(t)\|\le  Ke^{(\varepsilon-\omega)(t-\tau)}\|\phi\|_{\mathcal{C}^{+}_{\tau,\omega}}
\end{eqnarray*}
and
\begin{eqnarray*}
&& \|\int_{\tau}^{t}T(\tau,\theta)\Pi_{c}(\theta)\Big\{F(\theta,x(\theta;\tau,p)+\phi(\theta))-F(\theta,x(\theta;\tau,p)) \Big\}\,d\theta\| \\
&&\ \ \  \le  \int_{\tau}^{t} Ke^{\varepsilon(\theta-\tau)}\cdot \delta \|\phi\|_{\mathcal{C}^{+}_{\tau,\omega}} e^{-\omega(\theta-\tau)} \,d\theta
\le  \frac{\delta K}{\omega-\varepsilon}\|\phi\|_{\mathcal{C}^{+}_{\tau,\omega}}
\end{eqnarray*}
for all $t\ge \tau$,
where we use $\omega\in (\varepsilon,\gamma)$ and $\phi\in \mathcal{C}^{+}_{\tau,\omega}$.
Consequently, letting $t\to +\infty$ in \eqref{eq:cdirect-IV} yields
\begin{eqnarray*}
\Pi_{c}(\tau)\phi(\tau)=
   -\int_{\tau}^{+\infty}T(\tau,\theta)\Pi_{c}(\theta)\Big\{F(\theta,x(\theta;\tau,p)+\phi(\theta))-F(\theta,x(\theta;\tau,p)) \Big\}\,d\theta,
\end{eqnarray*}
where the integral is well defined by the above estimates.
Substituting it into \eqref{eq:center-direct}, we get
\[
\Pi_{c}(t)\phi(t)
   =-\int_{t}^{+\infty}T(t,\theta)\Pi_{c}(\theta)\Big\{F(\theta,x(\theta;\tau,p)+\phi(\theta))-F(\theta,x(\theta;\tau,p)) \Big\}\,d\theta.
\]
This together with \eqref{eq:phis} yields
\begin{eqnarray*}
\begin{aligned}
\phi(t)
   =  & \ T(t,\tau)\Pi_{s}(\tau)\phi(\tau)
         +\int_{\tau}^{t}T(t,\theta)\Pi_{s}(\theta)\Big\{F(\theta,x(\theta;\tau,p)+\phi(\theta))-F(\theta,x(\theta;\tau,p)) \Big\}\,d\theta  \\
      & \  -\int_{t}^{+\infty}T(t,\theta)\Pi_{cu}(\theta)\Big\{F(\theta,x(\theta;\tau,p)+\phi(\theta))-F(\theta,x(\theta;\tau,p)) \Big\}\,d\theta.
\end{aligned}
\end{eqnarray*}
Therefore, we obtain the necessity  by using $\Pi_{s}(\tau)\phi(\tau)=\Pi_{s}(\tau)(q_{s}-p)$.

Suppose that $\phi$ satisfies the Lyapunov-Perron equation \eqref{eq:LPEstab}.
Letting $t=\tau$ in \eqref{eq:LPEstab} yields
\[
\phi(\tau)=\Pi_{s}(\tau)(q_{s}-p)-\int_{\tau}^{+\infty}T(\tau,\theta)\Pi_{cu}(\theta)\Big\{F(\theta,x(\theta;\tau,p)+\phi(\theta))-F(\theta,x(\theta;\tau,p)) \Big\}\,d\theta.
\]
Accordingly, using the condition $\Pi_{s}(\tau)\phi(\tau)=\Pi_{s}(\tau)(q_{s}-p)$, we get that
\begin{eqnarray*}
\Pi_{s}(\tau)\phi(\tau)=
   \phi(\tau)
   +\int_{\tau}^{+\infty}T(\tau,\theta)\Pi_{cu}(\theta)\Big\{F(\theta,x(\theta;\tau,p)+\phi(\theta))-F(\theta,x(\theta;\tau,p)) \Big\}\,d\theta.
\end{eqnarray*}
Substituting it into the first term on the right-hand side of \eqref{eq:LPEstab},
we get that
\begin{eqnarray*}
\begin{aligned}
\phi(t)
   =  & \ T(t,\tau)\phi(\tau)
         +\int_{\tau}^{t}T(t,\theta)\Pi_{cu}(\theta)\Big\{F(\theta,x(\theta;\tau,p)+\phi(\theta))-F(\theta,x(\theta;\tau,p)) \Big\}\,d\theta \\
         &\quad+\int_{t}^{+\infty}T(t,\theta)\Pi_{cu}(\theta)\Big\{F(\theta,x(\theta;\tau,p)+\phi(\theta))-F(\theta,x(\theta;\tau,p)) \Big\}\,d\theta \\
      & \ +\int_{\tau}^{t}T(t,\theta)\Pi_{s}(\theta)\Big\{F(\theta,x(\theta;\tau,p)+\phi(\theta))-F(\theta,x(\theta;\tau,p)) \Big\}\,d\theta  \\
      & \  -\int_{t}^{+\infty}T(t,\theta)\Pi_{cu}(\theta)\Big\{F(\theta,x(\theta;\tau,p)+\phi(\theta))-F(\theta,x(\theta;\tau,p)) \Big\}\,d\theta  \\
   =  & \ T(t,\tau)\phi(\tau)
          +\int_{\tau}^{t}T(t,\theta)\Big\{F(\theta,x(\theta;\tau,p)+\phi(\theta))-F(\theta,x(\theta;\tau,p)) \Big\}\,d\theta.
\end{aligned}
\end{eqnarray*}
Using \ref{Hyp-3} yields
\[
x(t;\tau,p)=T(t,\tau)p+\int_{\tau}^{t}T(t,\theta)F(\theta,x(\theta;\tau,p))\,d\theta.
\]
Accordingly, we get
\[
x(t;\tau,p)+\phi(t)
    =T(t,\tau)(p+\phi(\tau))+\int_{\tau}^{t}T(t,\theta)F(\theta,x(\theta;\tau,p)+\phi(\theta))\,d\theta.
\]
By the uniqueness assumption in  \ref{Hyp-3}, we get
\begin{eqnarray}
x(t;\tau,p)+\phi(t)=x(t;\tau,p+\phi(\tau)),
 \ \ \ t\ge \tau.
\end{eqnarray}
Finally, we prove $p+\phi(\tau)\in \mathcal{M}^{cs}(\tau)$ by using Lemma \ref{lm:solu-IM}.
Letting $t=\tau$ in \eqref{eq:LPEstab} yields
\begin{eqnarray}
\Pi_{c}(\tau)\phi(\tau)
  = -\int_{\tau}^{+\infty}T(\tau,\theta)\Pi_{c}(\theta)\Big\{F(\theta,x(\theta;\tau,p)+\phi(\theta))-F(\theta,x(\theta;\tau,p)) \Big\}\,d\theta.
\end{eqnarray}
Then we write \eqref{eq:LPEstab} as
\begin{eqnarray*}
\begin{aligned}
\phi(t)
   =  & \ T(t,\tau)\Pi_{cs}(\tau)\phi(\tau)
         +\int_{\tau}^{t}T(t,\theta)\Pi_{cs}(\theta)\Big\{F(\theta,x(\theta;\tau,p)+\phi(\theta))-F(\theta,x(\theta;\tau,p)) \Big\}\,d\theta  \\
      & \  -\int_{t}^{+\infty}T(t,\theta)\Pi_{u}(\theta)\Big\{F(\theta,x(\theta;\tau,p)+\phi(\theta))-F(\theta,x(\theta;\tau,p)) \Big\}\,d\theta.
\end{aligned}
\end{eqnarray*}
Additionally, using (i) of Lemma \ref{lm:solu-IM} yields
\begin{eqnarray*}
x(t;\tau,p)=T(t,\tau)\Pi_{cs}(\tau)p
    +\int_{\tau}^{t}T(t,\theta)\Pi_{cs}(\theta)F(\theta,x(\theta;\tau,p))\,d\theta-\int_{t}^{+\infty}T(t,\theta)\Pi_{u}(\theta)F(\theta,x(\theta;\tau,p))\,d\theta.
\end{eqnarray*}
Since $x(t;\tau,p+\phi(\tau))=\phi(t)+x(t;\tau,p)$,
we have that $x(\cdot;\tau,p+\phi(\tau))\in \mathcal{E}^{+}_{\tau,\vartheta}$ and
\begin{eqnarray*}
x(t;\tau,p+\phi(\tau))
\!\!\!&=&\!\!\! T(t,\tau)\Pi_{cs}(\tau)(p+\phi(\tau))
                +\int_{\tau}^{t}T(t,\theta)\Pi_{cs}(\theta)F(\theta,x(\theta;\tau,p+\phi(\tau)))\,d\theta \\
\!\!\!& &\!\!\!
                 -\int_{t}^{+\infty}T(t,\theta)\Pi_{u}(\theta)F(\theta,x(\theta;\tau,p+\phi(\tau)))\,d\theta.
\end{eqnarray*}
Then $p+\phi(\tau)\in \mathcal{M}^{cs}(\tau)$ because of Lemma \ref{lm:solu-IM}.
This proves the sufficiency.
\end{proof}

In contrast to the classical approach (see, e.g., \cite{BV08,CHT97,DZZ20,Henry-81}),
which typically discusses the stable foliation for the full system \eqref{eq:ODE},
we introduce a modified Lyapunov-Perron equation \eqref{eq:LPEstab} using
the explicit expression of solutions along the center-stable manifold.
This formulation uses only orbits on the center-stable manifold and therefore does not require invertibility of the ambient evolution.

We now investigate the solutions to the Lyapunov-Perron equation \eqref{eq:LPEstab}.
For each $R>0$, set
\begin{eqnarray}
\mathbb{B}_{R}:=\Big\{(p_{cs},q_{s})\in \mathbb{E}^{cs}(\tau)\times \mathbb{E}^{s}(\tau):\; \|p_{cs}\|+\|q_{s}\|\le R\Big\},
\end{eqnarray}
and let $\mathcal{C}^{+}_{\tau,\omega,R}$ denote
the set of continuous maps $\phi:[\tau,+\infty)\times \mathbb{B}_{R} \to \mathcal{E}$ such that
\[
\|\phi\|_{\mathcal{C}^{+}_{\tau,\omega,R}}
:=\sup_{t\in [\tau,+\infty),\, (p_{cs},q_{s})\in \mathbb{B}_{R}}
    e^{\omega (t-\tau)} \|\phi(t,p_{cs},q_{s})\|<+\infty.
\]
The space $(\mathcal{C}^{+}_{\tau,\omega,R},\|\cdot\|_{\mathcal{C}^{+}_{\tau,\omega,R}})$ is a Banach space.

Let $v^+(t,p_{cs})$ be defined as in Lemma \ref{lm:soluIM-prop}.
When no confusion arises, we sometimes write it as $v^+(t)$ for short.
For each $R>0$ and $\phi\in \mathcal{C}^{+}_{\tau,\omega,R}$,
we define $\mathcal{S}(\phi):\; [\tau,+\infty)\times \mathbb{B}_{R} \to \mathcal{E}$ by
\begin{eqnarray}\label{df:Smap}
\begin{aligned}
\mathcal{S}(\phi)(t,p_{cs},q_{s})
   =  & \ T(t,\tau)\Pi_{s}(\tau)(q_{s}-p_{cs})
         + \int_{\tau}^{t}T(t,\theta)\Pi_{s}(\theta)\Big\{F(\theta,v^+(\theta)+\phi(\theta,p_{cs},q_{s}))-F(\theta,v^+(\theta)) \Big\}\,d\theta  \\
      & \  -\int_{t}^{+\infty}T(t,\theta)\Pi_{cu}(\theta)\Big\{F(\theta,v^+(\theta)+\phi(\theta,p_{cs},q_{s}))-F(\theta,v^+(\theta)) \Big\}\,d\theta.
\end{aligned}
\end{eqnarray}
Since the definition of $\mathcal{S}(\phi)(t,p_{cs},q_{s})$ in \eqref{df:Smap} only involves the values of $\phi$ at the same base point $(p_{cs},q_{s})$, the fixed points of $\mathcal{S}$ in $\mathcal{C}^{+}_{\tau,\omega,R}$ for every $R>0$ are exactly the restrictions of the solutions to the Lyapunov-Perron equation \eqref{eq:LPEstab}.
For each $p\in \mathcal{M}^{cs}(\tau)$,
there exists $p_{cs}\in \mathbb{E}^{cs}(\tau)$ such that $p=(p_{cs},h_{cs}(\tau,p_{cs}))$ because of Proposition \ref{prop:cent-stabmfd}.
Furthermore, by Lemma \ref{lm:soluIM-prop},
we can write $x(t;\tau,p)$ in \eqref{eq:LPEstab} as
\(x(t;\tau,p)=v^+(t,p_{cs})\) for $t\ge \tau$.

Concerning the fixed points of $\mathcal{S}$ in $\mathcal{C}^{+}_{\tau,\omega,R}$,
we have the next lemma.

\begin{lemma}\label{lm:Scontr}
Fix any $R>0$.
If $\phi\in \mathcal{C}^{+}_{\tau,\omega,R}$, then $\mathcal{S}(\phi)\in \mathcal{C}^{+}_{\tau,\omega,R}$.
Moreover, if $\delta$ satisfies $0<\delta<\delta_{2}$,
where $\delta_{2}$ is defined by \eqref{def:delta2},
then $\mathcal{S}:\;  \mathcal{C}^{+}_{\tau,\omega,R} \to \mathcal{C}^{+}_{\tau,\omega,R}$ is a contraction that has a unique fixed point $\phi^{\star}_{R}$ in $\mathcal{C}^{+}_{\tau,\omega,R}$ satisfying
\begin{eqnarray}\label{est:phistarR}
\|\phi^{\star}_{R}\|_{\mathcal{C}^{+}_{\tau,\omega,R}}\le  K_{\omega}R,
\qquad
K_{\omega}=K(1-\delta d_{\omega})^{-1}.
\end{eqnarray}
Furthermore, there exists a unique map
$\phi^{\star}:\;[\tau,+\infty)\times \mathbb{E}^{cs}(\tau)\times \mathbb{E}^{s}(\tau)\to \mathcal{E}$
such that the restriction of $\phi^{\star}$ to $[\tau,+\infty)\times \mathbb{B}_{R}$ coincides with $\phi^{\star}_{R}$
for every $R>0$, and
\begin{eqnarray}\label{est:phistarglob}
\|\phi^{\star}(t,p_{cs},q_{s})\|
\le K_{\omega}\big(\|p_{cs}\|+\|q_{s}\|\big)e^{-\omega(t-\tau)},
\ \ \ (t,p_{cs},q_{s})\in [\tau,+\infty)\times \mathbb{E}^{cs}(\tau)\times \mathbb{E}^{s}(\tau).
\end{eqnarray}
\end{lemma}
\begin{proof}
We first prove that $\mathcal{S}(\phi)$ is well defined for each $\phi\in \mathcal{C}^{+}_{\tau,\omega,R}$.
For each $\phi\in \mathcal{C}^{+}_{\tau,\omega,R}$, we have
\begin{eqnarray*}
&& \big\| \int_{t}^{+\infty}T(t,\theta)\Pi_{cu}(\theta)\Big\{F(\theta,v^+(\theta)+\phi(\theta,p_{cs},q_{s}))-F(\theta,v^+(\theta)) \Big\}\,d\theta \big\| \\
&&\ \ \ \le  \int_{t}^{+\infty}Ke^{\varepsilon(\theta-t)}\cdot \delta e^{-\omega(\theta-\tau)}\|\phi\|_{\mathcal{C}^{+}_{\tau,\omega,R}} \,d\theta
         \le  \frac{\delta K}{\omega-\varepsilon}\|\phi\|_{\mathcal{C}^{+}_{\tau,\omega,R}}e^{-\omega(t-\tau)}
\end{eqnarray*}
for all $t\ge \tau$ and $(p_{cs},q_{s})\in \mathbb{B}_{R}$, where we use $\omega\in (\varepsilon,\gamma)$ to get the last line.
This implies that  $\mathcal{S}(\phi)$  is well defined.

If $\phi\in \mathcal{C}^{+}_{\tau,\omega,R}$,
then by Lemma \ref{lm:soluIM-prop},
we see that $\mathcal{S}(\phi)(t,p_{cs},q_{s})$ is continuous in $(t,p_{cs},q_{s})$.
To prove the first assertion, we show that $\|\mathcal{S}(\phi)\|_{\mathcal{C}^{+}_{\tau,\omega,R}}<+\infty$.
By \ref{Hyp-2}, we have the following estimates:
\begin{eqnarray*}
\|\mathcal{S}(\phi)(t,p_{cs},q_{s})\|
\!\!\!& \le  &\!\!\! \|T(t,\tau)\Pi_{s}(\tau)(q_{s}-p_{cs})\|
   +\big\| \int_{\tau}^{t}T(t,\theta)\Pi_{s}(\theta)\Big\{F(\theta,v^+(\theta)+\phi(\theta,p_{cs},q_{s}))-F(\theta,v^+(\theta)) \Big\}\,d\theta \big\|  \\
\!\!\!&    &\!\!\!
      + \big\|  \int_{t}^{+\infty}T(t,\theta)\Pi_{cu}(\theta)\Big\{F(\theta,v^+(\theta)+\phi(\theta,p_{cs},q_{s}))-F(\theta,v^+(\theta)) \Big\}\,d\theta \big\| \\
\!\!\!&\le &\!\!\!
     KRe^{-\gamma(t-\tau)}+
    \int_{\tau}^{t} Ke^{-\gamma (t-\theta)}\cdot \delta e^{-\omega(\theta-\tau)}\|\phi\|_{\mathcal{C}^{+}_{\tau,\omega,R}}\,d\theta
    +\frac{\delta K}{\omega-\varepsilon}\|\phi\|_{\mathcal{C}^{+}_{\tau,\omega,R}}e^{-\omega(t-\tau)} \\
\!\!\!&\le &\!\!\!
   \left(KR+ \delta d_{\omega} \|\phi\|_{\mathcal{C}^{+}_{\tau,\omega,R}} \right) e^{-\omega(t-\tau)}
\end{eqnarray*}
for all $t\ge \tau$ and $(p_{cs},q_{s})\in \mathbb{B}_{R}$. Accordingly, we have
\begin{eqnarray}\label{est:phis}
\|\mathcal{S}(\phi)\|_{\mathcal{C}^{+}_{\tau,\omega,R}}
\le KR+ \delta d_{\omega} \|\phi\|_{\mathcal{C}^{+}_{\tau,\omega,R}}.
\end{eqnarray}
Then $\mathcal{S}(\phi) \in \mathcal{C}^{+}_{\tau,\omega,R}$. This proves the first assertion.

To prove that $\mathcal{S}$ is a contraction, suppose that $\phi,\tilde{\phi}\in \mathcal{C}^{+}_{\tau,\omega,R}$,
using \ref{Hyp-2} and \ref{hyp-G} yields
\begin{eqnarray*}
&&\|\mathcal{S}(\phi)(t,p_{cs},q_{s})-\mathcal{S}(\tilde{\phi})(t,p_{cs},q_{s})\| \\
&&\ \ \  \le
    \big\| \int_{\tau}^{t}T(t,\theta)\Pi_{s}(\theta)\Big\{F(\theta,v^+(\theta)+\phi(\theta,p_{cs},q_{s}))
        -F(\theta,v^+(\theta)+\tilde{\phi}(\theta,p_{cs},q_{s})) \Big\}\,d\theta \big\|  \\
&&\ \ \ \ \ \
      + \big\|  \int_{t}^{+\infty}T(t,\theta)\Pi_{cu}(\theta)\Big\{F(\theta,v^+(\theta)+\phi(\theta,p_{cs},q_{s}))
        -F(\theta,v^+(\theta)+\tilde{\phi}(\theta,p_{cs},q_{s}))\Big\}\,d\theta \big\| \\
&&\ \ \  \le
    \int_{\tau}^{t} Ke^{-\gamma (t-\theta)}\cdot \delta e^{-\omega(\theta-\tau)}\|\phi-\tilde{\phi}\|_{\mathcal{C}^{+}_{\tau,\omega,R}}\,d\theta
      + \int_{t}^{+\infty}Ke^{\varepsilon (\theta-t)}\cdot \delta e^{-\omega(\theta-\tau)}\|\phi-\tilde{\phi}\|_{\mathcal{C}^{+}_{\tau,\omega,R}} \,d\theta \\
&&\ \ \  \le
    \frac{\delta K}{\gamma-\omega}\|\phi-\tilde{\phi}\|_{\mathcal{C}^{+}_{\tau,\omega,R}}e^{-\omega(t-\tau)}
    +\frac{\delta K}{\omega-\varepsilon}\|\phi-\tilde{\phi}\|_{\mathcal{C}^{+}_{\tau,\omega,R}}e^{-\omega(t-\tau)} \\
&&\ \ \  \le
    \delta d_{\omega} \|\phi-\tilde{\phi}\|_{\mathcal{C}^{+}_{\tau,\omega,R}} e^{-\omega(t-\tau)}
\end{eqnarray*}
for all $t\ge \tau$ and $(p_{cs},q_{s})\in \mathbb{B}_{R}$. It follows that
\[
\|\mathcal{S}(\phi)-\mathcal{S}(\tilde{\phi})\|_{\mathcal{C}^{+}_{\tau,\omega,R}}
   \le  \delta d_{\omega} \|\phi-\tilde{\phi}\|_{\mathcal{C}^{+}_{\tau,\omega,R}}.
\]
Then $\mathcal{S}:\; \mathcal{C}^{+}_{\tau,\omega,R}\to \mathcal{C}^{+}_{\tau,\omega,R}$ is a contraction
because of \eqref{def:delta2}.
By the Banach fixed point theorem, the map $\mathcal{S}$ has a unique fixed point in $\mathcal{C}^{+}_{\tau,\omega,R}$
that is denoted by $\phi^{\star}_{R}$. Accordingly, by \eqref{est:phis} we get
\[
\|\phi^{\star}_{R}\|_{\mathcal{C}^{+}_{\tau,\omega,R}}\le  KR+ \delta d_{\omega} \|\phi^{\star}_{R}\|_{\mathcal{C}^{+}_{\tau,\omega,R}},
\]
yielding that $\|\phi^{\star}_{R}\|_{\mathcal{C}^{+}_{\tau,\omega,R}}\le  K_{\omega}R$.

Moreover, take any $R'\ge R>0$.
Since the definition of $\mathcal{S}(\phi)(t,p_{cs},q_{s})$ in \eqref{df:Smap} only involves the values of
$\phi$ at the same base point $(p_{cs},q_{s})$, the restriction of $\phi^{\star}_{R'}$ to
$[\tau,+\infty)\times \mathbb{B}_{R}$ belongs to $\mathcal{C}^{+}_{\tau,\omega,R}$
and is also a fixed point of the contraction $\mathcal{S}$ in
$\mathcal{C}^{+}_{\tau,\omega,R}$.
By the uniqueness of the fixed point of $\mathcal{S}$ in $\mathcal{C}^{+}_{\tau,\omega,R}$,
we get that $\phi^{\star}_{R'}=\phi^{\star}_{R}$ on $[\tau,+\infty)\times \mathbb{B}_{R}$.
Hence there is a unique map $\phi^{\star}$ on
$[\tau,+\infty)\times \mathbb{E}^{cs}(\tau)\times \mathbb{E}^{s}(\tau)$
whose restriction to $[\tau,+\infty)\times \mathbb{B}_{R}$ is $\phi^{\star}_{R}$ for every $R>0$.
Finally, \eqref{est:phistarglob} follows from \eqref{est:phistarR} by taking
$R=\|p_{cs}\|+\|q_{s}\|$.
This completes the proof.
\end{proof}

Next, we prove that the fixed point $\phi^{\star}:\;[\tau,+\infty)\times \mathbb{E}^{cs}(\tau)\times \mathbb{E}^{s}(\tau) \to \mathcal{E}$
is $C^{1}$ in $(p_{cs},q_{s})\in \mathbb{E}^{cs}(\tau)\times \mathbb{E}^{s}(\tau)$.
The proof is based on the fiber contraction theorem (see Appendix \ref{sec:app-FCT}).

For each $\tau \in \mathbb{R}$,
let $\mathbb{E}^{cs}(\tau)\times \mathbb{E}^{s}(\tau)$ be equipped with
the norm as the sum of the norms of the components,
and $\mathcal{L}(\mathbb{E}^{cs}(\tau)\times \mathbb{E}^{s}(\tau),\mathcal{E})$ denote the set of linear operators
from $\mathbb{E}^{cs}(\tau)\times \mathbb{E}^{s}(\tau)$ to $\mathcal{E}$ which are equipped with the usual operator norm
still denoted by $\|\cdot\|$ for convenience.
For $\rho\in (\varepsilon,\gamma)$ and $R>0$,
we use $\tilde{\mathcal{C}}^{+}_{\tau,\rho,R}$  to denote the set of continuous maps
$\psi: \; [\tau,+\infty)\times \mathbb{B}_{R} \to \mathcal{L}(\mathbb{E}^{cs}(\tau)\times \mathbb{E}^{s}(\tau),\mathcal{E})$
such that
\[
\|\psi\|_{\tilde{\mathcal{C}}^{+}_{\tau,\rho,R}}
:=\sup_{t\in [\tau,+\infty),\, (p_{cs},q_{s})\in \mathbb{B}_{R}} e^{\rho  (t-\tau)}\|\psi(t,p_{cs},q_{s})\|<+\infty.
\]
The space $(\tilde{\mathcal{C}}^{+}_{\tau,\rho,R},\|\cdot\|_{\tilde{\mathcal{C}}^{+}_{\tau,\rho,R}})$ is a Banach space.
Furthermore, by the definition of the norm $\|\cdot\|_{\mathcal{C}^{+}_{\tau,\omega,R}}$,
for each $\phi\in \mathcal{C}^{+}_{\tau,\omega,R}$ we have
\begin{eqnarray}
\|\phi(\theta,p_{cs},q_{s})\|
\le \|\phi\|_{\mathcal{C}^{+}_{\tau,\omega,R}}e^{-\omega(\theta-\tau)},
\qquad \theta\ge \tau,\ (p_{cs},q_{s})\in \mathbb{B}_{R},
\end{eqnarray}
and hence {\rm\ref{hyp-G}(iii)} yields the H\"{o}lder estimate
\begin{eqnarray}\label{est:Qholder}
\|\partial_{x}F(\theta,v^+(\theta,p_{cs})+\phi(\theta,p_{cs},q_{s}))-\partial_{x}F(\theta,v^+(\theta,p_{cs}))\|
\le B\|\phi\|^{\alpha}_{\mathcal{C}^{+}_{\tau,\omega,R}}e^{-\alpha\omega(\theta-\tau)}.
\end{eqnarray}

For each $(\phi,\psi)\in \mathcal{C}^{+}_{\tau,\omega,R}\times \tilde{\mathcal{C}}^{+}_{\tau,\rho,R}$,
let us abbreviate $v^+(\theta,p_{cs})$, $\phi(\theta,p_{cs},q_{s})$ and $\psi(\theta,p_{cs},q_{s})$
to $v^+(\theta)$, $\phi(\theta)$ and $\psi(\theta)$ for brevity and then define $\mathcal{Q}(\phi,\psi):\;[\tau,+\infty)\times \mathbb{E}^{cs}(\tau)\times \mathbb{E}^{s}(\tau)
\to \mathcal{L}(\mathbb{E}^{cs}(\tau)\times \mathbb{E}^{s}(\tau),\mathcal{E})$ by
\begin{eqnarray}\label{df:Q}
\begin{aligned}
& \mathcal{Q}(\phi,\psi)(t,p_{cs},q_{s})=
   (-T(t,\tau)\Pi_{s}(\tau),T(t,\tau)) \\
& \ \ \ \ \   +\int_{\tau}^{t}T(t,\theta)\Pi_{s}(\theta)\Big\{\partial_{x}F(\theta,v^+(\theta)+\phi(\theta))(Dv^+(\theta)+\psi(\theta))
 -\partial_{x}F(\theta,v^+(\theta))Dv^+(\theta) \Big\}\,d\theta \\
& \ \ \ \ \   -\int_{t}^{+\infty}T(t,\theta)\Pi_{cu}(\theta)\Big\{\partial_{x}F(\theta,v^+(\theta)+\phi(\theta))(Dv^+(\theta)+\psi(\theta))
-\partial_{x}F(\theta,v^+(\theta))Dv^+(\theta) \Big\}\,d\theta.
\end{aligned}
\end{eqnarray}
Here, $Dv^+(\theta)$ is the derivative of $v^+(t,p_{cs})$ with respect to $(p_{cs},q_{s})$.
By definition, $Dv^+(\theta)\zeta=\partial_{x}v^+(\theta)\zeta_{1}$ for each $\zeta=(\zeta_{1},\zeta_{2})\in \mathbb{E}^{cs}(\tau)\times \mathbb{E}^{s}(\tau)$.
Through this map and $\mathcal{S}$ in \eqref{df:Smap},  we define $\mathcal{T}(\phi,\psi)$ by
\begin{eqnarray}\label{df:mcalT}
\mathcal{T}(\phi,\psi):=(\mathcal{S}(\phi),\mathcal{Q}(\phi,\psi)),
\qquad (\phi,\psi) \in \mathcal{C}^{+}_{\tau,\omega,R}\times \tilde{\mathcal{C}}^{+}_{\tau,\rho,R}.
\end{eqnarray}
In the following, we present some properties of the map $\mathcal{T}$ if $0<\delta<\delta_{2}$.

\begin{lemma}\label{lm:Tfibcontract}
Assume that  $\delta$ satisfies $0<\delta<\delta_{2}$,
where $\delta_{2}$ is defined by \eqref{def:delta2}.
Then for each $R>0$, $\mathcal{T}$ is a continuous fiber contraction on
$\mathcal{C}^{+}_{\tau,\omega,R}\times \tilde{\mathcal{C}}^{+}_{\tau,\rho,R}$ that has a unique fixed point
$(\phi^{\star}_{R},\psi^{\star}_{R}) \in \mathcal{C}^{+}_{\tau,\omega,R}\times \tilde{\mathcal{C}}^{+}_{\tau,\rho,R}$ satisfying
\begin{eqnarray}\label{est:psistar}
\|\psi^{\star}_{R}\|_{\tilde{\mathcal{C}}^{+}_{\tau,\rho,R}} \le  N_{\rho}(1+R^{\alpha}),
\qquad
N_{\rho}=(1-\delta d_{\rho})^{-1}( K+BK_{\vartheta}K^{\alpha}_{\omega}d_{\rho}).
\end{eqnarray}
Moreover, there exists a unique map
$\psi^{\star}:\;[\tau,+\infty)\times \mathbb{E}^{cs}(\tau)\times \mathbb{E}^{s}(\tau)\to \mathcal{L}(\mathbb{E}^{cs}(\tau)\times \mathbb{E}^{s}(\tau),\mathcal{E})$
such that the restriction of $\psi^{\star}$ to $[\tau,+\infty)\times \mathbb{B}_{R}$ coincides with $\psi^{\star}_{R}$
for every $R>0$, and
\begin{eqnarray}\label{est:psistarglob}
e^{\rho(t-\tau)}\|\psi^{\star}(t,p_{cs},q_{s})\|
\le N_{\rho}\Big(1+\big(\|p_{cs}\|+\|q_{s}\|\big)^{\alpha}\Big),
\ \ \ (t,p_{cs},q_{s})\in [\tau,+\infty)\times \mathbb{E}^{cs}(\tau)\times \mathbb{E}^{s}(\tau).
\end{eqnarray}
\end{lemma}
\begin{proof}
We prove the first assertion in three steps.

{\bf Step 1.} {\it Prove that $\mathcal{Q}$ is well defined and $\mathcal{Q}(\phi,\psi)\in \tilde{\mathcal{C}}^{+}_{\tau,\rho,R}$
for each $(\phi,\psi)\in \mathcal{C}^{+}_{\tau,\omega,R}\times \tilde{\mathcal{C}}^{+}_{\tau,\rho,R}$.}

Take any unit vector $\zeta=(\zeta_{1},\zeta_{2})\in \mathbb{E}^{cs}(\tau)\times \mathbb{E}^{s}(\tau)$
and then we have
\begin{eqnarray*}
&& \|\mathcal{Q}(\phi,\psi)(t,p_{cs},q_{s})\zeta\| \\
&&\ \ \ \le   \|T(t,\tau)\Pi_{s}(\tau)(\zeta_{2}-\zeta_{1})\|
  +\|\int_{\tau}^{t}T(t,\theta)\Pi_{s}(\theta)\Big\{\partial_{x}F(\theta,v^+(\theta)+\phi(\theta,p_{cs},q_{s}))\psi(\theta,p_{cs},q_{s})\Big\}\,d\theta\| \\
&& \ \ \ \ \ \
  + \| \int_{t}^{+\infty}T(t,\theta)\Pi_{cu}(\theta)\Big\{\partial_{x}F(\theta,v^+(\theta)+\phi(\theta,p_{cs},q_{s}))\psi(\theta,p_{cs},q_{s})
\Big\}\,d\theta \| \\
&& \ \ \ \ \ \
+\|\int_{\tau}^{t}T(t,\theta)\Pi_{s}(\theta)\Big\{\partial_{x}F(\theta,v^+(\theta)+\phi(\theta,p_{cs},q_{s}))-\partial_{x}F(\theta,v^+(\theta))\Big\}\partial_{x}v^+(\theta)\,d\theta\| \\
&& \ \ \ \ \ \
+\|\int_{t}^{+\infty}T(t,\theta)\Pi_{cu}(\theta)\Big\{\partial_{x}F(\theta,v^+(\theta)+\phi(\theta,p_{cs},q_{s}))-\partial_{x}F(\theta,v^+(\theta))\Big\}\partial_{x}v^+(\theta)\,d\theta\|
\end{eqnarray*}
for $t\ge \tau$. Accordingly, using \ref{Hyp-2}, \eqref{cond:exponent} and \eqref{est:Qholder}, we have
\begin{eqnarray*}
\|\mathcal{Q}(\phi,\psi)(t,p_{cs},q_{s})\zeta\|
\!\!\! &\le&\!\!\! Ke^{-\gamma (t-\tau)} + \delta K \|\psi\|_{\tilde{\mathcal{C}}^{+}_{\tau,\rho,R}}
  \Big[ \int_{\tau}^{t} e^{-\gamma(t-\theta)}\cdot e^{-\rho (\theta-\tau)} \,d\theta
       +\int_{t}^{+\infty} e^{\varepsilon (\theta-t)}\cdot  e^{-\rho (\theta-\tau)}  \,d\theta \Big] \\
\!\!\! & & \!\!\!
  +  BKK_{\vartheta}\|\phi\|^{\alpha}_{\mathcal{C}^{+}_{\tau,\omega,R}}
    \Big[ \int_{\tau}^{t} e^{-\gamma(t-\theta)}\cdot e^{(\vartheta-\alpha \omega)(\theta-\tau)} \,d\theta
       +\int_{t}^{+\infty} e^{\varepsilon (\theta-t)}\cdot  e^{(\vartheta-\alpha \omega)(\theta-\tau)}  \,d\theta \Big] \\
\!\!\! &\le & \!\!\!  Ke^{-\gamma (t-\tau)}+\delta d_{\rho} \|\psi\|_{\tilde{\mathcal{C}}^{+}_{\tau,\rho,R}}  e^{-\rho(t-\tau)}
    +BK_{\vartheta}d_{\rho}\|\phi\|^{\alpha}_{\mathcal{C}^{+}_{\tau,\omega,R}} e^{-\rho(t-\tau)}
\end{eqnarray*}

Using \eqref{cond:exponent} again, we have that for each $(p_{cs},q_{s})\in \mathbb{B}_{R}$,
\begin{eqnarray}\label{est:psis}
\sup_{t\in [\tau,+\infty),\, (p_{cs},q_{s}) \in \mathbb{B}_{R}} e^{\rho  (t-\tau)}\|\mathcal{Q}(\phi,\psi)(t,p_{cs},q_{s})\|
\le K+\delta d_{\rho} \|\psi\|_{\tilde{\mathcal{C}}^{+}_{\tau,\rho,R}}
    +BK_{\vartheta}d_{\rho}\|\phi\|^{\alpha}_{\mathcal{C}^{+}_{\tau,\omega,R}}
    <+\infty.
\end{eqnarray}
Therefore, $\mathcal{Q}$ is well defined and $\mathcal{Q}:\; \mathcal{C}^{+}_{\tau,\omega,R}\times \tilde{\mathcal{C}}^{+}_{\tau,\rho,R} \to \tilde{\mathcal{C}}^{+}_{\tau,\rho,R}$.

{\bf Step 2.} {\it Prove  that $\mathcal{Q}$ is a uniform contraction.}

Take any $\psi,\tilde{\psi}\in \tilde{\mathcal{C}}^{+}_{\tau,\rho,R}$. Similarly, we have the following estimates:
\begin{eqnarray*}
&& \| \mathcal{Q}(\phi,\psi)(t,p_{cs},q_{s})\zeta-\mathcal{Q}(\phi,\tilde{\psi})(t,p_{cs},q_{s})\zeta \| \\
&&\ \ \ \le  \| \int_{\tau}^{t}T(t,\theta)\Pi_{s}(\theta)\partial_{x}F(\theta,v^+(\theta)+\phi(\theta,p_{cs},q_{s}))
  \big(\psi(\theta,p_{cs},q_{s})-\tilde{\psi}(\theta,p_{cs},q_{s})\big) \zeta \,d\theta  \| \\
&&\ \ \ \ \ \ + \|\int_{t}^{+\infty}T(t,\theta)\Pi_{cu}(\theta)\partial_{x}F(\theta,v^+(\theta)+\phi(\theta,p_{cs},q_{s}))\big(\psi(\theta,p_{cs},q_{s})-\tilde{\psi}(\theta,p_{cs},q_{s})\big) \zeta \,d\theta\| \\
&&\ \ \ \le
     \int_{\tau}^{t}Ke^{-\gamma(t-\theta)}\cdot\delta \|\psi-\tilde{\psi}\|_{\tilde{\mathcal{C}}^{+}_{\tau,\rho,R}} e^{-\rho (\theta-\tau)} \,d\theta
       +\int_{t}^{+\infty}Ke^{\varepsilon (\theta-t)}\cdot\delta \|\psi-\tilde{\psi}\|_{\tilde{\mathcal{C}}^{+}_{\tau,\rho,R}} e^{-\rho (\theta-\tau)}  \,d\theta \\
&&\ \ \ \le
      \delta d_{\rho}   \|\psi-\tilde{\psi}\|_{\tilde{\mathcal{C}}^{+}_{\tau,\rho,R}}  e^{-\rho(t-\tau)}.
\end{eqnarray*}
This yields that
\[
\|\mathcal{Q}(\phi,\psi)-\mathcal{Q}(\phi,\tilde{\psi})\|_{\tilde{\mathcal{C}}^{+}_{\tau,\rho,R}}
   \le  \delta d_{\rho}   \|\psi-\tilde{\psi}\|_{\tilde{\mathcal{C}}^{+}_{\tau,\rho,R}}.
\]
Hence, $\mathcal{Q}(\phi,\cdot):\; \tilde{\mathcal{C}}^{+}_{\tau,\rho,R} \to \tilde{\mathcal{C}}^{+}_{\tau,\rho,R}$ is a contraction
with a uniform contraction constant $\delta d_{\rho}$
because $0<\delta<\delta_{2}$.

{\bf Step 3.} {\it Prove that $\mathcal{T}$ is a continuous map.}

By Lemma \ref{lm:Scontr} and the above discussion,
we see that
$\mathcal{S}:\;  \mathcal{C}^{+}_{\tau,\omega,R} \to \mathcal{C}^{+}_{\tau,\omega,R}$ is a contraction
and $\mathcal{Q}$ is a uniform contraction if $0<\delta <\delta_{2}$.
To prove that $\mathcal{T}$ is a continuous map,
it suffices to prove that $\mathcal{Q}(\cdot,\psi)$ is a continuous map from $\mathcal{C}^{+}_{\tau,\omega,R}$ to $\tilde{\mathcal{C}}^{+}_{\tau,\rho,R}$
for each $\psi\in \tilde{\mathcal{C}}^{+}_{\tau,\rho,R}$.
For any $\phi,\tilde{\phi}\in \mathcal{C}^{+}_{\tau,\omega,R}$ and $\psi\in \tilde{\mathcal{C}}^{+}_{\tau,\rho,R}$,
we take any unit vector $\zeta=(\zeta_{1},\zeta_{2})\in \mathbb{E}^{cs}(\tau)\times \mathbb{E}^{s}(\tau)$
and then have the following estimates:
\begin{eqnarray*}
&& \|\mathcal{Q}(\phi,\psi)(t,p_{cs},q_{s})\zeta-\mathcal{Q}(\tilde{\phi},\psi)(t,p_{cs},q_{s})\zeta\|  \\
&&\ \ \ \le  \| \int_{\tau}^{t}T(t,\theta)\Pi_{s}(\theta)\Big\{\partial_{x}F(\theta,v^+(\theta)+\phi(\theta))-\partial_{x}F(\theta,v^+(\theta)+\tilde{\phi}(\theta))\Big\}
  (\partial_{x}v^+(\theta)\zeta_{1}+\psi(\theta)\zeta)  \,d\theta  \| \\
&&\ \ \ \ \ \ + \|\int_{t}^{+\infty}T(t,\theta)\Pi_{cu}(\theta)\Big\{\partial_{x}F(\theta,v^+(\theta)+\phi(\theta))-\partial_{x}F(\theta,v^+(\theta)+\tilde{\phi}(\theta))\Big\}
  (\partial_{x}v^+(\theta)\zeta_{1}+\psi(\theta)\zeta)  \,d\theta\| \\
&&\ \ \ \le
BK(K_{\vartheta}+\|\psi\|_{\tilde{\mathcal{C}}^{+}_{\tau,\rho,R}})\|\phi-\tilde{\phi}\|^{\alpha}_{\mathcal{C}^{+}_{\tau,\omega,R}}
   \cdot \Big[ \int_{\tau}^{t} e^{-\gamma(t-\theta)}\cdot e^{(\vartheta-\alpha \omega)(\theta-\tau)} \,d\theta
       +\int_{t}^{+\infty} e^{\varepsilon (\theta-t)}\cdot  e^{(\vartheta-\alpha \omega)(\theta-\tau)}  \,d\theta \Big] \\
&&\ \ \ \le  Bd_{\rho}(K_{\vartheta}+\|\psi\|_{\tilde{\mathcal{C}}^{+}_{\tau,\rho,R}})
\|\phi-\tilde{\phi}\|^{\alpha}_{\mathcal{C}^{+}_{\tau,\omega,R}} e^{-\rho(t-\tau)},
\end{eqnarray*}
where we use \eqref{cond:exponent}, \eqref{est:Qholder} and $(p_{cs},q_{s})\in \mathbb{B}_{R}$  to get the last two lines.
This implies the continuity of $\mathcal{Q}(\cdot,\psi)$. Thus, the proof of the first assertion is complete.

By the  fiber contraction theorem (see Lemma \ref{lmapp:FCT}),
for each $R>0$, the map $\mathcal{T}$ has a unique fixed point
$(\phi^{\star}_{R},\psi^{\star}_{R})\in \mathcal{C}^{+}_{\tau,\omega,R}\times \tilde{\mathcal{C}}^{+}_{\tau,\rho,R}$
provided that $0<\delta \max\{ d_{\omega},d_{\rho}\}<1$.
It follows from  \eqref{est:psis} that
\begin{eqnarray*}
\|\psi^{\star}_{R}\|_{\tilde{\mathcal{C}}^{+}_{\tau,\rho,R}}
\le  K+\delta d_{\rho} \|\psi^{\star}_{R}\|_{\tilde{\mathcal{C}}^{+}_{\tau,\rho,R}}
    +BK_{\vartheta}d_{\rho}\|\phi^{\star}_{R}\|^{\alpha}_{\mathcal{C}^{+}_{\tau,\omega,R}}.
\end{eqnarray*}
Then we get \eqref{est:psistar} by using \eqref{est:phistarR} in Lemma \ref{lm:Scontr} and $0<\delta d_{\rho}<1$.
Moreover, take any $R'\ge R>0$.
Since the definition of $\mathcal{Q}(\phi,\psi)(t,p_{cs},q_{s})$ in \eqref{df:Q} only involves the values of
$\psi$ at the same base point $(p_{cs},q_{s})$, the restriction of $\psi^{\star}_{R'}$ to
$[\tau,+\infty)\times \mathbb{B}_{R}$ belongs to $\tilde{\mathcal{C}}^{+}_{\tau,\rho,R}$
and is also a fixed point of the contraction $\mathcal{Q}(\phi^{\star}_{R'},\cdot)$ in
$\tilde{\mathcal{C}}^{+}_{\tau,\rho,R}$.
By the uniqueness of the fixed point of $\mathcal{Q}(\phi^{\star}_{R},\cdot)$ in $\tilde{\mathcal{C}}^{+}_{\tau,\rho,R}$,
we get that $\psi^{\star}_{R'}=\psi^{\star}_{R}$ on $[\tau,+\infty)\times \mathbb{B}_{R}$.
Hence, the map $\psi^{\star}$ given by
$\psi^{\star}(t,p_{cs},q_{s}):=\psi^{\star}_{R}(t,p_{cs},q_{s})$ for $(p_{cs},q_{s})\in \mathbb{B}_{R}$
is well defined on $[\tau,+\infty)\times \mathbb{E}^{cs}(\tau)\times \mathbb{E}^{s}(\tau)$,
and \eqref{est:psistarglob} follows from \eqref{est:psistar} by taking $R=\|p_{cs}\|+\|q_{s}\|$.
\end{proof}

Finally, we prove that $\phi^\star(t,p_{cs},q_{s})$ is $C^{1}$ in $(p_{cs},q_{s})\in \mathbb{E}^{cs}(\tau)\times \mathbb{E}^{s}(\tau)$.

\begin{lemma}\label{lm:C1solu}
Assume that $\delta$ satisfies $0<\delta<\delta_{2}$,
where $\delta_{2}$ is defined by \eqref{def:delta2}.
Then the map $\phi^\star$ obtained in Lemma \ref{lm:Scontr} satisfies that
$\phi^\star(t,p_{cs},q_{s})$ is $C^{1}$ in $(p_{cs},q_{s})\in \mathbb{E}^{cs}(\tau)\times \mathbb{E}^{s}(\tau)$
and $D\phi^\star(t,p_{cs},q_{s})=\psi^{\star}(t,p_{cs},q_{s})$
for all $(t,p_{cs},q_{s}) \in [\tau,+\infty)\times \mathbb{E}^{cs}(\tau)\times \mathbb{E}^{s}(\tau)$.
\end{lemma}
\begin{proof}
It is sufficient to prove that
$D\phi^\star(t,p_{cs},q_{s})=\psi^{\star}(t,p_{cs},q_{s})$ for all
$(t,p_{cs},q_{s}) \in [\tau,+\infty)\times \mathbb{E}^{cs}(\tau)\times \mathbb{E}^{s}(\tau)$
because $\psi^{\star}$ is continuous and its restriction to $[\tau,+\infty)\times \mathbb{B}_{R}$
belongs to $\tilde{\mathcal{C}}^{+}_{\tau,\rho,R}$ for each $R>0$.
Let $\{(\phi_{m},\psi_{m})\}_{m=0}^{+\infty}$ be a sequence of continuous maps on
$[\tau,+\infty)\times \mathbb{E}^{cs}(\tau)\times \mathbb{E}^{s}(\tau)$ such that
$(\phi_{m}|_{[\tau,+\infty)\times \mathbb{B}_{R}},\psi_{m}|_{[\tau,+\infty)\times \mathbb{B}_{R}})\in \mathcal{C}^{+}_{\tau,\omega,R} \times \tilde{\mathcal{C}}^{+}_{\tau,\rho,R}$
for each $R>0$, defined by
\begin{eqnarray*}
(\phi_{0},\psi_{0}):=(0,0),
\ \ \
(\phi_{m},\psi_{m}):=\mathcal{T}(\phi_{m-1},\psi_{m-1})
\ \mbox{ for }\ m\ge 1.
\end{eqnarray*}
We now prove that $D\phi_{m}=\psi_{m}$ for all $m\ge 1$ by induction,
where $D\phi_{m}$ is the derivative of $\phi_{m}$ with respect to $(p_{cs},q_{s})$.
By a direct computation, we have the following:
\[
D\phi_{1}(t,p_{cs},q_{s})=(-T(t,\tau)\Pi_{s}(\tau),T(t,\tau))=\psi_{1}(t,p_{cs},q_{s}),
\ \ \
\forall\,(t,p_{cs},q_{s})\in [\tau,+\infty)\times \mathbb{E}^{cs}(\tau) \times \mathbb{E}^{s}(\tau).
\]
This yields $D\phi_{1}=\psi_{1}$ and then the assertion holds for $m=1$.
Suppose that $D\phi_{k}=\psi_{k}$ for some $k\ge 1$.
By the uniform exponential bounds on the integrands and their derivatives
provided by \ref{hyp-G}, we may differentiate under the integral signs.
Differentiating both sides of $\phi_{k+1}=\mathcal{S}(\phi_{k})$ with respect to $(p_{cs},q_{s})$,
we get
\begin{eqnarray*}
\!\!\!\!\!\!\!\!\!\!\!\!\!\! && D\phi_{k+1}(t,p_{cs},q_{s}) = (-T(t,\tau)\Pi_{s}(\tau),T(t,\tau)) \\
\!\!\!\!\!\!\!\!\!\!\!\!\!\! && \ \ \ \ \ \ +\int_{\tau}^{t}T(t,\theta)\Pi_{s}(\theta)\Big\{\partial_{x}F(\theta,v^+(\theta)+\phi_{k}(\theta,p_{cs},q_{s}))(Dv^+(\theta)+\psi_{k}(\theta,p_{cs},q_{s}))
-\partial_{x}F(\theta,v^+(\theta))Dv^+(\theta) \Big\}\,d\theta  \\
\!\!\!\!\!\!\!\!\!\!\!\!\!\! && \ \ \ \ \ \  -\int_{t}^{+\infty}T(t,\theta)\Pi_{cu}(\theta)\Big\{\partial_{x}F(\theta,v^+(\theta)+\phi_{k}(\theta,p_{cs},q_{s}))(Dv^+(\theta)+\psi_{k}(\theta,p_{cs},q_{s}))
-\partial_{x}F(\theta,v^+(\theta))Dv^+(\theta) \Big\}\,d\theta,
\end{eqnarray*}
yielding that $D\phi_{k+1}=\mathcal{Q}(\phi_{k},\psi_{k})=\psi_{k+1}$.
Hence, $D\phi_{m}=\psi_{m}$ for all $m\ge 1$.

Next we prove that $D\phi^\star=\psi^{\star}$ by the fiber contraction theorem (see Appendix \ref{sec:app-FCT}).
By Lemmas \ref{lm:Scontr} and \ref{lm:Tfibcontract},
we see that $\mathcal{T}$ defined by \eqref{df:mcalT} satisfies the conditions in Lemma \ref{lmapp:FCT}
on $\mathcal{C}^{+}_{\tau,\omega,R}\times \tilde{\mathcal{C}}^{+}_{\tau,\rho,R}$ for each $R>0$.
It follows that
\begin{eqnarray}\label{eqapp:limt}
\|\phi_{m}-\phi^{\star}\|_{\mathcal{C}^{+}_{\tau,\omega,R}}\to 0,
\ \ \
\|D\phi_{m}-\psi^{\star}\|_{\tilde{\mathcal{C}}^{+}_{\tau,\rho,R}}=\|\psi_{m}-\psi^{\star}\|_{\tilde{\mathcal{C}}^{+}_{\tau,\rho,R}}
\to 0 \ \ \ \mbox{ as }\ m\to +\infty
\end{eqnarray}
for each $R>0$.
Note that continuity and differentiability are local properties.
We fix any $(t^{*},p^{*}_{cs},q^{*}_{s})\in [\tau,+\infty)\times \mathbb{E}^{cs}(\tau) \times \mathbb{E}^{s}(\tau)$
and then take a neighborhood $[t^*-1,t^*+1]\times V_1$ of $(t^{*},p^{*}_{cs},q^{*}_{s})$,
where $V_{1}$ is the open unit ball centered at $(p^{*}_{cs},q^{*}_{s})$ in $\mathbb{E}^{cs}(\tau) \times \mathbb{E}^{s}(\tau)$.
Set $R^{*}:=\|p^{*}_{cs}\|+\|q^{*}_{s}\|+1$. Then $V_{1}\subset \mathbb{B}_{R^{*}}$.
A direct computation yields
\begin{eqnarray*}
\!\!\!\!\!
\sup_{t\in [\tau,+\infty)\cap [t^*-1,t^*+1],\, (p_{cs},q_{s})\in V_{1}}\|\phi_{m}(t,p_{cs},q_{s})-\phi^{\star}(t,p_{cs},q_{s})\|
\!\!\!\!&\le &\!\!\!\!  e^{\omega (1+\tau-t^*)}\|\phi_{m}-\phi^{\star}\|_{\mathcal{C}^{+}_{\tau,\omega,R^*}}, \\
\!\!\!\!\!
\sup_{t\in [\tau,+\infty)\cap [t^*-1,t^*+1],\, (p_{cs},q_{s})\in V_{1}}\|\psi_{m}(t,p_{cs},q_{s})-\psi^{\star}(t,p_{cs},q_{s})\|
\!\!\!\!&\le &\!\!\!\!  e^{\rho (1+\tau-t^*)}\|\psi_{m}-\psi^{\star}\|_{\tilde{\mathcal{C}}^{+}_{\tau,\rho,R^{*}}}.
\end{eqnarray*}
Together with \eqref{eqapp:limt}, the sequences $\{\phi_{m}\}_{m=0}^{+\infty}$ and $\{D\phi_{m}\}_{m=0}^{+\infty}$
are uniformly convergent on $[\tau,+\infty)\cap [t^*-1,t^*+1]\times V_{1}$, and therefore $D\phi^{\star}=\psi^{\star}$.
This completes the proof.
\end{proof}

\subsection{Regularity of invariant foliations}
\label{sec:smthstableaf}

In this subsection,
we establish the regularity of the stable foliation of
the center-stable manifold.
We now fix one common choice of all exponents used in
Sections \ref{sec:globIM}--\ref{sec:foliation-stab}. In addition to
\eqref{cond:exponent}, we require
\begin{eqnarray}\label{cond:param2}
\rho_{\alpha}=(1+\alpha)\rho\in (\varepsilon,\gamma),
\qquad
\varepsilon<\varrho_{1} < \alpha\rho-\vartheta < \rho_{\alpha} <\gamma.
\end{eqnarray}
To construct such a choice, set
\[
\Theta_{0}:=\alpha^2\gamma-2(1+\alpha)\varepsilon,\qquad
\varpi:=\frac{\Theta_{0}}{8}.
\]
By \eqref{cond:epsdelta0}, $\Theta_{0}>0$ and hence $\varpi>0$. Take
\[
\vartheta :=\varepsilon+\varpi, \qquad
\rho :=\frac{2\varepsilon+\varpi}{\alpha}+\varpi, \qquad
\omega :=\frac{\rho+\vartheta+\varepsilon}{\alpha}, \qquad
\varrho_{1} :=\varepsilon+\frac{\alpha\varpi}{2}.
\]
These formulas give the useful identities
\[
\alpha\rho-\vartheta=\varepsilon+\alpha\varpi,
\qquad
\alpha\omega-\vartheta=\rho+\varepsilon.
\]
Direct substitution, using $0<\alpha\le1$ and $\Theta_{0}>0$, shows that
$\vartheta,\omega,\rho,\varrho_1,\vartheta_\alpha,\rho_\alpha
\in(\varepsilon,\gamma)$ and that this single tuple satisfies both
\eqref{cond:exponent} and \eqref{cond:param2}.
We fix it for the remainder of the invariant-foliation estimates. For the main
theorem with a prescribed regularity exponent, the same estimates are instead
used with any admissible tuple whose foliation exponent exceeds that prescribed
value; the tuple is fixed before any cut-off is chosen. In either case,
$\delta_{1}(\vartheta)$ and $\delta_{2}(\vartheta,\omega,\rho)$ are evaluated
at the tuple actually being used. With these values, set
\begin{eqnarray}\label{def:theta}
\Theta:=\min\Big\{ \delta_{2},\, \frac{1}{d_{\varrho_{1}}}\Big\},
\qquad
\beta:=\frac{\alpha\omega-\vartheta-\varrho_{1}}{\omega+\vartheta}.
\end{eqnarray}
Consequently, $\Theta\le\delta_{2}\le\delta_{1}$, with no earlier or different
choice of exponents entering any smallness condition.
Since $\varrho_{1}<\alpha\rho-\vartheta<\alpha\omega-\vartheta$
by \eqref{cond:exponent} and \eqref{cond:param2}, we have $\beta>0$,
and $\beta<\alpha$ is immediate from the definition. Hence, $\beta\in (0,\alpha)$.

Recall that $\phi^{\star}$ is the fixed point obtained in Lemma \ref{lm:Scontr}.
We now show that $D\phi^{\star}$ is H\"{o}lder continuous in the base variables,
uniformly in the base time.

\begin{lemma}\label{lm:leafholder}
Assume that system \eqref{eq:ODE} satisfies \ref{Hyp-1}\,-\,\ref{Hyp-3} and \ref{hyp-G}.
If $0<\delta<\Theta$, then for every $R>0$ there exists $C_{R}>0$,
independent of $\tau$, such that for any
$(p_{cs},q_{s}),(\tilde{p}_{cs},\tilde{q}_{s})\in \mathbb{B}_{R}$,
\begin{eqnarray}\label{est:leafholder}
\|D\phi^{\star}(t,p_{cs},q_{s})-D\phi^{\star}(t,\tilde{p}_{cs},\tilde{q}_{s})\|
\le C_{R}\big(\|p_{cs}-\tilde{p}_{cs}\|^{\beta}+\|q_{s}-\tilde{q}_{s}\|^{\beta}\big)e^{\varrho_{1}(\tau-t)},
\qquad t\ge \tau.
\end{eqnarray}
Furthermore, for any $(p_{cs},q_{s}),(p_{cs},\tilde{q}_{s}) \in \mathbb{B}_{R}$,
\begin{eqnarray}\label{est:leafholderq}
\|D\phi^{\star}(t,p_{cs},q_{s})-D\phi^{\star}(t,p_{cs},\tilde{q}_{s})\|
\le C_{R} \|q_{s}-\tilde{q}_{s}\|^{\alpha}e^{\varrho_{1}(\tau-t)}, \qquad t\ge \tau.
\end{eqnarray}
\end{lemma}
\begin{proof}
Fix any $\tau\in\mathbb{R}$, $R>0$ and
$(p_{cs},q_{s}),(\tilde{p}_{cs},\tilde{q}_{s})\in \mathbb{B}_{R}$.
We write
\[
v^+(\theta):=v^+(\theta,p_{cs}),\quad \tilde{v}^+(\theta):=v^+(\theta,\tilde{p}_{cs}),\quad
\phi(\theta):=\phi^{\star}(\theta,p_{cs},q_{s}),\quad \tilde{\phi}(\theta):=\phi^{\star}(\theta,\tilde{p}_{cs},\tilde{q}_{s}),
\]
\[
\psi(\theta):=\psi^{\star}(\theta,p_{cs},q_{s}),\qquad
\tilde{\psi}(\theta):=\psi^{\star}(\theta,\tilde{p}_{cs},\tilde{q}_{s})
\]
for brevity, where $\psi^{\star}=D\phi^{\star}$ is obtained in Lemma \ref{lm:C1solu}.
In what follows, let $C_{R}>0$ denote a generic constant depending
only on $R$ and the constants in \ref{Hyp-1}\,-\,\ref{Hyp-3} and \ref{hyp-G},
but not on $\tau$ or on the base points in $\mathbb{B}_{R}$.
By Lemma \ref{lm:soluIM-prop}, the mean value theorem and \eqref{est:psistar}, we have
\begin{eqnarray}\label{est:applip}
\|v^+(\theta)-\tilde{v}^+(\theta)\|\le C\|p_{cs}-\tilde{p}_{cs}\|e^{\vartheta (\theta-\tau)},
\qquad
\|\phi(\theta)-\tilde{\phi}(\theta)\|\le C_{R}\big(\|p_{cs}-\tilde{p}_{cs}\|+\|q_{s}-\tilde{q}_{s}\|\big)e^{-\rho (\theta-\tau)}
\end{eqnarray}
and
\begin{eqnarray}\label{est:appbounds}
\|Dv^+(\theta)\|\le Ce^{\vartheta (\theta-\tau)},
\quad
\|Dv^+(\theta)-D\tilde{v}^+(\theta)\|\le C\|p_{cs}-\tilde{p}_{cs}\|^{\alpha}e^{\vartheta_{\alpha} (\theta-\tau)},
\quad
\|\psi(\theta)\|+\|\tilde{\psi}(\theta)\|\le C_{R}e^{-\rho (\theta-\tau)}
\end{eqnarray}
for $\theta\ge \tau$. Set
\[
G(\theta):=\partial_{x}F(\theta,v^+(\theta)+\phi(\theta))-\partial_{x}F(\theta,v^+(\theta)),
\quad
\tilde{G}(\theta):=\partial_{x}F(\theta,\tilde{v}^+(\theta)+\tilde{\phi}(\theta))
-\partial_{x}F(\theta,\tilde{v}^+(\theta)).
\]
Then {\rm\ref{hyp-G}(iii)}, \eqref{est:phistarglob} and \eqref{est:applip} yield that
\begin{eqnarray}\label{est:Gbd}
\|G(\theta)\|+\|\tilde{G}(\theta)\|\le C_{R}e^{-\alpha\omega (\theta-\tau)}
\end{eqnarray}
and
\begin{eqnarray}\label{est:Gdif}
\|G(\theta)-\tilde{G}(\theta)\|
\le C\Big(\|p_{cs}-\tilde{p}_{cs}\|^{\alpha}e^{\alpha\vartheta (\theta-\tau)}
+C_{R}\big(\|p_{cs}-\tilde{p}_{cs}\|+\|q_{s}-\tilde{q}_{s}\|\big)^{\alpha}e^{-\alpha\rho (\theta-\tau)}\Big)
\end{eqnarray}
for $\theta\ge \tau$.

Fix any $\theta \ge \tau$ and set
\[
J_{1}:=\big[\partial_{x}F(\theta,v^+(\theta)+\phi(\theta))
-\partial_{x}F(\theta,\tilde{v}^+(\theta)+\tilde{\phi}(\theta))\big]\psi(\theta),
\quad
J_{2}:=\partial_{x}F(\theta,\tilde{v}^+(\theta)+\tilde{\phi}(\theta))
\big[\psi(\theta)-\tilde{\psi}(\theta)\big],
\]
\[
J_{3}:=\big[G(\theta)-\tilde{G}(\theta)\big]Dv^+(\theta),
\qquad
J_{4}:=\tilde{G}(\theta)\big[Dv^+(\theta)-D\tilde{v}^+(\theta)\big],
\]
and
\begin{eqnarray}
\Delta:=\sup_{t\ge \tau}e^{\varrho_{1}(t-\tau)}\|\psi(t)-\tilde{\psi}(t)\|,
\end{eqnarray}
where $\Delta$ is finite by \eqref{est:appbounds} and $\varrho_{1}<\rho$.
We now estimate $J_{i}$.
By {\rm\ref{hyp-G}(iii)}, \eqref{est:applip} and \eqref{est:appbounds},
\begin{eqnarray}\label{est:J1}
\|J_{1}\|
\le  C_{R}\Big(\|p_{cs}-\tilde{p}_{cs}\|^{\alpha}e^{(\alpha\vartheta-\rho)(\theta-\tau)}
+\big(\|p_{cs}-\tilde{p}_{cs}\|+\|q_{s}-\tilde{q}_{s}\|\big)^{\alpha}e^{-(1+\alpha)\rho (\theta-\tau)}\Big),
\end{eqnarray}
where $\alpha\vartheta<\rho$ because of \eqref{cond:param2}.
By {\rm\ref{hyp-G}(ii)} and the definition of $\Delta$,
\begin{eqnarray}
\|J_{2}\|\le \delta\,\|\psi(\theta)-\tilde{\psi}(\theta)\|\le \delta\Delta e^{-\varrho_{1}(\theta-\tau)}.
\end{eqnarray}
By \eqref{est:appbounds} and \eqref{est:Gbd},
\begin{eqnarray}\label{est:J4}
\|J_{4}\|\le C_{R}\|p_{cs}-\tilde{p}_{cs}\|^{\alpha}e^{(\vartheta_{\alpha}-\alpha\omega)(\theta-\tau)}.
\end{eqnarray}
For $J_{3}$, combining \eqref{est:Gbd} with \eqref{est:Gdif} gives
\begin{eqnarray}\label{est:J3}
\|J_{3}\|
\le \min\Big\{C\|p_{cs}-\tilde{p}_{cs}\|^{\alpha}e^{\alpha\vartheta (\theta-\tau)},\,C_{R}e^{-\alpha\omega (\theta-\tau)}\Big\}e^{\vartheta (\theta-\tau)}
+C_{R}\big(\|p_{cs}-\tilde{p}_{cs}\|+\|q_{s}-\tilde{q}_{s}\|\big)^{\alpha}e^{(\vartheta-\alpha\rho)(\theta-\tau)}.
\end{eqnarray}
Applying the interpolation inequality $\min\{a,b\}\le a^{\lambda}b^{1-\lambda}$ for $a,b\ge 0$ and $\lambda\in[0,1]$
and taking $\lambda=\beta/\alpha\in(0,1)$, we get that
\[
\begin{aligned}
\min\Big\{C\|p_{cs}-\tilde{p}_{cs}\|^{\alpha}e^{\alpha\vartheta (\theta-\tau)},C_{R}e^{-\alpha\omega (\theta-\tau)}\Big\}e^{\vartheta (\theta-\tau)}
&\le  C_{R}\|p_{cs}-\tilde{p}_{cs}\|^{\beta}e^{[\beta\vartheta-(\alpha-\beta)\omega+\vartheta](\theta-\tau)} \\
&= C_{R}\|p_{cs}-\tilde{p}_{cs}\|^{\beta}e^{-\varrho_{1}(\theta-\tau)},
\end{aligned}
\]
because $\beta(\omega+\vartheta)=\alpha\omega-\vartheta-\varrho_{1}$
by the definition of $\beta$ in \eqref{def:theta}.

Recall that $\psi^{\star}=\mathcal{Q}(\phi^{\star},\psi^{\star})$ is given by \eqref{df:Q}.
By \eqref{est:J1}\,-\,\eqref{est:J3} and \eqref{cond:param2}, we have that
\[
\|\psi(t)-\tilde{\psi}(t)\|
\le \Big(\delta d_{\varrho_{1}}\Delta
+C_{R}\big(\|p_{cs}-\tilde{p}_{cs}\|^{\beta}+\|p_{cs}-\tilde{p}_{cs}\|^{\alpha}
+\big(\|p_{cs}-\tilde{p}_{cs}\|+\|q_{s}-\tilde{q}_{s}\|\big)^{\alpha}\big)\Big)e^{-\varrho_{1}(t-\tau)},
\qquad t\ge \tau.
\]
This yields
\[
\Delta\le \delta d_{\varrho_{1}}\Delta
+C_{R}\big(\|p_{cs}-\tilde{p}_{cs}\|^{\beta}+\|q_{s}-\tilde{q}_{s}\|^{\beta}\big),
\]
where boundedness of $\mathbb B_R$, $\beta<\alpha$, and the elementary
inequality $(a+b)^\alpha\le 2^\alpha(a^\alpha+b^\alpha)$ are used to absorb
all higher-order differences into $C_R$.
By \eqref{def:theta}, we have $\delta d_{\varrho_{1}}<1$, and consequently
\[
\|\psi(t)-\tilde{\psi}(t)\|
\le \Delta e^{-\varrho_{1}(t-\tau)}
\le \frac{C_{R}}{1-\delta d_{\varrho_{1}}}
\big(\|p_{cs}-\tilde{p}_{cs}\|^{\beta}+\|q_{s}-\tilde{q}_{s}\|^{\beta}\big)e^{-\varrho_{1}(t-\tau)},
\]
which gives \eqref{est:leafholder}.
Finally, if $p_{cs}-\tilde{p}_{cs}=0$, then the first term of $J_{3}$ in \eqref{est:J3} and
the term $J_{4}$ in \eqref{est:J4} vanish identically,
and all remaining estimates above hold with $\|q_{s}-\tilde{q}_{s}\|^{\alpha}$ in place of
$\|p_{cs}-\tilde{p}_{cs}\|^{\beta}+\|q_{s}-\tilde{q}_{s}\|^{\beta}$,
which gives \eqref{est:leafholderq}.
This completes the proof.
\end{proof}

Finally, we give the main result of this section.

\begin{theorem}\label{thm:invfoliat}
Assume that system \eqref{eq:ODE} satisfies \ref{Hyp-1}\,-\,\ref{Hyp-3} and \ref{hyp-G}.
If $0<\delta<\Theta$, then there exists a continuous map $\mathcal{L}^{s}$ on
$\{(\tau,p_{cs},q_{s}):\; \tau\in\mathbb{R},\ p_{cs}\in\mathbb{E}^{cs}(\tau),\ q_{s}\in\mathbb{E}^{s}(\tau)\}$
with $\mathcal{L}^{s}(\tau,p_{cs},q_{s})\in\mathbb{E}^{cu}(\tau)$
such that the leaf $\mathcal{F}^{s}(\tau,\mathcal{G}^{\tau}_{cs}(p_{cs}))$ is given by
\begin{eqnarray}\label{eq:stableave}
\mathcal{F}^{s}(\tau,\mathcal{G}^{\tau}_{cs}(p_{cs}))
 =\Big\{q_{s}+\mathcal{L}^{s}(\tau,p_{cs},q_{s}):\;  q_{s}\in \mathbb{E}^{s}(\tau)\Big\}.
\end{eqnarray}
Furthermore, $\mathcal{L}^{s}$ is $C^{1,\beta}$ in $(p_{cs},q_{s})$ and
$C^{1,\alpha}$ in $q_{s}$, with the corresponding H\"{o}lder seminorms of
the derivatives bounded uniformly in $\tau$ on every bounded set.
\end{theorem}
\begin{proof}
Recall that the map $\mathcal{S}$ is defined by \eqref{df:Smap}.
For $\delta\in (0,\Theta)$, it follows from Lemmas \ref{lm:Scontr} and \ref{lm:C1solu} that
$\mathcal{S}$ has a unique fixed point $\phi^\star\in \mathcal{C}^{+}_{\tau,\omega,R}$ for each $R>0$,
and the glued map $\phi^\star$ satisfies \eqref{est:phistarglob}.
Define $\mathcal{L}^{s}$ on the bundle $\{(\tau,p_{cs},q_{s}):\; \tau\in\mathbb{R},\ p_{cs}\in\mathbb{E}^{cs}(\tau),\ q_{s}\in\mathbb{E}^{s}(\tau)\}$ by
\begin{eqnarray}
\mathcal{L}^{s}(\tau,p_{cs},q_{s}):=\Pi_{cu}(\tau) (\mathcal{G}^{\tau}_{cs}(p_{cs})+\ell^{s}(\tau,p_{cs},q_{s})),
\end{eqnarray}
where
\begin{eqnarray*}
\ell^{s}(\tau,p_{cs},q_{s})=\phi^{\star}(\tau,p_{cs},q_{s}).
\end{eqnarray*}
One can verify that $\mathcal{L}^{s}$ is a continuous map with $\mathcal{L}^{s}(\tau,p_{cs},q_{s})\in\mathbb{E}^{cu}(\tau)$,
and $\phi^\star$ and $\mathcal L^s$ depend continuously on $\tau$ on the moving bundle.

Next, we prove formula \eqref{eq:stableave}.
Fix any $p_{cs}\in \mathbb{E}^{cs}(\tau)$. For each $q_{s}\in \mathbb{E}^{s}(\tau)$,
it follows from \eqref{df:Smap} that
\[
\Pi_{s}(\tau)\phi^{\star}(\tau,p_{cs},q_{s})=q_{s}-\Pi_{s}(\tau)p_{cs}.
\]
Together with the fact that $\Pi_{s}(\tau) p_{cs}=\Pi_{s}(\tau)\mathcal{G}^{\tau}_{cs}(p_{cs})$, we get that
\begin{eqnarray*}
q_{s}+\mathcal{L}^{s}(\tau,p_{cs},q_{s})
\!\!\! &=&\!\!\! \Pi_{s}(\tau)(p_{cs}+\phi^{\star}(\tau,p_{cs},q_{s}))+\Pi_{cu}(\tau)(\mathcal{G}^{\tau}_{cs}(p_{cs})+\phi^{\star}(\tau,p_{cs},q_{s})) \\
\!\!\! &=&\!\!\! \Pi_{s}(\tau)(\mathcal{G}^{\tau}_{cs}(p_{cs})+\phi^{\star}(\tau,p_{cs},q_{s}))+\Pi_{cu}(\tau)(\mathcal{G}^{\tau}_{cs}(p_{cs})+\phi^{\star}(\tau,p_{cs},q_{s})) \\
\!\!\! &=&\!\!\! \mathcal{G}^{\tau}_{cs}(p_{cs})+\phi^{\star}(\tau,p_{cs},q_{s}).
\end{eqnarray*}
Using Lemmas  \ref{lm:LPEstab} and \ref{lm:Scontr} yields that
$q_{s}+\mathcal{L}^{s}(\tau,p_{cs},q_{s}) \in \mathcal{M}^{cs}(\tau)$ and
\begin{eqnarray*}
\phi^{\star}(t, p_{cs},q_{s})
\!\!\! &=&\!\!\! x(t;\tau,\mathcal{G}^{\tau}_{cs}(p_{cs})+\phi^{\star}(\tau,p_{cs},q_{s}))-x(t;\tau,\mathcal{G}^{\tau}_{cs}(p_{cs})) \\
\!\!\! &=&\!\!\! x(t;\tau,q_{s}+\mathcal{L}^{s}(\tau,p_{cs},q_{s}))-x(t;\tau,\mathcal{G}^{\tau}_{cs}(p_{cs})),
\qquad t\ge \tau.
\end{eqnarray*}
Consequently,
we obtain the inclusion:
\[
\Big\{q_{s}+\mathcal{L}^{s}(\tau,p_{cs},q_{s}):\;  q_{s}\in \mathbb{E}^{s}(\tau)\Big\}
\subset \mathcal{F}^{s}(\tau,\mathcal{G}^{\tau}_{cs}(p_{cs})).
\]

To prove the reverse inclusion, we take any $\zeta \in \mathcal{F}^{s}(\tau,\mathcal{G}^{\tau}_{cs}(p_{cs}))$
and then define $\widehat{\phi}$ by
\begin{eqnarray}\label{eq:dif-stab-1}
\widehat{\phi}(t):=x(t;\tau,\zeta)-x(t;\tau,\mathcal{G}^{\tau}_{cs}(p_{cs})), \ \ \ t\ge \tau.
\end{eqnarray}
Taking $t=\tau$ yields $\widehat{\phi}(\tau)=\zeta-\mathcal{G}^{\tau}_{cs}(p_{cs})$.
Set $\zeta_{s} :=\Pi_{s}(\tau)\zeta$. Then we get
\[
\Pi_{s}(\tau)\widehat{\phi}(\tau)=\Pi_{s}(\tau)(\zeta_{s}-p_{cs}).
\]
Let $\phi^{\star}(t,p_{cs},\zeta_{s})$ for $t\ge \tau$ denote the unique solution of Lyapunov-Perron equation \eqref{eq:LPEstab} such that
\begin{eqnarray*}
\Pi_{s}(\tau)\phi^{\star}(\tau,p_{cs},\zeta_{s})=\Pi_{s}(\tau)(\zeta_{s}-p_{cs}),
\ \ \
\sup_{t \in [\tau,+\infty)} e^{\omega(t-\tau)}\|\phi^{\star}(t,p_{cs},\zeta_{s})\|<+\infty.
\end{eqnarray*}
By Lemmas \ref{lm:LPEstab} and \ref{lm:Scontr}, we have that
\begin{eqnarray}\label{eq:dif-stab-2}
\widehat{\phi}(t)=\phi^{\star}(t,p_{cs},\zeta_{s}), \ \ \ t\ge \tau.
\end{eqnarray}
Together with \eqref{eq:dif-stab-1} and the fact that
\[
\phi^{\star}(t,p_{cs},\zeta_{s})=x(t;\tau,\mathcal{G}^{\tau}_{cs}(p_{cs})+\phi^{\star}(\tau,p_{cs},\zeta_{s}))-x(t;\tau,\mathcal{G}^{\tau}_{cs}(p_{cs})),
\]
we get that
\[
x(t;\tau,\zeta)=x(t;\tau,\mathcal{G}^{\tau}_{cs}(p_{cs})+\phi^{\star}(\tau,p_{cs},\zeta_{s})).
\]
Accordingly,
\begin{eqnarray*}
\zeta \!\!\!&=&\!\!\! \mathcal{G}^{\tau}_{cs}(p_{cs})+\phi^{\star}(\tau,p_{cs},\zeta_{s})
             =\Pi_{cu}(\tau)(\mathcal{G}^{\tau}_{cs}(p_{cs})+\phi^{\star}(\tau,p_{cs},\zeta_{s}))
         +\Pi_{s}(\tau)(\mathcal{G}^{\tau}_{cs}(p_{cs})+\phi^{\star}(\tau,p_{cs},\zeta_{s}))\\
        \!\!\!&=&\!\!\!
         \Pi_{cu}(\tau)(\mathcal{G}^{\tau}_{cs}(p_{cs})+\phi^{\star}(\tau,p_{cs},\zeta_{s}))
         +\Pi_{s}(\tau)(p_{cs}+\widehat{\phi}(\tau)) = \Pi_{cu}(\tau)\Big(\mathcal{G}^{\tau}_{cs}(p_{cs})+\ell^{s}(\tau,p_{cs},\zeta_{s})\Big)+\zeta_{s} \\
         \!\!\!&=&\!\!\!
         \mathcal{L}^{s}(\tau,p_{cs},\zeta_{s})+\zeta_{s},
\end{eqnarray*}
where we use \eqref{eq:dif-stab-2}  in the third equality.
It follows that
\[
\mathcal{F}^{s}(\tau,\mathcal{G}^{\tau}_{cs}(p_{cs})) \subset \Big\{q_{s}+\mathcal{L}^{s}(\tau,p_{cs},q_{s}):\;  q_{s}\in \mathbb{E}^{s}(\tau)\Big\}.
\]
This proves \eqref{eq:stableave}. Furthermore,
note that $\mathcal{G}^{\tau}_{cs}(p_{cs})$ is $C^{1,\alpha}$ in $p_{cs}\in \mathbb{E}^{cs}(\tau)$
because of Proposition \ref{prop:cent-stabmfd}, with $\tau$-uniform local bounds by Lemma \ref{lm:soluIM-prop},
and $\ell^{s}(\tau,p_{cs},q_{s})$ is $C^{1,\beta}$ in $(p_{cs},q_{s})$ with a $\tau$-uniform local $\beta$-H\"{o}lder seminorm of the derivative by Lemmas \ref{lm:C1solu} and \ref{lm:leafholder}.
Since $\beta\le \alpha$, we obtain the $C^{1,\beta}$ regularity of $\mathcal{L}^{s}(\tau,p_{cs},q_{s})$, with $\tau$-uniform bounds on every bounded set. Moreover, \eqref{est:leafholderq} yields that $\mathcal{L}^{s}(\tau,p_{cs},q_{s})$ is $C^{1,\alpha}$ in $q_{s}$ with $\tau$-uniform local bounds. This completes the proof.
\end{proof}

The analogous backward Lyapunov--Perron construction on $(-\infty,\tau]$
yields the unstable foliation of $\mathcal M^{cu}(\tau)$. Its leaves are
$C^{1,\beta}$ graphs over $\mathbb E^u(\tau)$, are $C^{1,\alpha}$ in the leaf
variable, and have $\tau$-uniform local bounds on bounded sets. The
construction uses backward orbits on $\mathcal M^{cu}$, not invertibility of
the ambient evolution.

\section{Smooth conjugacy of center manifold dynamics}
\label{sec:pfconj}

In this section,
we first prove Proposition \ref{prop:cmfd}. We then establish Theorem \ref{thm:conjgc} for the
integer-time cocycle and lift the resulting conjugacy to real times.
Throughout, the admissible exponents and thresholds are fixed
before the cut-offs and all subsequent radii. Once these choices are made,
all estimates are uniform in $n$ and $t$.

\subsection{Existence of local center manifolds}
\label{sec:conjg}

The construction combines the cut-off system, the global invariant
manifolds of Section \ref{sec:globIM}, and the quantitative implicit
function theorem of Appendix \ref{app:sectIFT}.

Let $\eta: \mathcal{E} \to \mathbb{R}$ be a $C^{2}$ bump function such that
\[
    \eta(x)=1 \quad \text{on } U_1, \qquad
    \eta(x)=0 \quad \text{on } \mathcal{E}\setminus U_{r_0}
\]
for some $r_0>1$, and such that the estimate in \eqref{eq:bumpf} holds.
For each $\sigma\in (0,1)$,
let  $F_{\sigma}:\mathbb{R}\times \mathcal{E}\to \mathcal{E}$  be defined by
\begin{eqnarray}\label{df:Fsigm}
F_{\sigma}(t,x)=\eta_{\sigma}(x)F(t,x), \ \ \ (t,x)\in \mathbb{R}\times \mathcal{E},
\end{eqnarray}
where
\[
\eta_{\sigma}(x)=\eta(\sigma^{-1}x), \ \ \ \ x\in \mathcal{E}.
\]
The next lemma verifies \ref{hyp-G} for $F_{\sigma}$ when $\sigma>0$ is sufficiently small.

\begin{lemma}\label{lm:modfunct}
For any  $\delta\in (0,1)$, there exists $\sigma>0$ such that
$F_{\sigma}$ is $C^{1}$ smooth in the second variable and has the following properties:
\begin{enumerate}
\item[\rm(i)] $F_{\sigma}(t,0)=0$ and $\partial_{x}F_{\sigma}(t,0)=0$ for $t\in \mathbb{R}$.

\vskip 3pt

\item[\rm(ii)] $\|\partial_{x}F_{\sigma}(t,x)\|\le  \delta$ for $t\in\mathbb{R}$ and $x\in \mathcal{E}$.

\vskip 3pt

\item[\rm(iii)] There exists a constant $\tilde{B}>0$, which is independent of $\delta\in (0,1)$,
such that
\[
\|\partial_{x}F_{\sigma}(t,x)-\partial_{x}F_{\sigma}(t,y)\|\le  \tilde{B} \|x-y\|^{\alpha},
\qquad
t\in\mathbb{R}, \ \ \  x,y \in \mathcal{E}.
\]

\vskip 3pt

\item[\rm(iv)] $F_{\sigma}(t,x)=F(t,x)$ for all $t\in \mathbb{R}$ and $x\in U_{\sigma}$.
\end{enumerate}
\end{lemma}

\begin{proof}
Since $\eta_\sigma=1$ on $U_\sigma$ and vanishes outside $U_{r_0\sigma}$,
(i) and (iv) follow from $F(t,0)=\partial_xF(t,0)=0$. Differentiation gives
\begin{eqnarray}\label{eqapp:dFsig}
\partial_xF_\sigma(t,x)
=\sigma^{-1}D\eta(\sigma^{-1}x)F(t,x)
+\eta(\sigma^{-1}x)\partial_xF(t,x).
\end{eqnarray}
Both terms vanish outside $U_{r_0\sigma}$, so $F_\sigma$ is $C^1$ in $x$.

Set
\[
C_0:=BM_\eta(r_0^\alpha+r_0^{1+\alpha}),
\qquad R_*:=(r_0+1)\sigma,
\]
and choose $0<\sigma<1$ such that $R_*\le r_1/2$ and
$C_0\sigma^\alpha\le\delta$. By \ref{Hyp-4}{\rm(ii)} and
\eqref{eq:bumpf},
\begin{eqnarray}\label{eqapp:Flocalbounds}
\|F(t,z)\|\le B\rho^{1+\alpha},
\qquad
\|\partial_xF(t,z)\|\le B\rho^\alpha
\end{eqnarray}
for $0<\rho\le r_1/2$ and $z\in\overline U_\rho$. Applying these bounds
with $\rho=r_0\sigma$ in \eqref{eqapp:dFsig} yields
$\|\partial_xF_\sigma(t,x)\|\le C_0\sigma^\alpha\le\delta$, which proves
(ii).

For (iii), put $d:=\|x-y\|$. If $d>\sigma$, part {\rm(ii)} gives
\[
\|\partial_xF_\sigma(t,x)-\partial_xF_\sigma(t,y)\|
\le 2C_0\sigma^\alpha\le 2C_0d^\alpha .
\]
If $0<d\le\sigma$ and at least one derivative is nonzero, the segment joining
$x$ and $y$ lies in $\overline U_{R_*}$. Hence
\eqref{eqapp:Flocalbounds} applies along this segment with $\rho=R_*$, and
$\|F(t,x)-F(t,y)\|\le BR_*^\alpha d$. Subtracting \eqref{eqapp:dFsig} at
$x$ and $y$, and using \eqref{eq:bumpf} and \ref{Hyp-4}{\rm(ii)}, we obtain
\[
\begin{aligned}
\|\partial_xF_\sigma(t,x)-\partial_xF_\sigma(t,y)\|
\le {}&BM_\eta\left(2\sigma^{-1}R_*^\alpha
+\sigma^{-2}R_*^{1+\alpha}\right)d+BM_\eta d^\alpha\\
={}&BM_\eta\left(2(r_0+1)^\alpha+(r_0+1)^{1+\alpha}\right)
\sigma^{\alpha-1}d+BM_\eta d^\alpha .
\end{aligned}
\]
Since $\sigma^{\alpha-1}d\le d^\alpha$ for $0<d\le\sigma$, this is bounded
by $C_1d^\alpha$, where
\[
C_1:=BM_\eta\left(1+2(r_0+1)^\alpha+(r_0+1)^{1+\alpha}\right).
\]
The case $d=0$ is immediate. Thus (iii) holds with
$\widetilde B:=\max\{2C_0,C_1\}$, independently of $\delta$.
\end{proof}

Define the cut-off system
\begin{eqnarray}\label{eq:odemodif}
\dot x=A(t)x+F_{\sigma}(t,x),
\end{eqnarray}
with $F_{\sigma}$ as in \eqref{df:Fsigm}. Choose
$\delta\in(0,\Theta)$ sufficiently small, where $\Theta$ is defined by
\eqref{def:theta}, and fix
\begin{eqnarray}\label{df:radisigma}
\sigma=\tilde{\sigma}:=\min\Big\{(r_{0}+1)^{-1},\, \frac{r_{1}}{2(r_{0}+1)},\, \big[BM_{\eta}(r_{0}^{\alpha}+r_{0}^{1+\alpha})\big]^{-\frac{1}{\alpha}}\delta^{\frac{1}{\alpha}} \Big\}.
\end{eqnarray}
Lemma \ref{lm:modfunct} then ensures that the results of Sections
\ref{sec:globIM}--\ref{sec:smthstableaf} apply to \eqref{eq:odemodif}.

The quantitative implicit function theorem also yields a time-uniform
lower bound for the width of the local center manifold.

\begin{proof}[Proof of Proposition \ref{prop:cmfd}]
Set
\[
\sigma:=\min\Big\{ \frac{1}{2}\tilde{\sigma},\,
(4\tilde{N}_{\vartheta})^{-1/\alpha} \Big\},
\qquad
\tilde{N}_{\vartheta}
=\frac{\tilde{B}K_{\vartheta}^{1+\alpha}d_{\vartheta_{\alpha}}}
{1-\delta d_{\vartheta_{\alpha}}}.
\]
Propositions \ref{prop:cent-stabmfd} and \ref{prop:cent-unstabmfd} apply to
\eqref{eq:odemodif}. Let $h_{cs}$ and $h_{cu}$ be the graph maps of the
resulting global manifolds $\mathcal M^{cs}$ and $\mathcal M^{cu}$, and set
$\mathcal M^c(t):=\mathcal M^{cs}(t)\cap\mathcal M^{cu}(t)$.

Write $x=(u,v,w)\in\mathbb E^s(t)\oplus\mathbb E^c(t)\oplus\mathbb E^u(t)$.
Then $x\in\mathcal M^c(t)$ if and only if $\mathcal H^t(u,v,w)=0$, where
\[
\mathcal H^t(u,v,w)
:=\bigl(u-h_{cu}^t(v,w),\,w-h_{cs}^t(u,v)\bigr).
\]
The graph maps are $C^{1,\alpha}$, vanish at the origin together with their
derivatives, and satisfy
\[
\|Dh_{cs}^t(u,v)\|\le\tilde N_\vartheta(\|u\|+\|v\|)^\alpha,
\qquad
\|Dh_{cu}^t(v,w)\|\le\tilde N_\vartheta(\|v\|+\|w\|)^\alpha
\]
by Lemmas \ref{lm:soluIM-prop} and \ref{lm:soluunstabim}. Moreover,
$D_{(u,w)}\mathcal H^t(0,0,0)=Id$ and
\[
D_{(u,w)}\mathcal H^t(u,v,w)-Id=
\begin{pmatrix}
0 & -\partial_w h_{cu}^t(v,w)\\
-\partial_u h_{cs}^t(u,v) & 0
\end{pmatrix}.
\]
Consequently, on
$V_\sigma:=\{(u,v,w):\|(u,w)\|\le\sigma,\ \|v\|\le\sigma\}$,
\[
\max\left\{\|Id-D_{(u,w)}\mathcal H^t\|,
\|D_v\mathcal H^t\|\right\}
\le\tilde N_\vartheta(\|u\|+\|v\|+\|w\|)^\alpha
\le 2\tilde N_\vartheta\sigma^\alpha\le\frac12 .
\]
Thus Theorem \ref{thm:appIFT}, with $\varrho=\sigma$ and $M=1/2$, gives a
unique $C^{1,\alpha}$ solution map
\[
h_c^t:\mathcal I_c^t:=\{v\in\mathbb E^c(t):\|v\|\le\sigma\}
\longrightarrow\mathbb E^s(t)\oplus\mathbb E^u(t)
\]
such that $h_c^t(0)=0$, $Dh_c^t(0)=0$, and
\[
\mathcal H^t\bigl(\Pi_s(t)h_c^t(v),v,\Pi_u(t)h_c^t(v)\bigr)=0.
\]
Every zero of $\mathcal H^t$ in $V_\sigma$ has this graph form. The implicit
derivative formula and \eqref{app:IFT-est2} also give
\[
\|Dh_c^t(v)\|\le1,
\qquad
[Dh_c^t]_\alpha\le2^{2+\alpha}K_H,
\qquad v\in\mathcal I_c^t,
\]
where $K_H\le2\tilde N_\vartheta$ can be chosen independently of $t$.
Continuity of $h_c^t(v)$ in $(t,v)$ follows from the continuity of
$h_{cs}$ and $h_{cu}$ and the uniform estimates above. Set
$h_c(t,v):=h_c^t(v)$.

For {\rm(iii)}, note that
$\mathcal M^c_{\rm loc}(t)\subset U_{2\sigma}\subset U_{\tilde\sigma}$,
where the original and modified systems coincide. Let $\Psi_\sigma$ denote
the solution map of \eqref{eq:odemodif}. If $p\in\mathcal M^c_{\rm loc}(\tau)$
and $\Psi(s,\tau)(p)$ remains in $U_\sigma$ for $s$ between $\tau$ and $t$,
then $\Psi(s,\tau)(p)=\Psi_\sigma(s,\tau)(p)$ along the segment. The family
$\mathcal M^c$ is two-sided invariant under $\Psi_\sigma$: the forward and
backward invariance follow from Propositions
\ref{prop:cent-stabmfd}{\rm(iii)} and
\ref{prop:cent-unstabmfd}{\rm(iii)}, respectively, and the opposite
directions follow from the growth characterizations in Lemmas
\ref{lm:solu-IM} and \ref{lm:soluunstabim} by concatenating orbit segments.
Hence $\Psi(t,\tau)(p)\in\mathcal M^c(t)\cap U_\sigma$. The uniqueness in
Theorem \ref{thm:appIFT} identifies this point with a point of
$\mathcal M^c_{\rm loc}(t)$, proving {\rm(iii)}. The width $\sigma$ and all
$C^{1,\alpha}$ bounds are independent of $t$.
\end{proof}

\subsection{Graph-adapted modification of the time-one map}

Choose $\delta>0$ small and let $\sigma=\tilde{\sigma}$ be as in \eqref{df:radisigma}
so that $F_{\sigma}$ in \eqref{df:Fsigm} satisfies \ref{hyp-G} with the Lipschitz constant $\delta$.
For each $n\in\mathbb{Z}$, we set
\[
T_{n}:=T(n+1,n),\qquad
\Phi_{n}:=\Psi(n+1,n),\qquad
\Phi^{\sigma}_{n}:=\Psi_{F_{\sigma}}(n+1,n),
\]
where $\Psi_{F_{\sigma}}(t,\tau)$ denotes the solution operator of the cut-off system \eqref{eq:odemodif}.
For integers $m\ge n$, we write
\[
\Phi_{m,n}:=\Phi_{m-1}\circ\cdots\circ\Phi_{n},
\qquad \Phi_{n,n}:=Id.
\]
It follows from \ref{Hyp-2} that $\{T(n,m)\}$, together with the projections $\Pi_{i}(n)$, $i=s,c,u$, satisfies
an exponential dichotomy with the same constants:
\begin{eqnarray*}
\|T(n,m)\Pi_{s}(m)\|\le Ke^{-\gamma(n-m)},\qquad
\|T(n,m)\Pi_{c}(m)\|\le Ke^{\varepsilon|n-m|},\qquad
\|T(m,n)\Pi_{u}(n)\|\le Ke^{-\gamma(n-m)}
\end{eqnarray*}
for $n\ge m$,
and $T(n,m)|_{\mathbb{E}^{cu}(m)}:\mathbb{E}^{cu}(m)\to\mathbb{E}^{cu}(n)$ is an isomorphism.
Moreover, $\Psi_{F_{\sigma}}(t,\tau)(x)$ is $C^{1,\alpha}$ in $x\in \mathcal{E}$, and there exists a constant $C_{1}>0$ such that
\begin{eqnarray}\label{est:bgrowth}
\|T(t,\tau)\|+\|D\Psi_{F_{\sigma}}(t,\tau)(x)\|\le C_{1},
\qquad 0\le t-\tau \le 2, \qquad x\in \mathcal{E},
\end{eqnarray}
where $D$ denotes the derivative with respect to $x$.
The variation-of-constants formula \eqref{eq:CVF} at integer times reads
\[
\Psi_{F_{\sigma}}(n,m)(x)
=T(n,m)\,x+\sum_{k=m}^{n-1}T(n,k+1)\,G_{k}(x_{k}),
\qquad n\ge m, \ \ x \in \mathcal{E},
\]
where
\[
x_{k}=\Psi_{F_{\sigma}}(k,m)(x),
\qquad
G_{k}(x)=\int_{k}^{k+1}T(k+1,\theta)\,F_{\sigma}\big(\theta,\Psi_{F_{\sigma}}(\theta,k)(x)\big)\,d\theta.
\]
The time-one maps therefore take the form
\begin{eqnarray}\label{df:timonemap}
\Phi^{\sigma}_{n}=T_{n}+G_{n},
\end{eqnarray}
where  $G_{n}:\mathcal{E}\to\mathcal{E}$ are $C^{1}$ smooth and satisfy the following:
\begin{enumerate}
\item[\rm (i)] $G_{n}(0)=0$ and $DG_{n}(0)=0$ for all $n\in \mathbb{Z}$.
\vskip 3pt
\item[\rm (ii)]  There exists $C_{1}>0$ such that $\|DG_{n}(x)\|\le C_{1}\delta$ and $\|DG_{n}(x)-DG_{n}(y)\|\le C_{1}\tilde{B}\|x-y\|^{\alpha}$ for all $n\in \mathbb{Z}$ and $x,y\in \mathcal{E}$.
\end{enumerate}

We define the graph-adapted modification of the time-one map
\eqref{df:timonemap}.
Fix any local center manifold $\mathcal{M}^{c}_{{\rm loc}}=\left\{\mathcal{M}^{c}_{{\rm loc}}(t):\; t\in \mathbb{R}\right\}$.
Then there exists a constant $r_{c}>0$, independent of $t\in \mathbb{R}$, and a continuous map
\begin{eqnarray*}
h_{c}:\; (t,v)\mapsto h_{c}(t,v)\in\mathbb{E}^{su}(t), \ \ \ (t,v)\in \mathbb{R}\times (\mathbb{E}^{c}(t)\cap U_{r_{c}})
\end{eqnarray*}
such that $h_{c}$ satisfies the properties in Definition \ref{df:locCM}
and $\mathcal{M}^{c}_{{\rm loc}}(t)\cap U_{r_{c}}$ is given by  the graph of $h_{c}(t,\cdot)$.
Write $x=(x_{c},x_{su})\in \mathbb{E}^{c}(n)\oplus\mathbb{E}^{su}(n)$ for convenience.
Define
\[
\rho_{r}(x_{c}):=\eta(r^{-1}x_{c}), \qquad x_{c}\in \mathbb{E}^{c}(n),
\]
such that $\rho_{r}=1$ on $U_{r}$ and $\rho_{r}$ is supported in $U_{r_{0}r}$,
where $r>0$ satisfies
\begin{eqnarray}\label{cond:r}
0<r<\frac{1}{4r_{0}^{2}}\min\{r_{c},\sigma\},
\end{eqnarray}
and $r_{0}$ is defined before Lemma \ref{lm:modfunct}.
Since $r_{0}>1$, condition \eqref{cond:r} gives
$r_{0}r<\frac14\min\{r_{c},\sigma\}$, so $\widehat h_{c}$ is defined
throughout its support. Decreasing $r$ if necessary, we also ensure that
$h_c(n,x_c)=O(\|x_c\|^{1+\alpha})$ places the graph over this support in
$U_{\sigma}$, where the original and cut-off systems coincide.
Here and below, $C>0$ denotes a constant depending only on $K$, $\mu$,
$M_{\eta}$, $r_{0}$, $\tilde{B}$, and the $C^{1,\alpha}$ bounds of $h_{c}$,
but not on $n$, $t$, $\delta$, or $r$.

Define
\begin{eqnarray}\label{df:hatcmap}
\widehat{h}_{c}(n,x_{c}):=\rho_{r}(x_{c})\,h_{c}(n,x_{c}),
\qquad
X_{n}(x_{c}):=\Phi^{\sigma,c}_{n}\big(x_{c},\widehat{h}_{c}(n,x_{c})\big),
\qquad x_{c}\in \mathbb{E}^{c}(n).
\end{eqnarray}
Then $\widehat{h}_{c}(n,\cdot)$ coincides with $h_{c}(n,\cdot)$ on $U_{r}$, vanishes outside $U_{r_{0}r}$ and is continuous in $x_{c}$.
For each $n\in\mathbb{Z}$, define the modified time-one map
\begin{eqnarray}\label{df:tildePhi}
\begin{aligned}
\widetilde{\Phi}_{n}(x)
& :=T_{n}x+G_{n}(x)
-\Big(0,\,\Phi^{\sigma,su}_{n}\big(x_{c},\widehat{h}_{c}(n,x_{c})\big)\Big)
+\Big(0,\,\widehat{h}_{c}\big(n+1,X_{n}(x_{c})\big)\Big) \\
& =:T_{n}x+\widetilde{N}_{n}(x),
\qquad x=(x_{c},x_{su})\in\mathcal{E},
\end{aligned}
\end{eqnarray}
where $\Phi^{\sigma,su}_{n}=\Pi_{su}(n+1)\Phi^{\sigma}_{n}$.
The modified maps have the following properties.

\begin{lemma}\label{lm:modmappropty}
Assume that system \eqref{eq:ODE} satisfies \ref{Hyp-1}\,-\,\ref{Hyp-4}.
Then we have the following:
\begin{enumerate}
\item[\rm(i)]
There exists a constant $\sigma_0\in (0,r]$, independent of $n\in\mathbb{Z}$, such that
$\widetilde{\Phi}_{n}=\Phi_{n}$ on $U_{\sigma_0}$ for all $n\in\mathbb{Z}$.
\vskip 3pt
\item[\rm(ii)]
$\widetilde{N}_{n}(0)=0$ and $D\widetilde{N}_{n}(0)=0$ for all $n\in\mathbb{Z}$.
Furthermore, there exists $C>0$ such that
\begin{eqnarray}\label{est:tildeN}
\|D\widetilde{N}_{n}(x)\| \le C\big(\delta+r^{\alpha}\big),
\qquad
\|D\widetilde{N}_{n}(x)-D\widetilde{N}_{n}(y)\| \le C\|x-y\|^{\alpha},
\qquad x,y\in \mathcal{E}, \quad n\in \mathbb{Z}.
\end{eqnarray}

\vskip 3pt

\item[\rm(iii)] The graphs
\[
\widehat{\mathcal{M}}(n):=\Big\{\big(x_{c},\widehat{h}_{c}(n,x_{c})\big):\;
x_{c}\in \mathbb{E}^{c}(n)\Big\},
\qquad n\in\mathbb{Z},
\]
are exactly invariant under the cocycle $\widetilde{\Phi}:=\{\widetilde{\Phi}_{n}: n\in \mathbb{Z}\}$ in the sense that
\begin{eqnarray}\label{eq:invcm}
\widetilde{\Phi}_{n}\big(x_{c},\widehat{h}_{c}(n,x_{c})\big)
=\Big(X_{n}(x_{c}),\,\widehat{h}_{c}\big(n+1,X_{n}(x_{c})\big)\Big),
\qquad x_{c}\in\mathbb{E}^{c}(n),\ \ n\in\mathbb{Z},
\end{eqnarray}
where
$X_{n}(x_{c})=\Pi_{c}(n+1)\Phi^{\sigma}_{n}\big(x_{c},\widehat{h}_{c}(n,x_{c})\big)$,
and $\mathcal{M}^{c}_{{\rm loc}}(n)\cap U_{\sigma_{0}}
=\widehat{\mathcal{M}}(n)\cap U_{\sigma_{0}}$ for all $n\in\mathbb{Z}$.
\end{enumerate}
\end{lemma}

\begin{proof}
By \eqref{est:bgrowth}, there is
$\sigma_1\in(0,\min\{r,\sigma\})$, independent of $n$, such that
\[
\Psi_{F_\sigma}(s,n)(x)\in U_\sigma,
\qquad s\in[n,n+1],\quad x\in U_{\sigma_1}.
\]
Lemma \ref{lm:modfunct}{\rm(iv)} and uniqueness then give
\begin{eqnarray}\label{eq:localcutoffid}
\Psi(s,n)(x)=\Psi_{F_\sigma}(s,n)(x),
\qquad s\in[n,n+1],\quad x\in U_{\sigma_1}.
\end{eqnarray}
In particular, $\Phi_n=\Phi_n^\sigma$ on $U_{\sigma_1}$.

Using \eqref{est:bgrowth} and the $n$-uniform bounds for $h_c$, choose
$\sigma_2\in(0,r]$ such that for $\|x_c\|\le\sigma_2$, the orbit segment
$\Psi_{F_\sigma}(s,n)(x_c,h_c(n,x_c))$ remains in
$U_{r_c}\cap U_\sigma$ and its center component remains in $U_r$ for
$s\in[n,n+1]$. Local invariance of $\mathcal M^c_{\rm loc}$ therefore yields
\[
\Phi_n^{\sigma,su}(x_c,h_c(n,x_c))
=h_c\bigl(n+1,\Phi_n^{\sigma,c}(x_c,h_c(n,x_c))\bigr),
\qquad \|x_c\|\le\sigma_2 .
\]
On this center ball, both $h_c$ and the graph value at the new center
coordinate may be replaced by $\widehat h_c$. Hence the two correction terms
in \eqref{df:tildePhi} cancel. Set
$\sigma_0:=K^{-1}\min\{\sigma_1,\sigma_2\}$. Then
\[
\widetilde\Phi_n(x)=\Phi_n^\sigma(x)=\Phi_n(x),
\qquad x\in U_{\sigma_0},\quad n\in\mathbb Z,
\]
which proves {\rm(i)}.

The normalizations of $\Phi_n^\sigma$, $h_c$, and $\rho_r$ give
$\widetilde N_n(0)=D\widetilde N_n(0)=0$. Moreover,
\begin{eqnarray}\label{est:hcsmall}
\|h_c(n,x_c)\|\le C\|x_c\|^{1+\alpha},
\qquad
\|D h_c(n,x_c)\|\le C\|x_c\|^\alpha,
\qquad \|x_c\|\le r_c .
\end{eqnarray}
It follows that
$\|\partial_x\widehat h_c(n,x_c)\|\le Cr^\alpha$, and
\eqref{df:tildePhi} can be written as
\[
\begin{aligned}
\widetilde N_n(x)
=G_n(x)
-\Bigl(0,G_n^{su}\bigl(x_c,\widehat h_c(n,x_c)\bigr)\Bigr)
+\Bigl(0,\widehat h_c\bigl(n+1,X_n(x_c)\bigr)
-T_n\Pi_{su}(n)\bigl(0,\widehat h_c(n,x_c)\bigr)\Bigr).
\end{aligned}
\]
Differentiating this expression and using the bounds for $G_n$ below
\eqref{df:timonemap} give the first estimate in {\rm(ii)}. The second follows
from the uniform $C^{1,\alpha}$ bounds for $h_c$ and the global Lipschitz
continuity of $D\eta$.

Finally, for $x=(x_c,\widehat h_c(n,x_c))$, definition
\eqref{df:tildePhi} gives directly
\[
\widetilde\Phi_n^c(x)=X_n(x_c),
\qquad
\widetilde\Phi_n^{su}(x)=\widehat h_c(n+1,X_n(x_c)),
\]
which is \eqref{eq:invcm}. Since $\widehat h_c=h_c$ on $U_r$ and
$\sigma_0\le r$, the last assertion in {\rm(iii)} also follows.
\end{proof}

For the discrete construction we use constants coming from geometric
series, rather than the integral constants $d_{\kappa}$. For
$\kappa\in(\varepsilon,\gamma)$, set
\begin{eqnarray}\label{df:discd}
\widehat d_{\kappa}
:=Ke^{\gamma}\left(\frac{1}{1-e^{-(\gamma-\kappa)}}
+\frac{1}{1-e^{-(\kappa-\varepsilon)}}\right).
\end{eqnarray}
For any admissible tuple
$\vartheta,\omega,\rho,\varrho_{1}$ satisfying \eqref{cond:exponent} and
\eqref{cond:param2}, define
\begin{eqnarray}\label{def:discdelta1}
\widehat\delta_{1}
&:=&\min\left\{\frac{1}{2\widehat d_{\vartheta}},
\frac{1}{\widehat d_{\vartheta_{\alpha}}},
\frac{1-e^{-(\gamma-\vartheta)}}{8K^{2}}\right\},\\ \label{def:discdelta2}
\widehat\delta_{2}
&:=&\min\left\{\widehat\delta_{1},
\frac{1}{2\widehat d_{\omega}},
\frac{1}{2\widehat d_{\rho}}\right\},\\ \label{def:disctheta}
\widehat\Theta
&:=&\min\left\{\widehat\delta_{2},
\frac{1}{2\widehat d_{\varrho_{1}}}\right\}.
\end{eqnarray}
The common factor $e^{\gamma}$ allows the same constant to be used for
forward and backward weighted sequence norms. Only the discrete thresholds
$\widehat\delta_{1},\widehat\delta_{2},\widehat\Theta$, rather than
$\delta_{1},\delta_{2},\Theta$, are used below.

By Lemma \ref{lm:modmappropty}, the modified cocycle
$\widetilde{\Phi}=\{\widetilde{\Phi}_{n}:n\in\mathbb Z\}$ in
\eqref{df:tildePhi} is a small, uniformly $C^{1,\alpha}$ perturbation of
$\{T(n,m)\}$. The invariant-manifold and foliation results therefore apply to
$\widetilde\Phi$.

\begin{proposition}\label{prop:discLP}
Assume that system \eqref{eq:ODE} satisfies \ref{Hyp-1}\,--\,\ref{Hyp-4}.
Let $\widetilde\Phi=\{\widetilde\Phi_n:n\in\mathbb Z\}$ be defined by
\eqref{df:tildePhi}, and let $\vartheta,\omega,\rho,\varrho_1$ satisfy
\eqref{cond:exponent} and \eqref{cond:param2}, with
$\vartheta_\alpha,\rho_\alpha\in(\varepsilon,\gamma)$ and
$\beta=(\alpha\omega-\vartheta-\varrho_1)/(\omega+\vartheta)$.
For sufficiently small $\sigma>0$ and $r>0$ satisfying \eqref{cond:r}, the
following assertions hold.
\begin{enumerate}
\item[\rm(i)] There are $C^{1,\alpha}$ maps
$h_{\widetilde\Phi}^{cs}(n,\cdot):\mathbb E^{cs}(n)\to\mathbb E^u(n)$,
with $n$-uniform $C^{1,\alpha}$ bounds, such that
$h_{\widetilde\Phi}^{cs}(n,0)=\partial_xh_{\widetilde\Phi}^{cs}(n,0)=0$ and
$\|\partial_xh_{\widetilde\Phi}^{cs}(n,x_{cs})\|\le1/4$. Their graphs
$\mathcal M_{\widetilde\Phi}^{cs}(n)$ are forward invariant under
$\widetilde\Phi$. Moreover, $x\in\mathcal M_{\widetilde\Phi}^{cs}(n)$ if and
only if its forward orbit $x_k:=\widetilde\Phi_{k,n}(x)$ satisfies
$\sup_{k\ge n}e^{-\vartheta(k-n)}\|x_k\|<\infty$.

\vskip 3pt

\item[\rm(ii)] There are maps
$\mathcal L_{\widetilde\Phi}^s(n,\cdot,\cdot):
\mathbb E^{cs}(n)\times\mathbb E^s(n)\to\mathbb E^{cu}(n)$ of class
$C^{1,\beta}$, with $n$-uniform bounds on every bounded set, such that the
stable leaves over $\mathcal M_{\widetilde\Phi}^{cs}(n)$ are
\[
\mathcal F_{\widetilde\Phi}^s(n,p)
=\Bigl\{q_s+\mathcal L_{\widetilde\Phi}^s(n,p_{cs}(p),q_s):
q_s\in\mathbb E^s(n)\Bigr\},
\qquad p_{cs}(p):=\Pi_{cs}(n)p,
\]
and satisfy
$\widetilde\Phi_n(\mathcal F_{\widetilde\Phi}^s(n,p))
\subset\mathcal F_{\widetilde\Phi}^s(n+1,\widetilde\Phi_n(p))$ and
\begin{eqnarray}\label{est:leafasymp}
\|\widetilde\Phi_{k,n}(q)-\widetilde\Phi_{k,n}(p)\|
\le Ce^{-\omega(k-n)}(\|p\|+\|q\|),
\qquad k\ge n, \quad q\in\mathcal F_{\widetilde\Phi}^s(n,p).
\end{eqnarray}
\end{enumerate}
\end{proposition}

\begin{proof}

Set $\delta_{\dagger}:=\sup_{n,x}\|D\widetilde N_n(x)\|$ and choose the
cut-off and $r$ so that $\delta_\dagger<\widehat\Theta$.

{\bf Step 1.} {\it Establish weighted orbit contractions.}
For $\kappa\in(\varepsilon,\gamma)$, use the Banach spaces determined by
\[
\|x\|_{n,\kappa}^{+}:=\sup_{k\ge n}e^{-\kappa(k-n)}\|x_k\|,
\qquad
\|x\|_{n,\kappa}^{-}:=\sup_{k\le n}e^{-\kappa(n-k)}\|x_k\|.
\]
The forward and backward Lyapunov--Perron operators are
\begin{eqnarray}\label{eq:discLPplus}
\begin{aligned}
(\mathcal J^{+}_{n,p_{cs}}x)_{k}
:={}&T(k,n)p_{cs}
+\sum_{j=n}^{k-1}T(k,j+1)\Pi_{cs}(j+1)\widetilde N_{j}(x_{j})\\
&-\sum_{j=k}^{\infty}T(k,j+1)\Pi_{u}(j+1)\widetilde N_{j}(x_{j}),
\qquad k\ge n,
\end{aligned}
\end{eqnarray}
and
\begin{eqnarray}\label{eq:discLPminus}
\begin{aligned}
(\mathcal J^{-}_{n,p_{cu}}x)_{k}
:={}&T(k,n)p_{cu}
-\sum_{j=k}^{n-1}T(k,j+1)\Pi_{cu}(j+1)\widetilde N_{j}(x_{j})\\
&+\sum_{j=-\infty}^{k-1}T(k,j+1)\Pi_{s}(j+1)\widetilde N_{j}(x_{j}),
\qquad k\le n .
\end{aligned}
\end{eqnarray}
As in the continuous case, geometric-series estimates give
\begin{eqnarray}\label{est:discJplus}
\|\mathcal J^{\pm}_{n,p}x\|_{n,\kappa}^{\pm}
\le K\|p\|+\delta_\dagger\widehat d_\kappa\|x\|_{n,\kappa}^{\pm},
\end{eqnarray}
and the same estimates for differences give contraction factors
$\delta_\dagger\widehat d_\kappa$. In particular, the backward finite sum acts
only on $\mathbb E^{cu}$. Thus the forward fixed point $x^\star(p_{cs})$
satisfies
\[
\|x^\star(p_{cs})\|_{n,\vartheta}^{+}
\le K_\vartheta^{\mathbb Z}\|p_{cs}\|,
\qquad K_\vartheta^{\mathbb Z}
:=\frac{K}{1-\delta_\dagger\widehat d_\vartheta}\le2K .
\]

{\bf Step 2.} {\it Prove the $C^{1,\alpha}$ dependence of the forward orbit.}
Let $\mathcal D_{n,p_{cs}}$ be obtained by differentiating
\eqref{eq:discLPplus}. On each bounded parameter set $B_R$, define
\[
\|Y\|_{n,\kappa,R}^{+}:=\sup_{k\ge n,\;p_{cs}\in B_R}
e^{-\kappa(k-n)}\|Y_k(p_{cs})\|,
\qquad \kappa=\vartheta,\vartheta_\alpha,
\]
and let
\[
\mathscr Y_{n,R}:=\{Y:\|Y\|_{n,\vartheta,R}^{+}\le2K\},
\]
equipped with the metric induced by
$\|\cdot\|_{n,\vartheta_\alpha,R}^{+}$. This space is complete.
The pair $(\mathcal J^+,\mathcal D)$ preserves it: the base contraction
factor is $\delta_\dagger\widehat d_\vartheta<1/2$, and the fiber contraction
factor is $\delta_\dagger\widehat d_{\vartheta_\alpha}<1$. Joint continuity
follows from
\[
\|[D\widetilde N_j(x_j)-D\widetilde N_j(\widetilde x_j)]Y_j\|
\le C\|x-\widetilde x\|_{n,\vartheta,R}^{\alpha}
 e^{\vartheta_\alpha(j-n)},
\qquad Y\in\mathscr Y_{n,R}.
\]
Iterating $(x,Y)\mapsto(\mathcal J^+(x),\mathcal D(x,Y))$ from $(0,0)$
therefore gives $(x_m,Dx_m)\to(x^\star,Y^\star)$ by fiber contraction.
Local uniform convergence on bounded time intervals identifies
$Y^\star=Dx^\star$. Letting $R\to\infty$ then gives the global identification.

Now set
\[
\Delta_Y:=\sup_{k\ge n}e^{-\vartheta_\alpha(k-n)}
\|Y_k^\star-\widetilde Y_k^\star\|.
\]
The cross term involving two different orbits has weight
$\vartheta+\alpha\vartheta=\vartheta_\alpha$. Subtraction and Step 1 yield
\begin{eqnarray}\label{est:discYfull}
\Delta_Y\le\delta_\dagger\widehat d_{\vartheta_\alpha}\Delta_Y
+C_\vartheta\|p_{cs}-\widetilde p_{cs}\|^\alpha .
\end{eqnarray}
Consequently, the graph map
\begin{eqnarray}\label{df:dischcs-full}
h^{cs}_{\widetilde\Phi}(n,p_{cs})
=-\sum_{j=n}^{\infty}T(n,j+1)\Pi_{u}(j+1)
\widetilde N_{j}(x_{j}^{\star}(p_{cs}))
\end{eqnarray}
has $n$-uniform $C^{1,\alpha}$ bounds and satisfies
\[
\|\partial_xh^{cs}_{\widetilde\Phi}(n,p_{cs})\|
\le\frac{2\delta_\dagger K^{2}}{1-e^{-(\gamma-\vartheta)}}<\frac14 .
\]
Orbit shifting and $\widetilde N_n(0)=D\widetilde N_n(0)=0$ give the
invariance and normalization in {\rm(i)}.

{\bf Step 3.} {\it Establish stable-leaf contraction and differentiability.}
Fix $p\in\mathcal M^{cs}_{\widetilde\Phi}(n)$, put
$p_j:=\widetilde\Phi_{j,n}(p)$ and
$\Delta_j(\phi):=\widetilde N_j(p_j+\phi)-\widetilde N_j(p_j)$. On
\[
\mathsf X^+_{n,\omega}:=\{\phi:\|\phi\|_{n,-\omega}^{+}
:=\sup_{k\ge n}e^{\omega(k-n)}\|\phi_k\|<\infty\},
\]
define
\begin{eqnarray}\label{eq:discLeaf}
\begin{aligned}
(\mathcal S_{n,p,q_s}\phi)_{k}
:={}&T(k,n)\Pi_{s}(n)(q_{s}-p)
+\sum_{j=n}^{k-1}T(k,j+1)\Pi_{s}(j+1)\Delta_{j}(\phi_{j})\\
&-\sum_{j=k}^{\infty}T(k,j+1)\Pi_{cu}(j+1)\Delta_{j}(\phi_{j}),
\qquad k\ge n .
\end{aligned}
\end{eqnarray}
Step 1 gives
\[
\|\mathcal S_{n,p,q_s}\phi\|_{n,-\omega}^{+}
\le K(\|p\|+\|q_s\|)
+\delta_\dagger\widehat d_\omega\|\phi\|_{n,-\omega}^{+},
\]
with contraction factor $\delta_\dagger\widehat d_\omega<1/2$. The unique
fixed point $\phi^\star$ determines $q:=p+\phi_n^\star$ and
$\mathcal L^s_{\widetilde\Phi}(n,p_{cs}(p),q_s):=\Pi_{cu}(n)q$.
Its estimate and $\|q_s\|\le K\|q\|$ imply \eqref{est:leafasymp}. Shifting the
sequence gives the forward inclusion.

For $z=(p_{cs},q_s)\in\mathbb B_R$, use
$\|\psi\|_{n,\rho,R}^+:=\sup_{k\ge n,z}e^{\rho(k-n)}\|\psi_k(z)\|$.
Differentiating \eqref{eq:discLeaf} gives $\psi=\mathcal Q(\phi^\star,\psi)$,
where
\begin{eqnarray}\label{eq:discQ-full}
\begin{aligned}
(\mathcal Q(\phi,\psi))_k\zeta
:={}&T(k,n)\Pi_s(n)(\zeta_2-\Pi_{cs}(n)\zeta_1)\\
&+\sum_{j=n}^{k-1}T(k,j+1)\Pi_s(j+1)
\{D\widetilde N_j(p_j+\phi_j)(Dp_j\zeta_1+\psi_j\zeta)
-D\widetilde N_j(p_j)Dp_j\zeta_1\}\\
&-\sum_{j=k}^{\infty}T(k,j+1)\Pi_{cu}(j+1)
\{D\widetilde N_j(p_j+\phi_j)(Dp_j\zeta_1+\psi_j\zeta)
-D\widetilde N_j(p_j)Dp_j\zeta_1\}.
\end{aligned}
\end{eqnarray}
Since $\vartheta-\alpha\omega<-\rho$,
\[
\|\mathcal Q(\phi,\psi)\|_{n,\rho,R}^+
\le K+\delta_\dagger\widehat d_\rho\|\psi\|_{n,\rho,R}^++C_R,
\]
and
\[
\|\mathcal Q(\phi,\psi)-\mathcal Q(\widetilde\phi,\psi)\|_{n,\rho,R}^+
\le C_R\|\phi-\widetilde\phi\|_{n,-\omega,R}^{\alpha}.
\]
Thus $(\mathcal S,\mathcal Q)$ is a continuous fiber contraction on every
$\mathbb B_R$. Its iterates satisfy $D\phi_m=\psi_m$, and weighted convergence
implies local uniform convergence of $\phi_m$ and $D\phi_m$. Hence
$D\phi^\star=\psi^\star$, with $n$-uniform local bounds.

{\bf Step 4.} {\it Prove the H\"older fiber estimate.}
Let $a:=\|p_{cs}-\widetilde p_{cs}\|$,
$b:=\|q_s-\widetilde q_s\|$, $u:=j-n$, and
\[
\Delta_n:=\sup_{k\ge n}e^{\varrho_1(k-n)}
\|\psi_k-\widetilde\psi_k\|.
\]
The fixed-point estimates give
\[
\begin{gathered}
\|p_j-\widetilde p_j\|\le Cae^{\vartheta u},\quad
\|Dp_j-D\widetilde p_j\|\le Ca^\alpha e^{\vartheta_\alpha u},\quad
\|\phi_j-\widetilde\phi_j\|\le C_R(a+b)e^{-\rho u},\\
\|Dp_j\|\le Ce^{\vartheta u},\quad
\|\phi_j\|+\|\widetilde\phi_j\|\le C_Re^{-\omega u},\quad
\|\psi_j\|+\|\widetilde\psi_j\|\le C_Re^{-\rho u}.
\end{gathered}
\]
For $G_j:=D\widetilde N_j(p_j+\phi_j)-D\widetilde N_j(p_j)$, subtraction of
\eqref{eq:discQ-full} produces the four terms
\[
\begin{aligned}
J_{1,j}&:=[D\widetilde N_j(p_j+\phi_j)
-D\widetilde N_j(\widetilde p_j+\widetilde\phi_j)]\psi_j,\\
J_{2,j}&:=D\widetilde N_j(\widetilde p_j+\widetilde\phi_j)
(\psi_j-\widetilde\psi_j),\\
J_{3,j}&:=(G_j-\widetilde G_j)Dp_j,\qquad
J_{4,j}:=\widetilde G_j(Dp_j-D\widetilde p_j).
\end{aligned}
\]
As in Lemma \ref{lm:leafholder},
\[
\begin{gathered}
\|J_{1,j}\|\le C_R\bigl(a^\alpha e^{(\alpha\vartheta-\rho)u}
+(a+b)^\alpha e^{-(1+\alpha)\rho u}\bigr),\qquad
\|J_{2,j}\|\le\delta_\dagger\Delta_ne^{-\varrho_1u},\\
\|J_{4,j}\|\le C_Ra^\alpha e^{(\vartheta_\alpha-\alpha\omega)u},
\end{gathered}
\]
while the mixed term requires interpolation:
\[
\begin{aligned}
\|J_{3,j}\|\le{}&
\min\{Ca^\alpha e^{\alpha\vartheta u},C_Re^{-\alpha\omega u}\}e^{\vartheta u}
+C_R(a+b)^\alpha e^{(\vartheta-\alpha\rho)u}\\
\le{}&C_R\bigl(a^\beta+(a+b)^\alpha\bigr)e^{-\varrho_1u}.
\end{aligned}
\]
Here the exponent $\beta/\alpha$ and the identity
$\beta(\omega+\vartheta)=\alpha\omega-\vartheta-\varrho_1$ are used.
Moreover, \eqref{cond:exponent} and \eqref{cond:param2} give
\[
\alpha\vartheta-\rho<-\varrho_1,\qquad
\vartheta_\alpha-\alpha\omega<-\varrho_1,\qquad
\vartheta-\alpha\rho<-\varrho_1 .
\]
Summing both series therefore yields
\[
\|\psi_k-\widetilde\psi_k\|
\le(\delta_\dagger\widehat d_{\varrho_1}\Delta_n
+C_R(a^\beta+b^\beta))e^{-\varrho_1(k-n)} .
\]
Since $\delta_\dagger\widehat d_{\varrho_1}<1$, this proves the stated
$n$-uniform $C^{1,\beta}$ estimate for $\mathcal L^s_{\widetilde\Phi}$.
\end{proof}

\begin{remark}\label{prop:discLPback}
The backward operator \eqref{eq:discLPminus} and its unstable-leaf analogue
give the center-unstable manifold and unstable foliation with the properties
analogous to Proposition \ref{prop:discLP}, including the backward growth
characterization and $n$-uniform $C^{1,\alpha}$ and $C^{1,\beta}$ bounds.
Only the restricted inverse on the center-unstable bundle is used. In
particular,
\[
\widetilde\Phi_n(\mathcal F^u_{\widetilde\Phi}(n,p))
\subset\mathcal F^u_{\widetilde\Phi}(n+1,\widetilde\Phi_n(p)),
\]
and backward orbits $(p_k),(q_k)$ on the same unstable leaf satisfy
\[
\|q_k-p_k\|\le Ce^{-\omega(n-k)}(\|p\|+\|q\|),
\qquad k\le n,\quad p=p_n,\ q=q_n .
\]
\end{remark}

The graphs $\widehat{\mathcal{M}}(n)$ form a center manifold of the
modified cocycle and agree with the original local center manifold near the
origin by Lemma \ref{lm:modmappropty}.

\begin{lemma}\label{lm:compatmod}
Assume that system \eqref{eq:ODE} satisfies \ref{Hyp-1}\,-\,\ref{Hyp-4}.
Then there exist $\sigma>0$, $r>0$ and $\sigma_0\in (0,r]$, independent of $n\in\mathbb{Z}$, such that
\begin{eqnarray}\label{eq:autocompat}
\widehat{\mathcal{M}}(n)
\subset \left(\mathcal{M}^{cs}_{\widetilde{\Phi}}(n)\cap\mathcal{M}^{cu}_{\widetilde{\Phi}}(n)\right),
\qquad n\in\mathbb{Z},
\end{eqnarray}
where $\mathcal{M}^{cs}_{\widetilde{\Phi}}$ and $\mathcal{M}^{cu}_{\widetilde{\Phi}}$
are the global center-stable and center-unstable manifolds of $\widetilde{\Phi}=\{\widetilde{\Phi}_{n}: n\in \mathbb{Z}\}$.
\end{lemma}

\begin{proof}
Define
\[
\widehat{\mathcal G}_n(x_c):=(x_c,\widehat h_c(n,x_c)),\qquad
T_n^c(x_c):=T_n(x_c,0),\qquad
H_n^c(x_c):=\Pi_c(n+1)G_n(\widehat{\mathcal G}_n(x_c)).
\]
Then
\begin{eqnarray}\label{eq:Xn}
X_n=T_n^c+H_n^c=T_n^c(Id+P_n^c),
\qquad P_n^c:=(T_n^c)^{-1}H_n^c .
\end{eqnarray}
By \ref{Hyp-2}, $T_n^c$ is invertible and
\begin{eqnarray}\label{est:centdirect}
K^{-1}e^{-\varepsilon}\le\|T_n^c\|\le Ke^\varepsilon,
\qquad n\in\mathbb Z .
\end{eqnarray}
The chain rule and \eqref{est:hcsmall} give
$\|\partial_x\widehat h_c(n,x_c)\|\le Cr^\alpha$. Hence
\begin{equation}\label{eq:H-small}
\Lip(H_n^c)\le C\delta(1+r^\alpha),
\qquad
\Lip(P_n^c)\le CK\delta e^\varepsilon(1+r^\alpha),
\end{equation}
with $C$ independent of $n$. Choose $\delta$ and $r$ so small that
$\Lip(P_n^c)\le1/2$. For each $y_c\in\mathbb E^c(n)$, the map
$x_c\mapsto y_c-P_n^c(x_c)$ is therefore a contraction, and its unique fixed
point solves $(Id+P_n^c)x_c=y_c$. Thus $Id+P_n^c$, and hence $X_n$, is
invertible.

By Lemma \ref{lm:modmappropty}{\rm(iii)}, every orbit on
$\widehat{\mathcal M}$ has the form
$x(k)=(x_c(k),\widehat h_c(k,x_c(k)))$, where $x_c(k+1)=X_k(x_c(k))$.
Let $\vartheta$ be as in Proposition \ref{prop:discLP}, and put
\[
\kappa:=\vartheta-\varepsilon>0,\qquad
L_H:=\sup_j\Lip(H_j^c).
\]
Decreasing $\sigma$ and $r$ if necessary, we also ensure that
\begin{eqnarray}\label{cond:LH}
\frac{K\max\{e^{-\varepsilon},e^\varepsilon\}L_H}{1-e^{-\kappa}}
\le\frac12 .
\end{eqnarray}
The forward variation-of-constants formula is
\begin{eqnarray}\label{eq:VCcenter}
x_c(k)=T^c(k,n)x_c(n)
+\sum_{j=n}^{k-1}T^c(k,j+1)H_j^c(x_c(j)),
\qquad k\ge n,
\end{eqnarray}
where $T^c(k,j):=T^c_{k-1}\circ\cdots\circ T^c_j$ and $T^c(j,j):=Id$.
For $u_k:=e^{-\vartheta(k-n)}\|x_c(k)\|$, this gives
\begin{eqnarray}\label{est:uconvol}
u_k\le K\|x_c(n)\|+Ke^{-\varepsilon}L_H
\sum_{j=n}^{k-1}e^{-\kappa(k-j)}u_j .
\end{eqnarray}
Induction using \eqref{cond:LH} yields $u_k\le2K\|x_c(n)\|$, namely
$\|x_c(k)\|\le2K\|x_c(n)\|e^{\vartheta(k-n)}$ for $k\ge n$.

For the backward orbit, invertibility of $X_k$ gives
$x_c(k)=X_k^{-1}(x_c(k+1))$ for $k<n$. Writing
$T^c(k,j):=(T^c(j,k))^{-1}$ for $k<j$, we obtain
\[
x_c(k)=T^c(k,n)x_c(n)
-\sum_{j=k}^{n-1}T^c(k,j+1)H_j^c(x_c(j)),
\qquad k\le n .
\]
Set $v_k:=e^{-\vartheta(n-k)}\|x_c(k)\|$. Multiplying by
$e^{-\vartheta(n-k)}$ gives
\[
v_k\le K\|x_c(n)\|+Ke^\varepsilon L_H
\sum_{j=k}^{n-1}e^{-\kappa(j-k)}v_j .
\]
Backward induction and \eqref{cond:LH} now yield
\begin{eqnarray}\label{est:xckback}
\|x_c(k)\|\le2K\|x_c(n)\|e^{\vartheta(n-k)},
\qquad k\le n .
\end{eqnarray}
Finally, the support of $\widehat h_c$ and \eqref{est:hcsmall} imply
$\|\widehat h_c(k,x_c)\|\le C(r_0r)^\alpha\|x_c\|$. The forward and
backward estimates therefore give, respectively,
\[
\sup_{k\ge n}e^{-\vartheta(k-n)}\|x(k)\|<\infty,
\qquad
\sup_{k\le n}e^{-\vartheta(n-k)}\|x(k)\|<\infty .
\]
The growth characterizations in Proposition \ref{prop:discLP} and its
backward counterpart prove both inclusions in \eqref{eq:autocompat}.
\end{proof}

At the origin, the derivative fixed-point equation for the stable leaves of
$\widetilde\Phi$ (the discrete counterpart of \eqref{df:Q}) reduces to
\begin{eqnarray}\label{est:DleafL0}
D_{q_{s}}\mathcal{L}^{s}_{\widetilde{\Phi}}(n,0,0)=0,
\qquad
D_{p_{cs}}\mathcal{L}^{s}_{\widetilde{\Phi}}(n,0,0)
=\Pi_{c}(n)|_{\mathbb{E}^{cs}(n)}.
\end{eqnarray}
Indeed, $D\widetilde N_k(0)=0$ eliminates all nonlinear terms; the
remaining linear term has zero $\mathbb E^{cu}(n)$-component in the leaf
variable and base-point component $\Pi_c(n)$, since
$\partial_xh_{cs}(n,0)=0$.

\begin{lemma}[Extension lemma]\label{lm:extension}
Assume that system \eqref{eq:ODE} satisfies \ref{Hyp-1}\,--\,\ref{Hyp-4}.
Let $\mathcal M^c_{\rm loc}$ be a $C^{1,\alpha}$ local center manifold of the
origin, and suppose that a discrete modification $\widetilde\Phi$ as in Lemma
\ref{lm:compatmod} satisfies
\[
\mathcal M^c_{\rm loc}(n)\cap U_{\sigma_0}
\subset\mathcal M^{cs}_{\widetilde\Phi}(n),
\qquad n\in\mathbb Z,
\]
for some $\sigma_0>0$ independent of $n$. Then there exist
$0<\sigma_e'<\sigma_e<\sigma_0$, independent of $n$, such that the local graphs
\[
\mathcal M^{cs}_{\rm loc}(n)
:=\{(\xi,h_{cs}(n,\xi)):\xi\in\mathcal I^n_{cs}\},
\qquad
\mathcal I^n_{cs}:=U_{\sigma_e}\cap\mathbb E^{cs}(n),
\]
where $h_{cs}:=h^{cs}_{\widetilde\Phi}$, have the following properties:
\begin{enumerate}
\item[{\rm(i)}]
$\mathcal M^c_{\rm loc}(n)\cap U_{\sigma_e'}
\subset\mathcal M^{cs}_{\rm loc}(n)$.
\vskip 2pt
\item[{\rm(ii)}] Every point of $\mathcal M^{cs}_{\rm loc}(n)$ lies on a
stable leaf through $\mathcal M^c_{\rm loc}(n)\cap U_{\sigma_0}$:
\[
\mathcal M^{cs}_{\rm loc}(n)
\subset\bigcup_{p\in\mathcal M^c_{\rm loc}(n)\cap U_{\sigma_0}}
\mathcal F^s_{\widetilde\Phi}(n,p).
\]
\vskip 2pt
\item[{\rm(iii)}] The maps $h_{cs}(n,\cdot)$ have $n$-uniform
$C^{1,\alpha}$ bounds and satisfy $h_{cs}(n,0)=\partial_xh_{cs}(n,0)=0$.
Moreover, if $m\le n$, $p\in\mathcal M^{cs}_{\rm loc}(m)$, and
$\Phi_{k,m}(p)\in U_{\sigma_e'}$ for $k=m,\ldots,n$, then
$\Phi_{n,m}(p)\in\mathcal M^{cs}_{\rm loc}(n)$.
\end{enumerate}
\end{lemma}

\begin{proof}
We choose $\sigma_e$ below and
set $\sigma_e':=\sigma_e/K$. If
$p\in\mathcal M^c_{\rm loc}(n)\cap U_{\sigma_e'}$, then
$p\in\mathcal M^{cs}_{\widetilde\Phi}(n)$ and
$\|\Pi_{cs}(n)p\|\le\sigma_e$. This proves {\rm(i)}.

For {\rm(ii)}, write a point of $\mathcal M^c_{\rm loc}(n)$ as
$(v,h_c(n,v))$, set $p_{cs}(v):=v+\Pi_s(n)h_c(n,v)$, and define
\[
\Gamma_n(v,q_s)
:=q_s+\Pi_c(n)\mathcal L^s_{\widetilde\Phi}(n,p_{cs}(v),q_s).
\]
Then $\Gamma_n(0,0)=0$ and $D\Gamma_n(0,0)=Id_{\mathbb E^{cs}(n)}$ by
\eqref{est:DleafL0}. Proposition \ref{prop:discLP} and the uniform graph
bounds give $C_e\ge1$ such that
$\|D\Gamma_n(v,q_s)-Id\|\le C_e(\|v\|+\|q_s\|)^\beta$ near the origin.
Choose $\varrho_e>0$, independently of $n$, with
$C_e\varrho_e^\beta\le1/2$. Theorem \ref{thm:appIFT}, applied to
$H_n((v,q_s),\xi):=\Gamma_n(v,q_s)-\xi$ on $V_{\varrho_e}$, has $M=1$ and
parameter radius $\varrho_e/2$. After shrinking $\varrho_e$ and $\sigma_e$
so that $2\sigma_e\le\varrho_e$, it gives a unique solution
$\xi\mapsto(v(n,\xi),q_s(n,\xi))$ on $\mathcal I^n_{cs}$, with $n$-uniform
$C^{1,\beta}$ bounds. We also ensure that $(v,h_c(n,v))$ lies in the
prescribed local graph and in $U_{\sigma_0}$.

By construction, the stable leaf through
$(v(n,\xi),h_c(n,v(n,\xi)))$ has $\mathbb E^{cs}(n)$-component $\xi$ at the
point determined by $q_s(n,\xi)$. Since this leaf lies in
$\mathcal M^{cs}_{\widetilde\Phi}(n)$, the point is
$(\xi,h_{cs}(n,\xi))$, proving {\rm(ii)}.

The regularity in {\rm(iii)} follows from Proposition
\ref{prop:discLP}{\rm(i)}. If an orbit segment remains in $U_{\sigma_e'}$,
Lemma \ref{lm:modmappropty}{\rm(i)} gives $\Phi_{k,m}=\widetilde\Phi_{k,m}$
along the segment. Forward invariance implies
$\Phi_{n,m}(p)\in\mathcal M^{cs}_{\widetilde\Phi}(n)$, while
$\|\Pi_{cs}(n)\Phi_{n,m}(p)\|\le K\sigma_e'=\sigma_e$.
Hence the endpoint belongs to $\mathcal M^{cs}_{\rm loc}(n)$.
\end{proof}

The same construction backward in time yields a local center-unstable
manifold $\mathcal{M}^{cu}_{\rm loc}$ containing
$\mathcal{M}^{c}_{{\rm loc}}(n)\cap U_{\sigma_{e}'}$.

\subsection{Center manifold conjugacy for the time-one map}

\begin{lemma}[Transversality lemma]\label{lm:transversal}
Assume that system \eqref{eq:ODE} satisfies \ref{Hyp-1}\,-\,\ref{Hyp-4}.
Let $\mathcal{M}^{c}_{\rm loc,1}$ and $\mathcal{M}^{c}_{\rm loc,2}$ be two
$C^{1,\alpha}$ local center manifolds of the origin
with graph maps $h_{c,1}(n,\cdot)$ and $h_{c,2}(n,\cdot)$, respectively.
Suppose that there exist a constant $\sigma_{0}>0$, independent of $n$,
and a discrete modification $\widetilde{\Phi}=\{\widetilde{\Phi}_{n}\}$ as in
Lemma \ref{lm:compatmod} such that
\[
\mathcal{M}^{c}_{{\rm loc}, i}(n)\cap U_{\sigma_{0}}\subset \mathcal{M}^{cs}_{\widetilde{\Phi}}(n),
\qquad n\in\mathbb{Z},\ \ i=1,2.
\]
Then there exist constants $0<\varrho<\varrho_{2}<\sigma_{0}$, independent of $n$, such that
\begin{enumerate}
\item[{\rm(i)}] For every $n\in\mathbb{Z}$ and every
$p\in \mathcal{M}^{c}_{{\rm loc},1}(n)\cap U_{\varrho}$,
the intersection
$\mathcal{F}^{s}_{\widetilde{\Phi}}(n,p)\cap \mathcal{M}^{c}_{{\rm loc},2}(n)\cap U_{\varrho_{2}}$
consists of exactly one point, denoted by $\mathcal{Q}^{n}(p)$.
\vskip 2pt
\item[{\rm(ii)}] $\mathcal{Q}^{n}(0)=0$, and $\mathcal{Q}^{n}$ is a
$C^{1,\beta}$ diffeomorphism from
$\mathcal{M}^{c}_{{\rm loc},1}(n)\cap U_{\varrho}$ onto its image, with
\[
\sup_{n\in\mathbb{Z}}\big(\|D\mathcal{Q}^{n}\|
+\ [D\mathcal{Q}^{n}]_{\beta}\big)<+\infty,
\]
where $\beta\in(0,\alpha)$ is the exponent of Proposition \ref{prop:discLP}{\rm(ii)}.
Moreover, its inverse is given by the symmetric construction
$q\mapsto \mathcal{F}^{s}_{\widetilde{\Phi}}(n,q)\cap \mathcal{M}^{c}_{{\rm loc},1}(n)$
and the image contains $\mathcal{M}^{c}_{{\rm loc},2}(n)\cap U_{\varrho'}$
for some $\varrho'\in(0,\varrho)$, independent of $n$.
\end{enumerate}
\end{lemma}

\begin{figure}[htbp]
\centering
\includegraphics[width=0.55\textwidth]{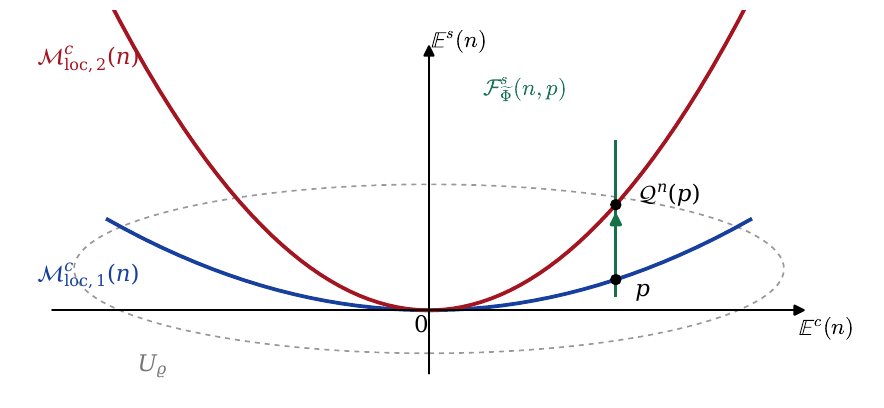}
\caption{The transversal intersection in Lemma \ref{lm:transversal}: for every
$p\in \mathcal{M}^{c}_{{\rm loc},1}(n)\cap U_{\varrho}$, the stable leaf
$\mathcal{F}^{s}_{\widetilde{\Phi}}(n,p)$ intersects the second local center manifold
$\mathcal{M}^{c}_{{\rm loc},2}(n)$ at exactly one point $\mathcal{Q}^{n}(p)$ inside $U_{\varrho_{2}}$.}
\label{fig:transversal}
\end{figure}

The analogous statement holds for the unstable foliation
$\mathcal{F}^{u}_{\widetilde{\Phi}}$ whenever both manifolds lie in
$\mathcal{M}^{cu}_{\widetilde{\Phi}}(n)\cap U_{\sigma_{0}}$.
Figure \ref{fig:transversal} illustrates the transversal intersection stated above.

\begin{proof}
Since $D_v h_{c,1}(n,0)=0$, the projection
$\Pi_{cs}(n)|_{\mathcal M^c_{{\rm loc},1}(n)}$ is a local diffeomorphism
onto its image. Set $\lambda:=\Pi_{cs}(n)p$ and define
\[
\mathcal P_n(q_s,v;\lambda)
:=q_s+\Pi_c(n)\mathcal L^s_{\widetilde\Phi}(n,\lambda,q_s)
-v-\Pi_s(n)h_{c,2}(n,v).
\]
Because both the stable leaf and the second local center manifold lie in the
graph $\mathcal M^{cs}_{\widetilde\Phi}(n)$, their intersections are
described by $\mathcal P_n(q_s,v;\lambda)=0$.

At the origin, $\mathcal P_n(0,0;0)=0$ and
$A_n:=D_{(q_s,v)}\mathcal P_n(0,0;0)$ satisfies
$A_n(\hat q_s,\hat v)=\hat q_s-\hat v$. Its inverse,
\[
A_n^{-1}\xi=(\Pi_s(n)\xi,-\Pi_c(n)\xi),
\]
is bounded uniformly in $n$.
Proposition \ref{prop:discLP}{\rm(ii)} and the uniform graph bounds give
$R_P,C_P,M_P>0$, independent of $n$, such that on $V_{R_P}$,
\begin{eqnarray*}
\|Id-A_n^{-1}D_{(q_s,v)}\mathcal P_n\|
&\le& C_PR_P^\beta\le\frac12,\\
\|A_n^{-1}D_\lambda\mathcal P_n\|&\le& M_P .
\end{eqnarray*}
Theorem \ref{thm:appIFT} yields a unique $C^{1,\beta}$ solution
$(q_s,v)=(q_s(n,\lambda),v(n,\lambda))$ for
$\|\lambda\|\le\delta_P:=\min\{R_P,R_P/(2M_P)\}$, with values in
$V_{R_P}$, the estimate $\|(q_s,v)\|\le2M_P\|\lambda\|$, and $n$-uniform
$C^{1,\beta}$ bounds.

Choose $\varrho_2\in(0,\sigma_0)$ so that every intersection in {\rm(i)}
lying in $U_{\varrho_2}$ belongs to this uniqueness cylinder. Then choose
$\varrho\in(0,\varrho_2)$ such that $\|\Pi_{cs}(n)p\|\le\delta_P$ and the
solution lies in $U_{\varrho_2}$ whenever
$p\in\mathcal M^c_{{\rm loc},1}(n)\cap U_\varrho$. The unique intersection is
therefore
\[
\mathcal Q^n(p)
:=q_s(n,\lambda)+\mathcal L^s_{\widetilde\Phi}(n,\lambda,q_s(n,\lambda)),
\qquad \lambda=\Pi_{cs}(n)p .
\]
This proves {\rm(i)}, $\mathcal Q^n(0)=0$, and the uniform estimate in
{\rm(ii)}.

Exchanging the roles of the two center manifolds gives a map
$\widetilde{\mathcal Q}^n$. Uniqueness of the intersections shows that
$\widetilde{\mathcal Q}^n\circ\mathcal Q^n$ and
$\mathcal Q^n\circ\widetilde{\mathcal Q}^n$ are the identity on the relevant
local pieces. Hence $\mathcal Q^n$ is a diffeomorphism onto its image. The
uniform continuity of the inverse and $\widetilde{\mathcal Q}^n(0)=0$ give an
$n$-independent $\varrho'\in(0,\varrho)$ such that the image contains
$\mathcal M^c_{{\rm loc},2}(n)\cap U_{\varrho'}$.
\end{proof}

The discrete conjugacy is obtained by composing a stable and an unstable
leaf projection through an auxiliary bridge center manifold.

\begin{proposition}\label{prop:intconj}
Assume that system \eqref{eq:ODE} satisfies \ref{Hyp-1}\,--\,\ref{Hyp-4}.
Let $\mathcal{M}^{c}_{{\rm loc},1}$ and $\mathcal{M}^{c}_{{\rm loc},2}$ be two $C^{1,\alpha}$ local center manifolds of the origin.
Then there exist constants $0<\varrho'<\varrho$, independent of $n$, and maps
\[
\mathcal{Q}^{n}:\mathcal{M}^{c}_{{\rm loc},1}(n)\cap U_{\varrho} \longrightarrow \mathcal{M}^{c}_{{\rm loc},2}(n),
\qquad n\in\mathbb{Z},
\]
with the following properties:
\begin{enumerate}
\item[\rm(i)] $\mathcal{Q}^{n}(0)=0$, $D\mathcal{Q}^{n}(0)=Id|_{\mathbb{E}^{c}(n)}$, and $\mathcal{Q}^{n}$ is a
$C^{1,\beta}$ diffeomorphism onto its image with
\[
\sup_{n\in\mathbb{Z}}\Big(\|D\mathcal{Q}^{n}\|+[D\mathcal{Q}^{n}]_{\beta}\Big)<+\infty.
\]

\item[\rm(ii)] The image of $\mathcal{Q}^{n}$ contains
$\mathcal{M}^{c}_{{\rm loc},2}(n)\cap U_{\varrho'}$.
\item[\rm(iii)] For every pair of integers $m\ge n$, the conjugacy relation
\begin{eqnarray}\label{eq:intconj}
\Phi_{m,n}\circ\mathcal{Q}^{n}(p)
=\mathcal{Q}^{m}\circ\Phi_{m,n}(p)
\end{eqnarray}
holds whenever $p\in\mathcal{M}^{c}_{{\rm loc},1}(n)\cap U_{\varrho'}$ and
both $\Phi_{k,n}(p)$ and $\Phi_{k,n}(\mathcal{Q}^{n}(p))$ remain in
$U_{\varrho}$ for every integer $k=n,\dots,m$.
\end{enumerate}
\end{proposition}

\begin{proof}
For $i=1,2$, Lemma \ref{lm:compatmod} gives discrete modifications
$\widetilde\Phi_i$ and constants $\sigma_i>0$, independent of $n$, such that
$\widetilde\Phi_{i,n}=\Phi_n$ on $U_{\sigma_i}$,
$\sup_{n,x}\|D\widetilde N_{i,n}(x)\|<\widehat\Theta$, and
\[
\mathcal M^c_{{\rm loc},i}(n)\cap U_{\sigma_i}
\subset\mathcal M^{cs}_{\widetilde\Phi_i}(n)
\cap\mathcal M^{cu}_{\widetilde\Phi_i}(n).
\]
After shrinking $\sigma_1$ and $\sigma_2$, set
$\sigma_0:=\sigma_1=\sigma_2$.

\vskip 4pt
{\bf Step 1.} {\it Construct a bridge center manifold connecting
$\mathcal M^c_{{\rm loc},1}$ and $\mathcal M^c_{{\rm loc},2}$.}

Lemma \ref{lm:extension} and its unstable counterpart give
$0<\sigma_e'<\sigma_e<\sigma_0$ and local graph families
\[
\begin{aligned}
\mathcal M^{cs}_{{\rm loc},1}(n)
&=\{(\xi,h^{(1)}_{cs}(n,\xi)):\xi\in\mathcal I^n_{cs}\},
&\mathcal I^n_{cs}&=U_{\sigma_e}\cap\mathbb E^{cs}(n),\\
\mathcal M^{cu}_{{\rm loc},2}(n)
&=\{(\eta,h^{(2)}_{cu}(n,\eta)):\eta\in\mathcal I^n_{cu}\},
&\mathcal I^n_{cu}&=U_{\sigma_e}\cap\mathbb E^{cu}(n),
\end{aligned}
\]
containing $\mathcal M^c_{{\rm loc},1}(n)\cap U_{\sigma_e'}$ and
$\mathcal M^c_{{\rm loc},2}(n)\cap U_{\sigma_e'}$, respectively. Here
$h^{(1)}_{cs}$ and $h^{(2)}_{cu}$ are the restrictions of the graph maps
associated with $\widetilde\Phi_1$ and $\widetilde\Phi_2$.
For a constant $\sigma_{b}\in(0,\sigma_{e}')$ to be chosen below, independent
of $n$, set
\[
\mathcal{M}^{c}_{{\rm loc},3}(n)
:=
\mathcal{M}^{cs}_{{\rm loc},1}(n)
\cap
\mathcal{M}^{cu}_{{\rm loc},2}(n)
\cap U_{\sigma_{b}}.
\]
In coordinates
$(u,v,w)\in\mathbb E^s(n)\oplus\mathbb E^c(n)\oplus\mathbb E^u(n)$, the
intersection is the zero set of
\[
\mathcal H^n(u,v,w)
:=\bigl(u-h^{(2)}_{cu}(n,(v,w)),\,w-h^{(1)}_{cs}(n,(u,v))\bigr).
\]
At the origin, $D_{(u,w)}\mathcal H^n=Id$ and $D_v\mathcal H^n=0$. The
$n$-uniform $C^{1,\alpha}$ bounds on the graph maps give
$R_b\in(0,\sigma_e]$ and $M_b>0$ such that, on $V_{R_b}$,
\[
\|Id-D_{(u,w)}\mathcal H^n\|\le\frac12,
\qquad \|D_v\mathcal H^n\|\le M_b .
\]
Theorem \ref{thm:appIFT} therefore gives unique $C^{1,\alpha}$ maps
\[
h_{c,3}(n,\cdot):\mathcal I^n_c\to\mathbb E^{su}(n),
\qquad
\mathcal I^n_c:=U_{\delta_b}\cap\mathbb E^c(n),
\quad \delta_b:=\min\{R_b,R_b/(2M_b)\},
\]
with $h_{c,3}(n,0)=D_v h_{c,3}(n,0)=0$ and $n$-uniform bounds. Choose
$\sigma_b>0$ so small that every zero in $U_{\sigma_b}$ lies in the
uniqueness cylinder and every graph point in $U_{\sigma_b}$ belongs to the
two local graph domains. Then
\[
\mathcal M^c_{{\rm loc},3}(n)
=\{(v,h_{c,3}(n,v)):v\in\mathcal I^n_c\}\cap U_{\sigma_b}.
\]

We now verify two-sided segment invariance under $\{\Phi_n\}$. Fix the radii
so that
\[
0<\sigma_b<\sigma_e'<\sigma_e<\sigma_0,
\qquad K\sigma_b\le\sigma_e,
\]
where $K\ge1$ bounds all trichotomy projections. Thus every segment
in $U_{\sigma_b}$ lies in $U_{\sigma_0}$, where the original and both
modified cocycles coincide, and its center-stable and center-unstable
projections remain in the local graph domains.

Let $p\in\mathcal M^c_{{\rm loc},3}(n)$ and suppose that
$\Phi_{k,n}(p)\in U_{\sigma_b}$ for $k=n,\ldots,m$. Lemma
\ref{lm:extension}{\rm(iii)} gives
$q:=\Phi_{m,n}(p)\in\mathcal M^{cs}_{{\rm loc},1}(m)$. To verify the
center-unstable component, concatenate a backward orbit of $p$ under
$\widetilde\Phi_2$, chosen by the backward growth characterization, with the
finite segment $\Phi_{j,n}(p)$, $j=n,\ldots,m$. This is a backward orbit of
$q$ under $\widetilde\Phi_2$ with finite weighted norm. Hence
$q\in\mathcal M^{cu}_{\widetilde\Phi_2}(m)$, and the projection estimate
places it in $\mathcal M^{cu}_{{\rm loc},2}(m)$. Therefore
$q\in\mathcal M^c_{{\rm loc},3}(m)$.

Conversely, let $(x_k)_{k=n}^m$ be an orbit segment in $U_{\sigma_b}$ with
$x_m=q\in\mathcal M^c_{{\rm loc},3}(m)$. Concatenating it with a forward
orbit of $q$ under $\widetilde\Phi_1$ shows that $x_n$ has finite
$e^{\vartheta(k-n)}$-growth. Thus
$x_n\in\mathcal M^{cs}_{{\rm loc},1}(n)$ by the growth characterization and
the projection estimate. The unstable counterpart of Lemma
\ref{lm:extension}{\rm(iii)}, applied backward along the segment, gives
$x_n\in\mathcal M^{cu}_{{\rm loc},2}(n)$. Hence
$x_n\in\mathcal M^c_{{\rm loc},3}(n)$. This proves the asserted two-sided
segment invariance.

\vskip 4pt

{\bf Step 2.} {\it Define the stable and unstable leaf projections
between the local center manifolds.}

By construction,
\[
\mathcal{M}^{c}_{{\rm loc},1}(n)\cap U_{\sigma_{0}}
\subset\mathcal{M}^{cs}_{\widetilde{\Phi}_{1}}(n),
\qquad
\mathcal{M}^{c}_{{\rm loc},3}(n)
\subset\mathcal{M}^{cs}_{{\rm loc},1}(n)
\subset\mathcal{M}^{cs}_{\widetilde{\Phi}_{1}}(n),
\]
and
\[
\mathcal{M}^{c}_{{\rm loc},2}(n)\cap U_{\sigma_{0}}
\subset\mathcal{M}^{cu}_{\widetilde{\Phi}_{2}}(n),
\qquad
\mathcal{M}^{c}_{{\rm loc},3}(n)
\subset\mathcal{M}^{cu}_{{\rm loc},2}(n)
\subset\mathcal{M}^{cu}_{\widetilde{\Phi}_{2}}(n).
\]
Applying Lemma \ref{lm:transversal} to the pair
$(\mathcal{M}^{c}_{{\rm loc},1},\mathcal{M}^{c}_{{\rm loc},3})$ with the
modification $\widetilde{\Phi}_{1}$ yields constants
$0<\varrho_{13}<\varrho_{13,2}$,
independent of $n$, and a $C^{1,\beta}$ diffeomorphism
\[
\mathcal{Q}^{n}_{13}:
\mathcal{M}^{c}_{{\rm loc},1}(n)\cap U_{\varrho_{13}}
\longrightarrow \mathcal{M}^{c}_{{\rm loc},3}(n)
\]
onto its image, defined by
\[
\{\mathcal{Q}^{n}_{13}(p)\}
=
\mathcal{F}^{s}_{\widetilde{\Phi}_{1}}(n,p)
\cap\mathcal{M}^{c}_{{\rm loc},3}(n)\cap U_{\varrho_{13,2}}.
\]
Similarly, applying the unstable counterpart of Lemma \ref{lm:transversal} to the pair
$(\mathcal{M}^{c}_{{\rm loc},3},\mathcal{M}^{c}_{{\rm loc},2})$ with the
modification $\widetilde{\Phi}_{2}$ yields constants
$0<\varrho_{32}<\varrho_{32,2}$,
independent of $n$, and a $C^{1,\beta}$ diffeomorphism
\[
\mathcal{Q}^{n}_{32}:
\mathcal{M}^{c}_{{\rm loc},3}(n)\cap U_{\varrho_{32}}
\longrightarrow \mathcal{M}^{c}_{{\rm loc},2}(n)
\]
onto its image, defined by
\[
\{\mathcal{Q}^{n}_{32}(q)\}
=
\mathcal{F}^{u}_{\widetilde{\Phi}_{2}}(n,q)
\cap\mathcal{M}^{c}_{{\rm loc},2}(n)\cap U_{\varrho_{32,2}}.
\]
Since $\mathcal{Q}^{n}_{13}(0)=0$ and $\sup_n\|D\mathcal{Q}^{n}_{13}\|<\infty$,
there exists
$\varrho\in(0,\min\{\varrho_{13},\varrho_{32},\sigma_{b}\})$, independent of $n$, such that
\[
\mathcal{Q}^{n}_{13}\big(\mathcal{M}^{c}_{{\rm loc},1}(n)\cap U_{\varrho}\big)
\subset\mathcal{M}^{c}_{{\rm loc},3}(n)\cap U_{\varrho_{32}}.
\]
Define
\[
\mathcal{Q}^{n}:=\mathcal{Q}^{n}_{32}\circ\mathcal{Q}^{n}_{13}.
\]
Then $\mathcal{Q}^{n}$ is a $C^{1,\beta}$ diffeomorphism onto its image,
$\mathcal{Q}^{n}(0)=0$, and
\[
\sup_{n\in\mathbb{Z}}
\Big(\|D\mathcal{Q}^{n}\|+[D\mathcal{Q}^{n}]_{\beta}\Big)<+\infty.
\]
Moreover, differentiating the two intersection problems at the origin and
using \eqref{est:DleafL0} and $D_v h_{c,i}(n,0)=0$ give
$D\mathcal Q_{13}^n(0)=D\mathcal Q_{32}^n(0)=Id|_{\mathbb E^c(n)}$. Hence
$D\mathcal Q^n(0)=Id|_{\mathbb E^c(n)}$.
Since each factor has an $n$-uniform inverse map fixing the origin, the image
of $\mathcal{Q}^{n}$ contains $\mathcal{M}^{c}_{{\rm loc},2}(n)\cap
U_{\varrho'}$ for some $\varrho'\in(0,\varrho)$ independent of $n$.

Figure \ref{fig:bridge} illustrates the bridge manifold and the two leaf
projections.
\begin{figure}[htbp]
\centering
\includegraphics[width=0.55\textwidth]{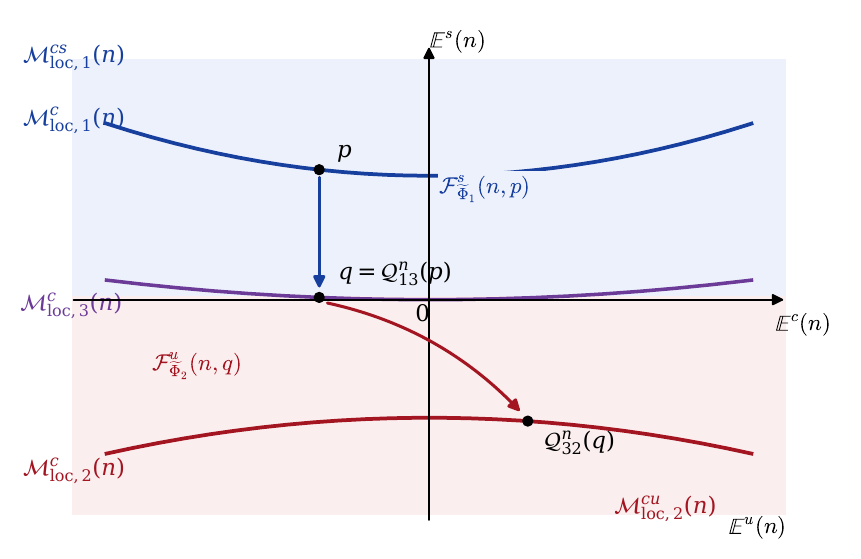}
\caption{The bridge construction in the proof of Proposition \ref{prop:intconj}:
the auxiliary local center manifold
$\mathcal{M}^{c}_{{\rm loc},3}(n)=\mathcal{M}^{cs}_{{\rm loc},1}(n)\cap\mathcal{M}^{cu}_{{\rm loc},2}(n)$
lies in the intersection of the local center-stable manifold through $\mathcal{M}^{c}_{{\rm loc},1}(n)$
and the local center-unstable manifold through $\mathcal{M}^{c}_{{\rm loc},2}(n)$.
The conjugacy $\mathcal{Q}^{n}=\mathcal{Q}^{n}_{32}\circ\mathcal{Q}^{n}_{13}$ first sends
$p\in\mathcal{M}^{c}_{{\rm loc},1}(n)$ along the stable leaf to
$q:=\mathcal{Q}^{n}_{13}(p)\in\mathcal{M}^{c}_{{\rm loc},3}(n)$, and then sends $q$
along the unstable leaf to $\mathcal{Q}^{n}_{32}(q)\in\mathcal{M}^{c}_{{\rm loc},2}(n)$.}
\label{fig:bridge}
\end{figure}

\vskip 4pt
{\bf Step 3.} {\it Verify the integer-time conjugacy.}

The case $m=n$ is immediate. Let $m>n$ and let
$p\in\mathcal{M}^{c}_{{\rm loc},1}(n)\cap U_{\varrho'}$ be
such that $\Phi_{k,n}(p)$ and $\Phi_{k,n}(\mathcal{Q}^{n}(p))$ remain in
$U_{\varrho}$ for $k=n,\dots,m$. Set
\[
q:=\mathcal{Q}^{n}_{13}(p)\in\mathcal{M}^{c}_{{\rm loc},3}(n).
\]
We first show that the orbit of $q$ remains in the admissible neighborhood up
to time $m$. Since $q\in\mathcal{F}^{s}_{\widetilde{\Phi}_{1}}(n,p)$, the
forward-asymptotic property \eqref{est:leafasymp} gives, as long as the two
orbits remain in $U_{\sigma_{0}}$,
\[
\|\widetilde{\Phi}_{1,k,n}(q)-\widetilde{\Phi}_{1,k,n}(p)\|
\le Ce^{-\omega(k-n)}\big(\|p\|+\|q\|\big),
\qquad n\le k\le m.
\]
Moreover, $\|q\|\le C_0\|p\|$ for a constant $C_0$ independent of $n$, since
$\mathcal{Q}^{n}_{13}$ has a uniform derivative bound and fixes the origin.
Since $\widetilde\Phi_{1,j}=\Phi_j$ on $U_{\sigma_0}$, a continuation
argument using this estimate gives
\[
\Phi_{k,n}(q)=\widetilde{\Phi}_{1,k,n}(q)\in U_{\varrho},
\qquad k=n,\dots,m,
\]
after shrinking $\varrho'$ if necessary. The foliation invariance implies
\[
\Phi_{k,n}(q)
\in
\mathcal{F}^{s}_{\widetilde{\Phi}_{1}}\big(k,\Phi_{k,n}(p)\big)
\subset\mathcal{M}^{cs}_{\widetilde{\Phi}_{1}}(k).
\]
Since $q\in\mathcal{M}^{c}_{{\rm loc},3}(n)$ and
$\varrho\le\sigma_{b}$, the two-sided segment invariance established in
Step 1 now gives
\[
\Phi_{k,n}(q)\in\mathcal{M}^{c}_{{\rm loc},3}(k),
\qquad k=n,\dots,m.
\]
In particular,
\[
\Phi_{m,n}(q)\in
\mathcal{F}^{s}_{\widetilde{\Phi}_{1}}\big(m,\Phi_{m,n}(p)\big)
\cap\mathcal{M}^{c}_{{\rm loc},3}(m)\cap U_{\varrho},
\]
and the uniqueness part of Lemma \ref{lm:transversal} gives
\begin{eqnarray}\label{eq:conjmid}
\Phi_{m,n}(q)=\mathcal{Q}^{m}_{13}\big(\Phi_{m,n}(p)\big).
\end{eqnarray}

On the other hand,
$\mathcal{Q}^{n}(p)=\mathcal{Q}^{n}_{32}(q)
\in\mathcal{F}^{u}_{\widetilde{\Phi}_{2}}(n,q)$.
Since its forward orbit remains in $U_{\varrho}$ by hypothesis, the original
and the second modified cocycles coincide along it. The invariance of unstable
leaves gives
\[
\Phi_{m,n}\big(\mathcal{Q}^{n}(p)\big)
\in
\mathcal{F}^{u}_{\widetilde{\Phi}_{2}}\big(m,\Phi_{m,n}(q)\big).
\]
The discrete local invariance of $\mathcal{M}^{c}_{{\rm loc},2}$ also gives
$\Phi_{m,n}(\mathcal{Q}^{n}(p))\in\mathcal{M}^{c}_{{\rm loc},2}(m)$.
Consequently, the uniqueness in the unstable counterpart of Lemma \ref{lm:transversal}
yields
\[
\Phi_{m,n}\big(\mathcal{Q}^{n}(p)\big)
=
\mathcal{Q}^{m}_{32}\big(\Phi_{m,n}(q)\big).
\]
Combining this with \eqref{eq:conjmid}, we obtain
\[
\Phi_{m,n}\big(\mathcal{Q}^{n}(p)\big)
=
\mathcal{Q}^{m}_{32}\Big(\mathcal{Q}^{m}_{13}\big(\Phi_{m,n}(p)\big)\Big)
=
\mathcal{Q}^{m}\big(\Phi_{m,n}(p)\big).
\]
This establishes \eqref{eq:intconj} for every $m\ge n$.
\end{proof}

\subsection{Lifting the conjugacy to the continuous system}
\label{sec:realtime}

We extend the integer-time conjugacy to real times by using a two-sided
reduced flow near the origin. The construction requires the following
unit-time regularity estimate.

\begin{lemma}[Uniform unit-time regularity]\label{lm:unitC1alpha}
Assume that system \eqref{eq:ODE} satisfies \ref{Hyp-1}\,--\,\ref{Hyp-4}.
Let $F_{\sigma}$ be a cut-off furnished by Lemma \ref{lm:modfunct}. Then there exist $r_{\ast}>0$ and
$C_{\ast}>0$, independent of $s,\tau$, such that for
$0\le\tau-s\le1$ and $x,y\in U_{r_{\ast}}$, the original solutions
$\Psi(\theta,s)x$ and $\Psi(\theta,s)y$ exist and remain in $U_{\sigma}$ for
$\theta\in[s,\tau]$, and
\begin{eqnarray}\label{est:unitC1alpha}
\|D\Psi(\tau,s)x\|\le C_{\ast},\qquad
\|D\Psi(\tau,s)x-D\Psi(\tau,s)y\|
\le C_{\ast}\|x-y\|^{\alpha}.
\end{eqnarray}
\end{lemma}

\begin{proof}
Let $\Psi_{\sigma}$ be the globally defined cut-off flow. By
\eqref{df:bgrowth}, there is $M>0$, independent of the time variables, such
that $\|T(\tau,\theta)\|\le M$ for $0\le\tau-\theta\le1$. Write
$\delta:=\sup_{t,x}\|\partial_xF_{\sigma}(t,x)\|$ and let $\widetilde B$ be
the uniform H\"older constant in Lemma \ref{lm:modfunct}{\rm(iii)}. Since
$F_{\sigma}(t,0)=0$, variation of constants and Gronwall's inequality give
\begin{eqnarray}\label{est:unitflowbounds}
\|\Psi_{\sigma}(\tau,s)x\|\le C_{0}\|x\|,\qquad
\|\Psi_{\sigma}(\tau,s)x-\Psi_{\sigma}(\tau,s)y\|
\le C_{0}\|x-y\|,
\end{eqnarray}
where $C_{0}:=Me^{M\delta}$ and $0\le\tau-s\le1$. The derivative
$V_{x}(\theta):=D\Psi_{\sigma}(\theta,s)x$ satisfies
\begin{eqnarray}\label{eq:unitvariation}
V_{x}(\tau)=T(\tau,s)+\int_{s}^{\tau}T(\tau,\theta)
\partial_xF_{\sigma}\big(\theta,\Psi_{\sigma}(\theta,s)x\big)
V_{x}(\theta)\,d\theta .
\end{eqnarray}
Consequently, $\|V_{x}(\tau)\|\le C_{0}$. Subtracting
\eqref{eq:unitvariation} at $x$ and $y$, and using
\eqref{est:unitflowbounds}, yields
\[
\begin{aligned}
\|V_{x}(\tau)-V_{y}(\tau)\|
\le M\widetilde B C_{0}^{1+\alpha}
\|x-y\|^{\alpha}+M\delta\int_{s}^{\tau}\|V_{x}(\theta)-V_{y}(\theta)\|\,d\theta .
\end{aligned}
\]
Gronwall's inequality therefore gives a constant $C_{\ast}$, independent of
$s,\tau$, for which \eqref{est:unitC1alpha} holds for $\Psi_{\sigma}$.
Finally, choose $0<r_{\ast}<\sigma/C_{0}$. The first estimate in
\eqref{est:unitflowbounds} keeps every such unit-time cut-off segment in
$U_{\sigma}$, where $F_{\sigma}=F$. Uniqueness identifies this segment with
the original flow and proves the lemma.
\end{proof}

\begin{lemma}[Real-time extension]\label{lm:realtime}
Assume that system \eqref{eq:ODE} satisfies \ref{Hyp-1}\,--\,\ref{Hyp-4}.
Let $\mathcal{M}^{c}_{{\rm loc},1}$ and $\mathcal{M}^{c}_{{\rm loc},2}$ be
$C^{1,\alpha}$ local center manifolds of the origin, and suppose that
$\{\mathcal{Q}^{n}\}$ has the properties stated in Proposition
\ref{prop:intconj}, with constants $0<\varrho'<\varrho$ independent of $n$.
Then there exist neighborhoods $\mathcal{V}\subset\mathcal{W}\subset\mathcal{E}$
of the origin, independent of $t$, and a continuous map
\[
\mathcal Q:\{(t,p):t\in\mathbb R,\ p\in\mathcal M^{c}_{{\rm loc},1}(t)
\cap\mathcal W\}\longrightarrow\mathcal E,
\qquad \mathcal Q(t,p)=:\mathcal Q^{t}(p),
\]
with the following properties:
\begin{enumerate}
\item[\rm(i)] $\mathcal{Q}^{t}$ is a $C^{1,\beta}$ diffeomorphism from
$\mathcal{M}^{c}_{{\rm loc},1}(t)\cap\mathcal{W}$ onto its image in
$\mathcal{M}^{c}_{{\rm loc},2}(t)$, and its image contains
$\mathcal{M}^{c}_{{\rm loc},2}(t)\cap\mathcal{V}$;
\item[\rm(ii)] $\mathcal{Q}^{t}(0)=0$,
$D\mathcal{Q}^{t}(0)=Id|_{\mathbb{E}^{c}(t)}$, and
\begin{eqnarray}\label{est:Qunif}
\sup_{t\in\mathbb{R}}\Big(\|D\mathcal{Q}^{t}\|+[D\mathcal{Q}^{t}]_{\beta}\Big)<+\infty;
\end{eqnarray}
\item[\rm(iii)] the conjugacy relation
\begin{eqnarray}\label{eq:conj}
\Psi(\tau,t)\circ\mathcal{Q}^{t}=\mathcal{Q}^{\tau}\circ\Psi(\tau,t)
\end{eqnarray}
holds for every $p\in\mathcal{M}^{c}_{{\rm loc},1}(t)\cap\mathcal{V}$ such that
$\Psi(s,t)(p)\in\mathcal{V}$ and $\Psi(s,t)\mathcal{Q}^{t}(p)\in\mathcal{V}$
for all $s$ between $t$ and $\tau$.
\end{enumerate}
\end{lemma}
\begin{proof}
{\bf Step 1.} {\it Construct the two-sided reduced flow.}

Apply the following construction to either local center manifold and suppress
its index. All radii and bounds will be independent of $s,\tau$. Choose
$r_{H}>0$ such that, whenever $\|v\|<r_{H}$, the point $(v,h_{c}(s,v))$
belongs to $U_{r_{\ast}}$ and its unit-time orbit remains in the width
neighborhood of the manifold. For $0\le\tau-s\le1$, define
\[
H:\mathcal I^{s}_{c}\cap U_{r_{H}}\longrightarrow\mathbb E^{c}(\tau),
\qquad
H(v):=\Pi_{c}(\tau)\Psi(\tau,s)\big(v,h_{c}(s,v)\big).
\]
Lemma \ref{lm:unitC1alpha} shows that $H$ is $C^{1,\alpha}$ with uniform
bounds. Moreover, $H(0)=0$ and, since $D_v h_c(s,0)=0$,
\[
A:=DH(0)=T(\tau,s)|_{\mathbb E^{c}(s)}:
\mathbb E^{c}(s)\longrightarrow\mathbb E^{c}(\tau).
\]
By \ref{Hyp-2}{\rm(ii)}--{\rm(iii)}, $A$ is an isomorphism with
$\|A^{-1}\|\le M_{0}:=Ke^{\varepsilon}$. The uniform $C^{1,\alpha}$ bound
gives $C_H>0$ such that $\|DH(v)-A\|\le C_H\|v\|^{\alpha}$. Choose
$r'_{H}\in(0,r_{H})$ satisfying $M_0C_H(r'_{H})^{\alpha}\le1/2$. Then
\[
\|Id-A^{-1}DH(v)\|\le\frac12,
\qquad
\|A^{-1}D_w(H(v)-w)\|\le M_0
\]
on $V_{r'_{H}}$. Theorem \ref{thm:appIFT}, applied to $H(v)-w$, therefore
provides $\sigma_b\in(0,r'_{H}/(2M_0)]$ and a unique local inverse
$w\mapsto H^{-1}(w)$ for $\|w\|\le\sigma_b$, with values in
$\{\|v\|\le r'_{H}\}$ and uniform $C^{1,\alpha}$ bounds.

After shrinking $\sigma_b$ to accommodate the projection and graph bounds,
let $z=(w,h_c(\tau,w))\in\mathcal M^{c}_{\rm loc}(\tau)\cap U_{\sigma_b}$,
$v:=H^{-1}(w)$, and $y:=(v,h_c(s,v))$. Local invariance and the graph
representation give $\Psi(\tau,s)(y)=z$. Define the reduced backward branch
by $\Psi(s,\tau)(z):=y$. It is unique within $\{\|v\|<r'_{H}\}$ and is
$C^{1,\alpha}$ in $z$, uniformly in $s,\tau$. Uniqueness on the common local
domains yields the reduced cocycle identities
\[
\Psi(s,\theta)\circ\Psi(\theta,\tau)=\Psi(s,\tau),
\qquad
\Psi(\theta,\tau)\circ\Psi(\tau,\theta)=Id .
\]

{\bf Step 2.} {\it Extend the conjugacy to real times.}

For $t\in\mathbb{R}$, set $n:=\lfloor t\rfloor$ and define
\begin{eqnarray}\label{df:realQ}
\mathcal{Q}^{t}(p):=\Psi(t,n)\circ\mathcal{Q}^{n}\circ\Psi(n,t)(p),
\qquad p\in\mathcal{M}^{c}_{{\rm loc},1}(t)\cap\mathcal{W}.
\end{eqnarray}
Here $\Psi(n,t)$ is the reduced backward branch from Step 1. Choose
$\mathcal{W}:=U_{\varrho_W}$, with $\varrho_W>0$ independent of $t$, so that
all factors are defined, $\Psi(n,t)(p)\in
\mathcal{M}^{c}_{{\rm loc},1}(n)\cap U_{\varrho'}$, and the forward
unit-time segments starting from this point and its image under
$\mathcal{Q}^{n}$ remain in $U_{\varrho}$.

Formula \eqref{df:realQ} reduces to $\mathcal{Q}^{n}$ at integer times, and
\eqref{eq:intconj} shows that its left-hand limit at $n+1$ is
$\mathcal{Q}^{n+1}$. The construction is therefore continuous across integer
times; strong continuity of $\Psi$ and continuity of the graph maps give
continuity on each interval $[n,n+1)$.

The reduced flow factors have uniform $C^{1,\alpha}$ bounds, while
$\mathcal{Q}^{n}$ has uniform $C^{1,\beta}$ bounds. Since $\beta<\alpha$,
\eqref{df:realQ} is $C^{1,\beta}$ and satisfies \eqref{est:Qunif}. As a
composition of local diffeomorphisms, $\mathcal{Q}^{t}$ is a diffeomorphism
onto its image. The uniform containment at integer times and the uniform
bounds for the reduced flow factors provide a time-independent neighborhood
$\mathcal{V}$ such that the image contains
$\mathcal{M}^{c}_{{\rm loc},2}(t)\cap\mathcal{V}$. Finally, tangency of the
center-manifold
graphs and $D\mathcal{Q}^{n}(0)=Id|_{\mathbb E^{c}(n)}$ give
\[
D\mathcal{Q}^{t}(0)
=T(t,n)|_{\mathbb{E}^{c}(n)}\circ T(n,t)|_{\mathbb{E}^{c}(t)}
=Id|_{\mathbb{E}^{c}(t)} .
\]

{\bf Step 3.} {\it Verify the real-time conjugacy.}

Shrink $\mathcal{V}$ if necessary so that every reduced branch and
integer-time relation used below applies along the orbit segments in the
hypothesis. If $t<\tau$, put $n:=\lfloor t\rfloor$ and
$m:=\lfloor\tau\rfloor$. The integer-time relation gives
$\Psi(m,n)\circ\mathcal{Q}^{n}=\mathcal{Q}^{m}\circ\Psi(m,n)$, with
the case $m=n$ being immediate. Consequently,
\[
\begin{aligned}
\Psi(\tau,t)\circ\mathcal{Q}^{t}
&=\Psi(\tau,n)\circ\mathcal{Q}^{n}\circ\Psi(n,t)\\
&=\Psi(\tau,m)\circ\mathcal{Q}^{m}\circ\Psi(m,n)\circ\Psi(n,t)
=\mathcal{Q}^{\tau}\circ\Psi(\tau,t).
\end{aligned}
\]

If $\tau<t$, put $a:=\lfloor\tau\rfloor$ and $b:=\lfloor t\rfloor$.
Applying the local reduced backward branch to the forward integer-time
relation yields, for $a<b$,
\begin{eqnarray}\label{eq:intconjback}
\Psi(a,b)\circ\mathcal{Q}^{b}=\mathcal{Q}^{a}\circ\Psi(a,b);
\end{eqnarray}
the case $a=b$ is immediate. Using \eqref{eq:intconjback} and the reduced
cocycle identities, we obtain
\[
\begin{aligned}
\Psi(\tau,t)\circ\mathcal{Q}^{t}
&=\Psi(\tau,b)\circ\mathcal{Q}^{b}\circ\Psi(b,t)\\
&=\Psi(\tau,a)\circ\mathcal{Q}^{a}\circ\Psi(a,b)\circ\Psi(b,t)
=\mathcal{Q}^{\tau}\circ\Psi(\tau,t).
\end{aligned}
\]
This proves \eqref{eq:conj} in both time directions.
\end{proof}

\begin{proof}[\itshape\bfseries Proof of Theorem \ref{thm:conjgc}]
Fix $\beta\in(0,\alpha)$ and
$0<c<\min\{\alpha,(1+\alpha)^{-1}\}$. Choose $\varepsilon\in(0,\gamma)$
sufficiently small, satisfying \eqref{cond:epsdelta0}, $\varepsilon<c\gamma$,
and $\beta<\beta^{\ast}$, with $\beta^{\ast}$ as in \eqref{df:betaast}. This
is possible because $\beta^{\ast}\to\alpha$ as $\varepsilon\to0$. Set
$\rho=c\gamma$ and, for an auxiliary number $\iota>0$, define
\[
\vartheta=\varepsilon+\iota,\qquad
\omega=\gamma-\iota,\qquad
\varrho_{1}=\varepsilon+\iota .
\]
The conditions \eqref{cond:exponent} and \eqref{cond:param2} follow from
\[
\begin{gathered}
\varepsilon<c\gamma,\qquad
c\gamma<\alpha(\gamma-\iota)-(\varepsilon+\iota),\qquad
\varepsilon+\iota<\alpha c\gamma-(\varepsilon+\iota),\\
(1+\alpha)c\gamma<\gamma,\qquad
\varepsilon<(1+\alpha)(\varepsilon+\iota)<\gamma,\qquad
0<\iota<\gamma-\varepsilon .
\end{gathered}
\]
The second and third displayed inequalities imply, respectively,
$\rho<\alpha\omega-\vartheta$ and
$\varrho_1<\alpha\rho-\vartheta$. The remaining displays give
$\rho_\alpha<\gamma$, $\vartheta_\alpha<\gamma$, and
$\omega\in(\varepsilon,\gamma)$. All of them hold for every sufficiently
small $\iota>0$, after $\varepsilon$ has been fixed as above.

Moreover,
\[
\beta_{\mathrm{fol}}(\iota):=
\frac{\alpha\omega-\vartheta-\varrho_{1}}{\omega+\vartheta}
=\frac{\alpha\gamma-2\varepsilon-(\alpha+2)\iota}{\gamma+\varepsilon}
\longrightarrow\beta^{\ast}\qquad\text{as }\iota\to0 .
\]
Since $\beta<\beta^{\ast}$, fix $\iota$ so small that
$\beta_{\mathrm{fol}}:=\beta_{\mathrm{fol}}(\iota)>\beta$. Fix
$K=K(\varepsilon)$ and evaluate all continuous and discrete thresholds at
this tuple before choosing the cut-offs. Proposition \ref{prop:intconj} and
Lemma \ref{lm:realtime} then yield time-independent neighborhoods
$\mathcal V\subset\mathcal W$ and a continuous family of
$C^{1,\beta_{\mathrm{fol}}}$ diffeomorphisms satisfying \eqref{est:Qunif}
and \eqref{eq:conj} with exponent $\beta_{\mathrm{fol}}$. Since
$\beta_{\mathrm{fol}}>\beta$ and $\mathcal W$ is bounded, the H\"older
seminorm at exponent $\beta$ is bounded uniformly in time. This proves the
stated $C^{1,\beta}$ conjugacy.
\end{proof}

\appendix
\section{The fiber contraction theorem}
\label{sec:app-FCT}

We recall the fiber contraction theorem.

\begin{lemma}[see {\cite[p.136]{HPS-77}}]\label{lmapp:FCT}
Let $\mathcal E_1$ and $\mathcal E_2$ be Banach spaces, and let
\[
\mathcal P(b_1,b_2)=(\mathcal P_1(b_1),\mathcal P_2(b_1,b_2)),
\qquad (b_1,b_2)\in\mathcal E_1\times\mathcal E_2,
\]
be continuous. Assume that $\mathcal P_1$ is a contraction on
$\mathcal E_1$ and that, uniformly in $b_1$, the maps
$\mathcal P_2(b_1,\cdot)$ are contractions on $\mathcal E_2$. Then
$\mathcal P$ has a unique fixed point $(b_1^*,b_2^*)$, and
$\mathcal P^n(b_1,b_2)\to(b_1^*,b_2^*)$ as $n\to\infty$ for every
$(b_1,b_2)\in\mathcal E_1\times\mathcal E_2$.
\end{lemma}

\section{Proofs of main results on invariant manifolds}
\label{sec:app-proofIM}

We prove the results deferred from Section \ref{sec:globIM}.

\subsection{Proof of Lemma \ref{lm:solu-IM}}
\label{sec:lmsoluIM}

\begin{proof}
Suppose that $v^+\in \mathcal{E}^{+}_{\tau,\vartheta}$ is a solution of system \eqref{eq:ODE} with $\Pi_{cs}(\tau)v^{+}(\tau)=p_{cs}\in \mathbb{E}^{cs}(\tau)$.
By \ref{Hyp-3},
\begin{eqnarray}
v^{+}(t)=T(t,\tau)v^{+}(\tau)+\int_{\tau}^{t}T(t,\theta)F(\theta,v^{+}(\theta))\,d\theta, \ \ \ t\ge \tau,
\end{eqnarray}
Projecting onto the center-stable and unstable subspaces gives
\begin{eqnarray}\label{eq:Pics-vplus}
\begin{aligned}
\Pi_{cs}(t)v^{+}(t)  &= T(t,\tau)p_{cs}+\int_{\tau}^{t}T(t,\theta)\Pi_{cs}(\theta)F(\theta,v^{+}(\theta))\,d\theta,
\\
\Pi_{u}(t)v^{+}(t)   &= T(t,\tau)\Pi_{u}(\tau)v^{+}(\tau)+\int_{\tau}^{t}T(t,\theta)\Pi_{u}(\theta)F(\theta,v^{+}(\theta))\,d\theta,
\end{aligned}
\end{eqnarray}
respectively. Using \ref{Hyp-2}, we have
\begin{eqnarray}\label{eq:prjunstab}
\Pi_{u}(\tau)v^{+}(\tau)=T(\tau,t)\Pi_{u}(t)v^{+}(t)-\int_{\tau}^{t}T(\tau,\theta)\Pi_{u}(\theta)F(\theta,v^{+}(\theta))\,d\theta.
\end{eqnarray}
By \ref{Hyp-2} and \ref{hyp-G},
\begin{eqnarray*}
\|T(\tau,t)\Pi_{u}(t)v^{+}(t)\|
\le  K \|v^{+}\|_{\mathcal{E}^{+}_{\tau,\vartheta}} e^{(\vartheta-\gamma)(t-\tau)},
\qquad
\big\| \int_{\tau}^{t}T(\tau,\theta)\Pi_{u}(\theta)F(\theta,v^{+}(\theta))\,d\theta \big\|
\le \frac{\delta K}{\gamma-\vartheta} \|v^{+}\|_{\mathcal{E}^{+}_{\tau,\vartheta}}
\end{eqnarray*}
for all $t\ge \tau$.
Letting $t\to+\infty$ in \eqref{eq:prjunstab} therefore gives
\[
\Pi_{u}(\tau)v^{+}(\tau)=-\int_{\tau}^{+\infty}T(\tau,\theta)\Pi_{u}(\theta)F(\theta,v^{+}(\theta))\,d\theta.
\]
Substituting it into \eqref{eq:Pics-vplus} yields
\[
\Pi_{u}(t)v^{+}(t)=-\int_{t}^{+\infty}T(t,\theta)\Pi_{u}(\theta)F(\theta,v^{+}(\theta))\,d\theta.
\]
Combining this identity with
$v^{+}(t)=\Pi_{cs}(t)v^{+}(t)+\Pi_{u}(t)v^{+}(t)$ and
\eqref{eq:Pics-vplus} yields \eqref{eq:centerstabsolu}. This proves
necessity; sufficiency follows by direct substitution. Part {\rm(ii)}
follows by the same argument backward in time.
\end{proof}

\subsection{Proof of Lemma \ref{lm:soluIM-prop}}
\label{sec:lmsoluIMprop}

For each $\tau\in\mathbb R$, equip
$\mathcal L(\mathbb E^{cs}(\tau),\mathcal E)$ with the operator norm.
Let $\mathcal{E}_{\tau}^{\vartheta}$ denote the space of continuous maps
$
v:\; [\tau,+\infty)\times \mathbb{E}^{cs}(\tau) \to \mathcal{E}
$
such that
\[
\|v\|_{\mathcal{E}_{\tau}^{\vartheta}}
:=\sup_{t\in [\tau,+\infty),\, 0\neq p_{cs}\in \mathbb{E}^{cs}(\tau)} e^{-\vartheta (t-\tau)}\frac{\|v(t,p_{cs})\|}{\|p_{cs}\|}
  <+\infty,
\]
and $\tilde{\mathcal{E}}_{\tau}^{\vartheta}$ the set of continuous maps
$
w:\; [\tau,+\infty)\times \mathbb{E}^{cs}(\tau) \to \mathcal{L}(\mathbb{E}^{cs}(\tau),\mathcal{E})
$
such that
\[
\|w\|_{\tilde{\mathcal{E}}_{\tau}^{\vartheta}}
:=\sup_{t\in [\tau,+\infty),\, p_{cs}\in \mathbb{E}^{cs}(\tau)} e^{-\vartheta (t-\tau)}\|w(t,p_{cs})\|
  <+\infty.
\]
Both $\mathcal{E}_{\tau}^{\vartheta}$ and
$\tilde{\mathcal{E}}_{\tau}^{\vartheta}$ are Banach spaces under their
respective norms.

For $(v,w)\in \mathcal{E}_{\tau}^{\vartheta} \times \tilde{\mathcal{E}}_{\tau}^{\vartheta}$,
we define $\mathcal{K}(v,w)$ by
\begin{eqnarray}\label{df:mathcalK}
\mathcal{K}(v,w):=(\mathcal{I}(v),\mathcal{J}(v,w)),
\end{eqnarray}
where $\mathcal{I}(v):\; [\tau,+\infty)\times \mathbb{E}^{cs}(\tau) \to \mathcal{E}$
and $\mathcal{J}(v,w):\; [\tau,+\infty)\times \mathbb{E}^{cs}(\tau) \to \mathcal{L}(\mathbb{E}^{cs}(\tau),\mathcal{E})$
are given by
\begin{eqnarray*}
\mathcal{I}(v)(t,p_{cs})
  \!\!\!&=&\!\!\!
        T(t,\tau)p_{cs}+\int_{\tau}^{t}T(t,\theta)\Pi_{cs}(\theta)F(\theta,v(\theta,p_{cs}))\,d\theta
         -\int_{t}^{+\infty}T(t,\theta)\Pi_{u}(\theta)F(\theta,v(\theta,p_{cs}))\,d\theta, \\
\mathcal{J}(v,w)(t,p_{cs})
  \!\!\!&=&\!\!\!
        T(t,\tau)+\int_{\tau}^{t}T(t,\theta)\Pi_{cs}(\theta)\partial_{x}F(\theta,v(\theta,p_{cs}))w(\theta,p_{cs})\,d\theta \\
   \!\!\!& &\!\!\!
        -\int_{t}^{+\infty}T(t,\theta)\Pi_{u}(\theta)\partial_{x}F(\theta,v(\theta,p_{cs}))w(\theta,p_{cs})\,d\theta,
\end{eqnarray*}
respectively.

The weighted integral estimates below use
\begin{eqnarray}\label{eqapp:weightedconv}
\int_0^u e^{\varepsilon(u-r)}e^{\kappa r}\,dr
+\int_u^{+\infty}e^{-\gamma(r-u)}e^{\kappa r}\,dr
\le \left(\frac1{\kappa-\varepsilon}+\frac1{\gamma-\kappa}\right)e^{\kappa u}
=\frac{\gamma-\varepsilon}{(\gamma-\kappa)(\kappa-\varepsilon)}e^{\kappa u},
\qquad u\ge0,
\end{eqnarray}
for $\kappa\in(\varepsilon,\gamma)$. Multiplication by $K$ gives the
coefficient $d_\kappa e^{\kappa u}$. The next two lemmas establish the
contraction properties of $\mathcal K$.

\begin{lemma}\label{lmapp:Icontraction}
Let $\vartheta\in(\varepsilon,\gamma)$ and $\delta d_\vartheta<1$. Then
$\mathcal I$ maps $\mathcal E_\tau^\vartheta$ into itself and is a
contraction. Its unique fixed point $v_\star$ satisfies
$\|v_\star\|_{\mathcal E_\tau^\vartheta}\le K_\vartheta$.
\end{lemma}

\begin{proof}
Continuity of $\mathcal I(v)$ follows from dominated convergence. Applying
\eqref{eqapp:weightedconv} with $\kappa=\vartheta$ and $u=t-\tau$ gives
\begin{eqnarray}\label{eqapp:Ivbound}
\|\mathcal I(v)\|_{\mathcal E_\tau^\vartheta}
\le K+\delta d_\vartheta\|v\|_{\mathcal E_\tau^\vartheta}.
\end{eqnarray}
The same estimate applied to $\mathcal I(v)-\mathcal I(\tilde v)$ yields
\[
\|\mathcal I(v)-\mathcal I(\tilde v)\|_{\mathcal E_\tau^\vartheta}
\le\delta d_\vartheta\|v-\tilde v\|_{\mathcal E_\tau^\vartheta}.
\]
Hence $\mathcal I$ is a contraction when $\delta d_\vartheta<1$, and its
unique fixed point $v_\star$ satisfies
$\|v_\star\|_{\mathcal E_\tau^\vartheta}
\le K+\delta d_\vartheta\|v_\star\|_{\mathcal E_\tau^\vartheta}$,
which is the asserted bound.
\end{proof}

\begin{lemma}\label{lmapp:Kfibercon}
Let $\vartheta\in(\varepsilon,\gamma)$ and $\delta d_\vartheta<1$. Then
$\mathcal K$ in \eqref{df:mathcalK} has a unique fixed point
$(v_\star,w_\star)$, and
$\|w_\star\|_{\tilde{\mathcal E}_\tau^\vartheta}\le K_\vartheta$.
\end{lemma}
\begin{proof}
Lemma \ref{lmapp:Icontraction} gives the unique fixed point $v_\star$ of
$\mathcal I$. Applying \eqref{eqapp:weightedconv} to
$\mathcal J(v,w)(t,p_{cs})\zeta$, with $\|\zeta\|=1$, gives
\begin{eqnarray}\label{eqapp:Jwbound}
\|\mathcal J(v,w)\|_{\tilde{\mathcal E}_\tau^\vartheta}
\le K+\delta d_\vartheta\|w\|_{\tilde{\mathcal E}_\tau^\vartheta}.
\end{eqnarray}
The same estimate for
$(\mathcal J(v,w)-\mathcal J(v,\tilde w))\zeta$ shows that
$\mathcal J(v_\star,\cdot)$ is a contraction with factor
$\delta d_\vartheta$. Its unique fixed point $w_\star$ satisfies the asserted
bound.
\end{proof}

Let $\vartheta \in (\varepsilon,\gamma)$ and $\delta>0$ such that
$\vartheta_{\alpha} \in (\varepsilon,\gamma)$ and  $0<\delta<\delta_{1}$,
where $\delta_{1}$ is defined in \eqref{df:dlta0}.
Then
\begin{eqnarray}
0<\delta d_{\vartheta}=\frac{\delta K(\gamma-\varepsilon)}{(\gamma-\vartheta)(\vartheta-\varepsilon)}<1,
\ \ \
0<\delta d_{\vartheta_{\alpha}}=\frac{\delta  K(\gamma-\varepsilon)}{(\gamma-\vartheta_{\alpha})(\vartheta_{\alpha}-\varepsilon)}<1,
\end{eqnarray}
because the second term in the definition \eqref{df:dlta0} of $\delta_{1}$
is strictly less than $1/d_{\vartheta}$.
Recall that $v_\star$ is the fixed point of $\mathcal{I}$ in $\mathcal{E}_{\tau}^{\vartheta}$
and $w_\star$ is the fixed point of
$\mathcal{J}(v_\star,\cdot): \tilde{\mathcal{E}}_{\tau}^{\vartheta}\to \tilde{\mathcal{E}}_{\tau}^{\vartheta}$.

\begin{lemma}\label{lmapp:C1reg}
Under the preceding assumptions on $\vartheta$ and $\delta$, the fixed point
$v_\star$ is $C^1$ in $p_{cs}$, and
$\partial_xv_\star(t,p_{cs})=w_\star(t,p_{cs})$ for all $t\ge\tau$ and
$p_{cs}\in\mathbb E^{cs}(\tau)$.
\end{lemma}

\begin{proof}
Fix $R>0$ and set $\mathbb B_R:=\{p_{cs}:\|p_{cs}\|\le R\}$. Let
$\mathcal E_{\tau,R}^{\vartheta}$ denote the restriction of
$\mathcal E_\tau^\vartheta$ to
$[\tau,\infty)\times\mathbb B_R$, with the same normalized norm. Define
\[
\mathscr Y_{\tau,R}:=\left\{w\in\widetilde{\mathcal E}_{\tau,R}^{\vartheta}:
\|w\|_{\widetilde{\mathcal E}_{\tau,R}^{\vartheta}}\le K_\vartheta\right\},
\]
and equip it with the metric induced by
$\|\cdot\|_{\widetilde{\mathcal E}_{\tau,R}^{\vartheta_\alpha}}$.
This is a complete metric space: a Cauchy sequence for the stronger weight
has a pointwise limit, and the uniform $\vartheta$-bound passes to that
limit.

The map $\mathcal K$ preserves
$\mathcal E_{\tau,R}^{\vartheta}\times\mathscr Y_{\tau,R}$. Indeed,
\eqref{eqapp:Jwbound} and the definition of $K_\vartheta$ give
\[
K+\delta d_\vartheta K_\vartheta=K_\vartheta .
\]
The base is a contraction with factor $\delta d_\vartheta$, and the fiber is
a contraction in the $\vartheta_\alpha$-metric with factor
$\delta d_{\vartheta_\alpha}$. Joint continuity now follows because the
fiber is uniformly bounded in the $\vartheta$-norm: for
$v,\widetilde v\in\mathcal E_{\tau,R}^{\vartheta}$ and
$w\in\mathscr Y_{\tau,R}$,
\[
\begin{aligned}
\|[\partial_xF(t,v)-\partial_xF(t,\widetilde v)]w\|
&\le BK_\vartheta\|p_{cs}\|^\alpha
 e^{\vartheta_\alpha(t-\tau)}
 \|v-\widetilde v\|_{\mathcal E_{\tau,R}^{\vartheta}}^\alpha\\
&\le BK_\vartheta R^\alpha e^{\vartheta_\alpha(t-\tau)}
 \|v-\widetilde v\|_{\mathcal E_{\tau,R}^{\vartheta}}^\alpha .
\end{aligned}
\]
Applying \eqref{eqapp:weightedconv} with $\kappa=\vartheta_\alpha$ therefore
gives
\[
\|\mathcal J(v,w)-\mathcal J(\widetilde v,w)\|
_{\widetilde{\mathcal E}_{\tau,R}^{\vartheta_\alpha}}
\le BK_\vartheta R^\alpha d_{\vartheta_\alpha}
\|v-\widetilde v\|_{\mathcal E_{\tau,R}^{\vartheta}}^\alpha .
\]

Define $(v_0,w_0)=(0,0)$ and
$(v_m,w_m)=\mathcal K(v_{m-1},w_{m-1})$ for $m\ge1$. The fiber-contraction
argument on the above complete metric fiber yields
\begin{eqnarray}\label{eqapp:vmwm-conv}
\|v_m-v_\star\|_{\mathcal E_{\tau,R}^{\vartheta}}\to0,
\qquad
\|w_m-w_\star\|_{\widetilde{\mathcal E}_{\tau,R}^{\vartheta_\alpha}}\to0 .
\end{eqnarray}
Differentiating the recurrence gives $\partial_xv_m=w_m$ for every $m\ge1$:
the base case is $\partial_xv_1=T(t,\tau)=w_1$, and the inductive step uses
$w_{m+1}=\mathcal J(v_m,w_m)$. On bounded time subsets of
$[\tau,\infty)\times\mathbb B_R$, the weights are bounded above and below.
Hence $v_m\to v_\star$ and $\partial_xv_m\to w_\star$ uniformly there, so
$\partial_xv_\star=w_\star$ on $\mathbb B_R$. Since $R$ is arbitrary, the
identification holds everywhere.
\end{proof}

\begin{proof}[\itshape\bfseries Proof of Lemma \ref{lm:soluIM-prop}]
By Lemma \ref{lmapp:Icontraction},
the fixed point $v_\star(\cdot,p_{cs})$ of $\mathcal{I}$ is the unique solution of
equation \eqref{eq:centerstabsolu} in $\mathcal{E}^{+}_{\tau,\vartheta}$
with $\Pi_{cs}(\tau)v_\star(\tau,p_{cs})=p_{cs}$,
and $\|v_\star(t,p_{cs})\|\le K_{\vartheta}\|p_{cs}\|e^{\vartheta (t-\tau)}$ for all $t\ge \tau$.
By Lemmas \ref{lmapp:Kfibercon} and \ref{lmapp:C1reg},
$v_\star(t,p_{cs})$ is $C^{1}$ in $p_{cs}$ and its derivative satisfies
$\|\partial_{x}v_\star(t,p_{cs})\|=\|w_\star(t,p_{cs})\|\le K_{\vartheta}e^{\vartheta (t-\tau)}$
for all $t\ge \tau$.
It remains to prove the $\alpha$-H\"{o}lder continuity of $\partial_{x}v_\star=w_\star$ in $p_{cs}$.

Set
\[
\Delta w_\star:=\sup_{t\ge\tau}
\|w_\star(t,p_{cs})-w_\star(t,\tilde p_{cs})\|
e^{-\vartheta_\alpha(t-\tau)},
\]
which is finite because $w_\star\in\tilde{\mathcal E}_\tau^\vartheta$ and
$\vartheta_\alpha>\vartheta$. By \ref{hyp-G}, the derivative bounds already
proved, and the mean value theorem,
\begin{eqnarray*}
&&\big\|\partial_xF(t,v_\star(t,p_{cs}))w_\star(t,p_{cs})
-\partial_xF(t,v_\star(t,\tilde p_{cs}))w_\star(t,\tilde p_{cs})\big\|\\
&&\qquad\le \delta\|w_\star(t,p_{cs})-w_\star(t,\tilde p_{cs})\|
+BK_\vartheta^{1+\alpha}e^{\vartheta_\alpha(t-\tau)}
\|p_{cs}-\tilde p_{cs}\|^\alpha .
\end{eqnarray*}
Subtracting the fixed-point equations and applying \eqref{eqapp:weightedconv}
with $\kappa=\vartheta_\alpha$ therefore gives
\[
\|w_\star(t,p_{cs})-w_\star(t,\tilde p_{cs})\|
\le \big(\delta d_{\vartheta_\alpha}\Delta w_\star
+BK_\vartheta^{1+\alpha}d_{\vartheta_\alpha}
\|p_{cs}-\tilde p_{cs}\|^\alpha\big)e^{\vartheta_\alpha(t-\tau)}.
\]
Taking the weighted supremum and using $\delta d_{\vartheta_\alpha}<1$ yield
\[
\Delta w_\star\le
\frac{BK_\vartheta^{1+\alpha}d_{\vartheta_\alpha}}
{1-\delta d_{\vartheta_\alpha}}\|p_{cs}-\tilde p_{cs}\|^\alpha,
\]
which is the H\"older bound stated in Lemma \ref{lm:soluIM-prop}.
\end{proof}

\section{A quantitative version of the implicit function theorem}
\label{app:sectIFT}

We state a quantitative $C^{1,\alpha}$ implicit function theorem,
extending the $C^1$ formulation in \cite{BL22}. Its uniform radii provide
the lower bounds for center-manifold widths used in Section
\ref{sec:pfconj}.

\begin{theorem}\label{thm:appIFT}
Let $\mathcal X$, $\mathcal Y$, and $\mathcal Z$ be Banach spaces, and let
$H:\mathcal X\times\mathcal Y\to\mathcal Z$ be $C^{1,\alpha}$ for some
$\alpha\in(0,1]$. Assume that $H(0,0)=0$,
$\partial_xH(0,0):\mathcal X\to\mathcal Z$ is an isomorphism with bounded
inverse, and
\begin{eqnarray}
\sup_{(x,y)\in V_\varrho}
\|Id-[\partial_xH(0,0)]^{-1}\partial_xH(x,y)\|\le\frac12,
\label{app:IFTcond1}\\
\sup_{(x,y)\in V_\varrho}
\|[\partial_xH(0,0)]^{-1}\partial_yH(x,y)\|\le M
\label{app:IFTcond2}
\end{eqnarray}
for some $\varrho,M>0$, where
$V_\varrho:=\{(x,y):\|x\|\le\varrho,\ \|y\|\le\varrho\}$. Set
\[
r:=\min\{\varrho,\varrho/(2M)\},
\qquad \mathcal I:=\{y\in\mathcal Y:\|y\|\le r\}.
\]
Then there is a $C^{1,\alpha}$ map $\varphi:\mathcal I\to\mathcal X$ such
that $\varphi(0)=0$, $\|\varphi(y)\|\le\varrho$, and
$H(\varphi(y),y)=0$. For each $y\in\mathcal I$, the point $x=\varphi(y)$ is
the unique solution of $H(x,y)=0$ with $\|x\|\le\varrho$. Moreover,
\[
D\varphi(y)=-[\partial_xH(\varphi(y),y)]^{-1}
\partial_yH(\varphi(y),y),
\qquad y\in\mathcal I .
\]
\end{theorem}

\begin{proof}
Existence, uniqueness and $C^1$ regularity follow from Appendix A of
\cite{BL22}. We prove the H\"older estimate for $D\varphi$. Let $K_H$ be an $\alpha$-H\"older constant of $DH$ on $V_\varrho$, so that
$\|DH(x,y)-DH(\widetilde x,\widetilde y)\|\le K_H(\|x-\widetilde x\|+\|y-\widetilde y\|)^\alpha$. Set
\[
A(y):=\partial_xH(\varphi(y),y),\qquad B(y):=\partial_yH(\varphi(y),y).
\]
Condition \eqref{app:IFTcond1} implies that $A(0)^{-1}A(y)$ is invertible and
\begin{eqnarray}\label{app:IFT-est1}
\|A(y)^{-1}A(0)\|\le2,\qquad \|A(y)^{-1}\|\le2\|A(0)^{-1}\|.
\end{eqnarray}
Consequently, \eqref{app:IFTcond2} gives the quantitative bound
\begin{eqnarray}\label{app:IFT-est2}
\|D\varphi(y)\|=\|A(y)^{-1}A(0)A(0)^{-1}B(y)\|\le2M .
\end{eqnarray}
For $y,\tilde y\in\mathcal I$, a direct calculation gives
\[
D\varphi(y)-D\varphi(\tilde y)
=A(y)^{-1}\{[A(\tilde y)-A(y)]D\varphi(\tilde y)+B(\tilde y)-B(y)\}.
\]
The $C^{1,\alpha}$ assumption on $H$ and \eqref{app:IFT-est2} yield
\[
\|A(y)-A(\tilde y)\|
\le K_H(1+2M)^\alpha\|y-\tilde y\|^\alpha,
\qquad
\|B(y)-B(\tilde y)\|
\le K_H(1+2M)^\alpha\|y-\tilde y\|^\alpha .
\]
Combining these bounds with the identity above and
\eqref{app:IFT-est1}--\eqref{app:IFT-est2} gives
\[
\begin{aligned}
\|D\varphi(y)-D\varphi(\tilde y)\|
\le &\ 2\|A(0)^{-1}\|
\left(2M\|A(y)-A(\tilde y)\|+\|B(y)-B(\tilde y)\|\right)\\
\le &\  2K_H(1+2M)^\alpha(1+2M)\|A(0)^{-1}\|\,
       \|y-\tilde y\|^\alpha\\
= &\ 2K_H(1+2M)^{1+\alpha}\|A(0)^{-1}\|\,
       \|y-\tilde y\|^\alpha ,
\end{aligned}
\]
which completes the proof.
\end{proof}



\raggedbottom
\bibliographystyle{amsplain}

\begin{thebibliography}{99}

\bibitem{AW96} B. Aulbach, T. Wanner,
Integral manifolds for Carath\'eodory type differential equations in Banach spaces,
in {\it Six Lectures on Dynamical Systems} (Augsburg, 1994),
World Sci. Publ., River Edge, NJ, 1996, pp. 45--119.


\bibitem{BL22} W. Bahsoun, C. Liverani,
Mean field coupled dynamical systems: Bifurcations and phase transitions,
{\it Adv. Math.} {\bf 463} (2025), 110115.

\bibitem{BV08}L. Barreira, C. Valls,
{\it Stability of Nonautonomous Differential Equations},
Lecture Notes in Mathematics, 1926. Springer, Berlin, 2008.

\bibitem{BatesJones89} P. W. Bates, C. K. R. T. Jones,
Invariant manifolds for semilinear partial differential equations,
in {\it Dynamics Reported}, Vol. {\bf 2}, Wiley, Chichester, 1989, pp. 1--38.

\bibitem{BLZ-98} P. Bates, K. Lu, C. Zeng,
{\it Existence and Persistence of Invariant Manifolds for Semiflows in Banach Space},
Mem. Amer. Math. Soc. {\bf 135}, Providence, 1998.

\bibitem{BDL92} A. Burchard, B. Deng, K. Lu,
Smooth conjugacy of centre manifolds,
{\it Proc. Roy. Soc. Edinburgh Sect. A} {\bf 120} (1992), 61--77.

\bibitem{Carr-81} J. Carr,
{\it Applications of Centre Manifold Theory}, Applied Mathematical Sciences, Vol. 35,
Springer-Verlag, New York, 1981.

\bibitem{CHT97} X. Chen, J. Hale, B. Tan, Invariant foliations for $C^{1}$ semigroups in Banach spaces,
{\it J. Differential Equations} {\bf 139} (1997), 283--318.

\bibitem{Cde20} H. Cheng, R. de la Llave,
Time dependent center manifold in PDEs,
{\it Discrete Contin. Dyn. Syst.} {\bf 40} (2020), 6709--6745.


\bibitem{CL97} C. Chicone, Y. Latushkin,
Center manifolds for infinite-dimensional nonautonomous differential equations,
{\it J. Differential Equations} {\bf 141} (1997), 356--399.

\bibitem{CL99} C. Chicone, Y. Latushkin,
{\it Evolution semigroups in dynamical systems and differential equations},
Math. Surveys Monogr., Vol. {\bf 70}, American Mathematical Society, Providence, RI, 1999.

\bibitem{CY94} S. Chow, Y. Yi,
Center manifold and stability for skew-product flows,
{\it J. Dynam. Differential Equations} {\bf 6} (1994), 543--582.

\bibitem{CLW94} S. Chow, C. Li, D. Wang, {\it Normal Forms and Bifurcation of Planar Vector Fields},
Cambridge University Press, Cambridge, 1994.



\bibitem{de09} R. de la Llave,
A smooth center manifold theorem which applies to some ill-posed partial differential equations with unbounded nonlinearities,
{\it J. Dynam. Differential Equations}, {\bf 21} (2009), 371--415.

\bibitem{Deng23} B. Deng,
Theory of invariant manifold and foliation and uniqueness of center manifold dynamics,
{\it J. Dynam. Differential Equations} {\bf 35} (2023), 3075--3111.

\bibitem{DengSun20} S. Deng, S. Sun,
Exact two-dimensional multi-hump waves on water of finite depth with small surface tension,
{\it Arch. Ration. Mech. Anal.} {\bf 236} (2020), 451--503.

\bibitem{DZZ20} D. Dragi\v{c}evi\'{c}, W. Zhang, W. Zhang,
Smooth linearization of nonautonomous differential equations with a nonuniform dichotomy,
{\it Proc. Lond. Math. Soc.}  {\bf 121} (2020), 32--50.

\bibitem{Duan15} J. Duan, {\it An Introduction to Stochastic Dynamics}, Vol. {\bf 51}, Cambridge University Press, 2015.

\bibitem{DM19} A. Ducrot, P. Magal,
A center manifold for second order semilinear differential equations on the real line and applications to the existence of wave trains for the Gurtin-McCamy equation, {\it Trans. Amer. Math. Soc.} {\bf 372} (2019), 3487--3537.

\bibitem{FS18} G. Faye, A. Scheel,
Center manifolds without a phase space,
{\it Trans. Amer. Math. Soc.}  {\bf 370} (2018), 5843--5885.

\bibitem{Fen71} N. Fenichel, Persistence and smoothness of invariant manifolds for flows, {\it Indiana Univ. Math. J.} {\bf 21}(3) (1971), 193--226.

\bibitem{Gallay-93} T. Gallay,
A center-stable manifold theorem for differential equations in Banach spaces,
{\it Commun. Math. Phys.} {\bf 152} (1993), 249--268.


\bibitem{Had01} J. Hadamard, Sur l'iteration et les solutions asymptotiques des equations differentielles,
{\it Bull. Soc. Math. Fr.} {\bf 29} (1901), 224--228.

\bibitem{HI2010} M. Haragus, G. Iooss,
{\it Local Bifurcations, Center Manifolds, and Normal Forms in Infinite-Dimensional Dynamical Systems},
Springer Science \& Business Media, 2010.

\bibitem{Henry-81} D. Henry,
   {\it Geometric Theory of Semilinear Parabolic Equations},
   Lecture Notes in Math., Vol. {\bf 840}, Springer, Berlin, 1981.

\bibitem{HPS-77} M. W. Hirsch, C. Pugh, M. Shub,
{\it Invariant Manifolds}, Lecture Notes in Math., Vol. {\bf 583}, Springer, Berlin, 1977.

\bibitem{Kelley67} A. Kelley,
The stable, center-stable, center, center-unstable, unstable manifolds,
{\it J. Differential Equations} {\bf 3} (1967), 546--570.

\bibitem{LWK23} B. Lentjes, M. Windmolders, Y. Kuznetsov,
Periodic center manifolds for nonhyperbolic limit cycles in ODEs,
{\it Internat. J. Bifur. Chaos} {\bf 33} (2023), 2350184, 29 pp.

\bibitem{Lyapunov1947} A. M. Lyapunov,
{\it Probl\`eme Gn\'eral de la Stabilit\'e du Mouvement},
Princeton University Press, Princeton, NJ, 1947.

\bibitem{MRuan09} P. Magal, S. Ruan,
{\it Center Manifolds for Semilinear Equations with Non-dense Domain and Applications to Hopf Bifurcation in Age Structured Models},
Mem. Amer. Math. Soc., Vol. {\bf 202} (2009), no. 951.

\bibitem{M86} A. Mielke, A reduction principle for nonautonomous systems in infinite-dimensional spaces,
{\it J. Differential Equations} {\bf 65} (1986), 68--88.

\bibitem{NK21} A. Neam\c{t}u, C. Kuehn,
Rough center manifolds, {\it SIAM J. Math. Anal.} {\bf 53} (4) (2021), 3912--3957.

\bibitem{NRS19} E. Nijholt, B. Rink, J. Sanders,
Center manifolds of coupled cell networks, {\it SIAM Rev.} {\bf 61} (2019), 121--155.

\bibitem{PalisTakens77}  J. Palis, F. Takens,
Topological equivalence of normally hyperbolic dynamical systems,
{\it Topology} {\bf 16} (1977), 335--345.

\bibitem{Perron1928} O. Perron,
\"{U}ber Stabilit\"{a}t und asymptotisches Verhalten der Integrale von Differentialgleichungssystemen,
{\it Math. Z.} {\bf 29} (1929), 129--160.

\bibitem{Pliss64} V. A. Pliss,
A reduction principle in the theory of stability of motion,
{\it Izv. Akad. Nauk SSSR Ser. Mat.} {\bf 28} (1964), 1297--1324.



\bibitem{R89} D. Ruelle, {\it Elements of Differentiable Dynamics and Bifurcation Theory},
Academic Press, New York, 1989.

\bibitem{SSTC-98} L. P. Shilnikov, A. L. Shilnikov, D. V. Turaev, L.O. Chua,
{\it Methods of Qualitative Theory in Nonlinear Dynamics (Part I)}, World Scientific, 1998.

\bibitem{Shoshitaishvili72} A. N. Shoshitaishvili,
Bifurcations of topological type at singular points of parametrized vector fields,
{\it Funct. Anal. Appl.} {\bf 6} (1972), 169--170.

\bibitem{Shoshitaishvili75} A. N. Shoshitaishvili,
On the bifurcation of the topological type of the singular points of vector fields that depend on parameters,
{\it Trudy Sem. Petrovsk.} {\bf 1} (1975), 279--309 (in Russian).

\bibitem{Sijbrand-85} J. Sijbrand, Properties of center manifolds,
{\it Trans. Am. Math. Soc.} {\bf 289} (1985), 431--469.

\bibitem{vanStrien79} S. J. van Strien, Center manifolds are not $C^{\infty}$,
{\it Math. Z.} {\bf 166} (1979), 143--145.

\bibitem{Vander92} A. Vanderbauwhede, G. Iooss,
Center manifold theory in infinite dimensions,
in {\it Dynamics Reported}, Vol. {\bf 2}, Springer, Berlin, 1992, pp. 125--163.

\bibitem{Wan77} Y.-H. Wan,
On the uniqueness of invariant manifolds,
{\it J. Differential Equations} {\bf 24} (1977), 268--273.

\bibitem{ZZ16} W. Zhang, W. Zhang,
On invariant manifolds and invariant foliations without a spectral gap,
{\it Adv. Math.} {\bf 303} (2016), 549--610.

\bibitem{ZSL20} J. Zhao, J. Shen, K. Lu,
Conjugate dynamics on center-manifolds for stochastic partial differential equations,
{\it J. Differential Equations} {\bf 269} (2020), 5997--6054.


\end{thebibliography}

\end{document}